\documentclass[12pt]{amsart}
\usepackage{amscd,amssymb,bbm,euscript,accents}
\usepackage{array,booktabs,longtable}
\usepackage[colorlinks=true,linkcolor=blue]{hyperref}
\usepackage[all]{xy}
\usepackage[OT2, T1]{fontenc}
\newcommand{\dbr}[1]{[\![#1]\!]}
\newcommand{\dpr}[1]{(\!(#1)\!)}
\newcommand{\llangle}{\langle\!\langle}
\newcommand{\rrangle}{\rangle\!\rangle}
\newcommand{\grp}{\mathrm{-grp}}

\newcommand{\heart}{\heartsuit}
\newcommand\gms[1]{\mathop{\mathbb{G}_{\mathrm{m},#1}}}
\newcommand\gm{{\mathop{\mathbb{G}_{\mathrm{m}}}}}
\newcommand\ga{{\mathop{\mathbb{G}_{\mathrm{a}}}}}

\renewcommand{\phi}{\varphi}
\renewcommand{\epsilon}{\varepsilon}
\renewcommand{\emptyset}{\varnothing}

\renewcommand{\sl}{\mathfrak{sl}}
\newcommand{\gl}{\mathfrak{gl}}

\DeclareMathOperator{\PGL}{PGL}
\DeclareMathOperator{\SL}{SL}
\DeclareMathOperator{\Tors}{Tors}
\DeclareMathOperator{\FM}{FM}
\DeclareMathOperator{\Dmod}{D-mod}
\DeclareMathOperator{\AJ}{AJ}
\DeclareMathOperator{\Tor}{Tor}
\DeclareMathOperator{\Lie}{Lie}
\DeclareMathOperator{\Spec}{Spec}
\DeclareMathOperator{\CAlg}{CAlg}
\DeclareMathOperator{\Spf}{Spf}
\DeclareMathOperator{\Nm}{Nm}
\DeclareMathOperator{\aNm}{a-Nm}
\DeclareMathOperator{\Mod}{\mathcal{M}\mathit{od}}
\DeclareMathOperator{\Op}{\mathcal{O}\mathit{p}}
\DeclareMathOperator{\ModLoc}{\mathcal{M}\mathit{od}\mathcal{L}\mathit{oc}}
\DeclareMathOperator{\GL}{GL}
\DeclareMathOperator{\Coh}{Coh}
\DeclareMathOperator{\QCoh}{QCoh}
\DeclareMathOperator{\IndCoh}{IndCoh}
\DeclareMathOperator{\Id}{Id}
\DeclareMathOperator{\Rep}{Rep}
\DeclareMathOperator{\ad}{ad}
\DeclareMathOperator{\Ad}{Ad}
\DeclareMathOperator{\rk}{rk}
\DeclareMathOperator{\Hom}{Hom}
\DeclareMathOperator{\uHom}{\underline{Hom}}
\DeclareMathOperator{\uMor}{\underline{Mor}}
\DeclareMathOperator{\End}{End}
\DeclareMathOperator{\Aut}{Aut}
\DeclareMathOperator{\Iso}{Iso}
\DeclareMathOperator{\SchSt}{\widetilde\St}
\DeclareMathOperator{\St}{\mathcal{S}\mathit{t}}
\DeclareMathOperator{\Ker}{Ker}
\DeclareMathOperator{\Sym}{Sym}
\DeclareMathOperator*{\colim}{colim}
\DeclareMathOperator\gr{gr}
\DeclareMathOperator\MH{MH}
\DeclareMathOperator\Gr{Gr}

\newcommand{\cC}{\mathcal C}

\newcommand{\cL}{\mathcal L}
\newcommand{\cE}{\mathcal E}
\newcommand{\cA}{\mathcal A}

\newcommand{\cH}{\mathcal H}

\newcommand{\cN}{\mathcal N}
\newcommand{\cO}{\mathcal O}
\newcommand{\cK}{\mathcal K}
\newcommand{\cP}{\mathcal P}
\newcommand{\cT}{\mathcal T}
\newcommand{\cY}{\mathcal Y}
\newcommand{\cF}{\mathcal F}
\newcommand{\cG}{\mathcal G}
\newcommand{\cR}{\mathcal R}
\newcommand{\cS}{\mathcal S}
\newcommand{\cV}{\mathcal V}
\newcommand{\cW}{\mathcal W}
\newcommand{\cX}{\mathcal X}
\newcommand{\cZ}{\mathcal Z}

\newcommand\A{\mathbb A}
\newcommand{\C}{\mathbb C}

\newcommand{\Q}{\mathbb Q}

\newcommand{\Z}{\mathbb{Z}}
\newcommand{\bbG}{\mathbb G}
\newcommand\kk{\mathbbm k}

\newcommand{\bA}{\mathbf A}
\newcommand{\bC}{\mathbf C}
\newcommand{\bE}{\mathbf E}

\newcommand{\bH}{\mathbf H}

\newcommand{\bK}{\mathbf K}
\newcommand{\bL}{\mathbf L}
\newcommand{\bM}{\mathbf M}
\newcommand{\bR}{\mathbf R}
\newcommand{\bT}{\mathbf T}
\newcommand{\bZ}{\mathbf Z}

\newcommand{\Higgs}{\mathcal{H}iggs}
\newcommand{\Whit}{\mathcal{W}\mathit{hit}}
\newcommand{\Hitch}{\mathcal{H}\mathit{itch}}

\newcommand{\fb}{\mathfrak b}
\newcommand{\fg}{\mathfrak g}

\newcommand{\fl}{\mathfrak l}
\newcommand{\fn}{\mathfrak n}
\newcommand{\ft}{\mathfrak t}

\newcommand{\fs}{\mathfrak s}
\newcommand{\fz}{\mathfrak z}
\newcommand{\divisor}{\mathfrak D}
\newcommand{\fL}{\mathfrak L}

\theoremstyle{plain}
\newtheorem{theorem}{Theorem}[section]
\newtheorem{proposition}[theorem]{Proposition}
\newtheorem{lemma}[theorem]{Lemma}
\newtheorem{corollary}[theorem]{Corollary}
\newtheorem{conjecture}[theorem]{Conjecture}

\theoremstyle{definition}
\newtheorem{definition}[theorem]{Definition}

\theoremstyle{remark}
\newtheorem{remark}[theorem]{Remark}
\newtheorem{remarks}[theorem]{Remarks}

\newcommand\fm{{\mathfrak m}}
\newcommand\fp{{\mathfrak p}}
\newcommand\fq{{\mathfrak q}}

\newcommand{\bbD}{\mathbb{D}}
\newcommand{\bbDo}{\mathring{\bbD}}

\title[On the local Langlands duality for Hitchin systems]{On the local Langlands duality for Hitchin systems}

\author{Gurbir Dhillon}
\address{University of California, Los Angeles}
\email{gsd@math.ucla.edu}

\author{Roman Fedorov}
\address{University of Pittsburgh}
\email{fedorov@pitt.edu}

\author{Tony Pantev}
\address{University of Pennsylvania}
\email{tpantev@math.upenn.edu}

\begin{document}

\begin{abstract}
  We formulate the local Langlands duality conjecture for $G$-Higgs bundles, where $G$ is a split reductive group over a field. We prove it over the locus in the Hitchin base where the cameral covers are formally smooth. This is done by identifying the relevant stacks with commutative group stacks and using a version of the Cartier duality. We work over a field of characteristic zero but we expect that our results and their proofs hold outside of ``bad characteristics'' for $G$.
\end{abstract}

\maketitle

\tableofcontents

\section{Introduction and main results}
\subsection{Local Langlands duality for Hitchin systems} Let $\kk$ be a field of characteristic zero. Let $\bbD:=\Spec\kk\dbr t$ be the formal disc and $\bbDo:=\Spec\kk\dpr t$ be the punctured formal disc. Let $\Omega^1_\bbD$ denote the canonical line bundle of $\bbD$ so that $\Gamma(\bbD,\Omega^1_\bbD)=\kk\dbr t\,dt$. Assume that $G$ is a split reductive $\kk$-group. \emph{A $G$-Higgs bundle\/} on $\bbD$ is a pair $(\cE,\Phi)$, where $\cE$ is a $G$-torsor (a.k.a.\ a principal $G$-bundle) on $\bbD$, $\Phi\in H^0(\bbD,\ad\cE\otimes_{\cO_\bbD}\Omega^1_\bbD)$ is a Higgs field on $\cE$. To the group $G$ we associate its affine spherical Steinberg stack $\St_{G,\Omega^1_\bbD}$ classifying collections $(\cE_1,\cE_2,\Phi_1,\Phi_2,s)$ where $(\cE_i,\Phi_i)$ are $G$-Higgs bundles on $\bbD$, $s$ is an isomorphism between their restrictions to $\bbDo$. This is the stack of modifications of $G$-Higgs bundles. We can also view $\St_{G,\Omega^1_\bbD}$ as the stack of $G$-Higgs bundles on the formal bubble $\bbD\bigcup_{\bbDo}\bbD$.

Note that $\St_{G,\Omega^1_\bbD}$ has non-trivial derived structure (see Section~\ref{sect:HitchinKostant}). We work in the setting of spectral algebraic geometry (see~\cite{LurieSAG}). In Section~\ref{sect:St} we will see that $\St_{G,\Omega^1_\bbD}$ is the quotient of a spectral ind-scheme by the arc group $L^+G$.

Of course $\Omega^1_\bbD$ can be trivialized, so we can view an $\Omega^1_\bbD$-valued Higgs field simply as a section of $\ad\cE$. However, such simplifications should be done judiciously as $\Omega^1_\bbD$ cannot be trivialized $\Aut^0(\bbD)$-equivariantly, where $\Aut^0(\bbD)$ is the $\kk$-group scheme of automorphisms of $\bbD$ preserving the origin. We will elaborate on this in Section~\ref{sect:Equivariance}.

Let $\check G$ stand for the Langlands dual group of $G$. Let $L^+\gms\kk$ be the $\kk$-group scheme of arcs of $\gms\kk$. Then $\Aut^0(\bbD)$ acts on $L^+\gms\kk$ and we put $\widetilde\Aut:=L^+\gms\kk\rtimes\Aut^0(\bbD)$. The group scheme $\widetilde\Aut$ acts on $\St_G$, where $L^+\gms\kk$ acts on Higgs fields by scaling. We conjecture that there is an $\widetilde\Aut$-equivariant equivalence of stable $\infty$-categories
\[
  \Coh(\St_{\check G,\Omega^1_\bbD})\simeq\Coh(\St_{G,\Omega^1_\bbD}).
\]
This conjecture goes back to~\cite[Sect.~7.9]{BezrukavnikovFinkelbergMirkovic}. We will make this conjecture more precise in Sections~\ref{sect:MainConj} and~\ref{sect:MainConj2} below. Recently, this conjecture received additional attention because of its relation with Braverman--Finkelberg--Nakajima triples, see~\cite{BravermanFinkelbergNakajima},~\cite[Conj.~1.6]{CautisWilliamsCoulomb}, and Section~\ref{sect:St} below.

\subsection{Hitchin morphisms and Hitchin sections}\label{sect:HitchinKostant}
Set $\fg:=\Lie(G)$. If $\cX$ is a $\kk$-stack or a scheme, we will write $L^+\cX$ for the corresponding stack (or the scheme) of arcs and $L\cX$ for the stack (or the ind-scheme) of loops (see Section~\ref{sect:LoopsArcs} for precise definitions). From now on we will work with ``untwisted'' Higgs bundles, that is, with the stack $\Higgs_G(\bbD)$ classifying pairs $(\cE,\Phi)$, where $\cE$ is a $G$-torsor on $\bbD$, $\Phi\in H^0(\bbD,\ad\cE)$. Similarly, $\St_G$ is the ``untwisted'' affine spherical Steinberg stack. The corresponding results about Higgs bundles twisted by $\Omega^1_\bbD$ then follow formally from an equivariance property, see Section~\ref{sect:Equivariance}.

We have isomorphisms (see Section~\ref{sect:Higgs})
\[
  \Higgs_G(\bbD)\simeq L^+\fg/L^+G\simeq L^+(\fg/G),\qquad
  \Higgs_G(\bbDo)\simeq L(\fg/G),
\]
where $\Higgs_G(\bbDo)$ stands for the stack of $G$-Higgs bundles on $\bbDo$. Set
\[
  \Hitch_G(\bbD):=L^+(\fg/\!/G),\quad
  \Hitch_G(\bbDo):=L(\fg/\!/G),
\]
where $\fg/\!/G\approx\A_\kk^l$ is the GIT quotient (a.k.a.\ the Chevalley base) and $l$ is the rank of $G$. We have the $\widetilde\Aut$-equivariant Hitchin morphisms
\[
  h_{G,\bbD}\colon\Higgs_G(\bbD)\to\Hitch_G(\bbD)\text{ and }h_{G,\bbDo}\colon\Higgs_G(\bbDo)\to\Hitch_G(\bbDo)
\]
induced by the $\gms\kk$-equivariant morphism $\fg/G\to\fg/\!/G$.

Consider the spectral scheme
\begin{equation}\label{eq:sp}
  \Hitch_G^{(2)}:=\Hitch_G(\bbD)\times_{\Hitch_G(\bbDo)}\Hitch_G(\bbD).
\end{equation}
We have an $\widetilde\Aut$-equivariant morphism induced by $h_{G,\bbD}$ and $h_{G,\bbDo}$
\[
  h_G^{(2)}\colon\St_G=\Higgs_G(\bbD)\times_{\Higgs_G(\bbDo)}\Higgs_G(\bbD)\to\Hitch_G^{(2)}.
\]
Clearly, $\Hitch_G^{(2)}$ has non-trivial derived (or rather spectral) structure, thus $\St_G$ has non-trivial spectral structure as well.

We have a Kostant section $\fg/\!/G\to\fg$ of the projection $\fg\to\fg/\!/G$. This section factors through the open subscheme $\fg^{reg}$ of regular elements in $\fg$. The Kostant section induces a section $\kappa_{G,\bbD}\colon\Hitch_G(\bbD)\to\Higgs_G(\bbD)$ of $h_{G,\bbD}$ and a section $\kappa_{G,\bbDo}\colon\Hitch_G(\bbDo)\to\Higgs_G(\bbDo)$ of $h_{G,\bbDo}$. We call these sections \emph{the Hitchin sections\/}.

\subsection{Affine spherical Whittaker ind-scheme}
We define the space $\Whit_G$ as
\[
  \Whit_G:=\Hitch_G(\bbDo)\times_{\Higgs_G(\bbDo)}\Higgs_G(\bbD),
\]
where the morphism $\Hitch_G(\bbDo)\to\Higgs_G(\bbDo)$ is the Hitchin section $\kappa_{G,\bbDo}$. We will see in Section~\ref{sect:Whittaker} that $\Whit_G$ is, in fact, a spectral ind-scheme (see Proposition~\ref{pr:Whit}). This ind-scheme parameterizes triples $(\cE,\Phi,s)$, where $(\cE,\Phi)$ is a $G$-Higgs bundle on $\bbD$, $s$ is an isomorphism from $\kappa_{G,\bbDo}\bigl(h_{G,\bbDo}((\cE,\Phi)|_{\bbDo})\bigr)$ to $(\cE,\Phi)|_{\bbDo}$, that is, a trivialization of $\cE|_{\bbDo}$ taking $\Phi$ to the Kostant slice. It seems plausible that $\Whit_G$ is classical (that is, has trivial derived structures), see Remark~\ref{rem:WhittakerRed} that also explains the terminology.

\subsection{The main conjecture}\label{sect:MainConj}
Recall that $\kk$ is a field of characteristic zero and $\check G$ is the Langlands dual group of $G$. We choose compatible pinnings of both groups (see Section~\ref{sect:pinning}). We choose an Ad-invariant non-degenerate symmetric bilinear form on $\fg$, which induces an Ad-invariant non-degenerate symmetric bilinear form on $\Lie(\check G)$. We use the form to identify the Hitchin bases for $G$ and $\check G$. From now on, we suppress $G$ and $\check G$ from the notation of Hitchin bases, denoting both by $\Hitch(\bbD)$. Using the formalism of ind-geometric stacks developed in~\cite{CautisWilliamsIndGeometric}, we will explain in Section~\ref{sect:HiggsStWhit} how to make sense of the categories of coherent sheaves on $\Higgs_G(\bbD)$, $\Whit_G$, and $\St_G$. We have actions of the monoidal category $\Coh(\St_G)$ on the categories $\Coh(\Higgs_G(\bbD))$ and $\Coh(\Whit_G)$ (see Section~\ref{sect:ConvActions}).

Let the double cover $\widehat\Aut$ be defined by the cartesian diagram
\[
\begin{CD}
  L^+\gm @>t\,\mapsto t^2>> L^+\gm\\
   @VVV @VVV\\
  \widehat\Aut @>>> \widetilde\Aut.
\end{CD}
\]
Our main conjecture is the following (see Conjecture~\ref{conj:Main2}).

\begin{conjecture}\label{conj:Main}
  (i) There is an $\widehat\Aut$-equivariant monoidal equivalence of categories
  \begin{equation}\label{eq:EquivConj}
    \Coh(\St_G)\simeq\Coh(\St_{\check G}).
  \end{equation}

  (ii) There is an $\widehat\Aut$-equivariant equivalence of categories
  \begin{equation}\label{eq:EquivConjWhitHiggs}
    \Coh(\Whit_G)\simeq\Coh(\Higgs_{\check G}(\bbD))
  \end{equation}
  intertwining the actions of $\Coh(\St_G)$ and $\Coh(\St_{\check G})$ via the equivalence of part~(i).

  (iii) The above equivalences can be made $\widetilde\Aut$-equivariant at the price of losing the monoidality and the compatibility with the action.
\end{conjecture}

\begin{remark}\label{rem:AfterThm}
  Assume that the previous conjecture holds.

  (i) Let $H\subset\widehat\Aut$ be a $\kk$-subgroup scheme. Since the equivalence~\eqref{eq:EquivConj} is $\widehat\Aut$-equivariant, we obtain an equivalence between the categories of $H$-equivariant coherent sheaves.

  (ii) We have a subgroup $\gms\kk\times\gms\kk\subset\widetilde\Aut$, where the first copy of $\gms\kk$ acts on Higgs fields by scaling, while the second copy acts on $\bbD$ by loop rotation. Cautis and Williams have constructed the so-called Koszul t-structure on $\Coh^{\gms\kk\times\gms\kk}(\St_G)$ such that the convolution is t-exact. They conjecture a t-exact monoidal equivalence
  \[
    \Coh^{\gms\kk\times\gms\kk}(\St_G)\simeq\Coh^{\gms\kk\times\gms\kk}(\St_{\check G}).
  \]
  Moreover, they describe the simple objects and have a prediction about their matching under the equivalence. This is slightly inconsistent with our conjecture as we only predict a monoidal equivalence for subgroups $H\subset\widehat\Aut$. Thus, we expect that~\cite[Conj.~1.6]{CautisWilliamsCoulomb} has to be modified, e.g., by changing the action of $\gms\kk\times\gms\kk$ on the blocks (cf.~the proof of Lemma~\ref{lm:regQCoh}).

  (iii) Let $\ell$ be an $\Aut^0(\bbD)$-equivariant line bundle on $\bbD$. As explained in Section~\ref{sect:Equivariance}, we obtain equivalences of categories of coherent sheaves on the $\ell$-valued affine spherical Steinberg stacks, moduli of $\ell$-valued Higgs bundles, and $\ell$-valued affine Whittaker spherical ind-schemes similar to the equivalence of Conjecture~\ref{conj:Main}. In particular, we obtain $\widetilde\Aut$-equivariant equivalences
  \begin{equation}\label{eq:EquivConjOmega}
    \Coh(\St_{G,\Omega_\bbD^1})\simeq\Coh(\St_{\check G,\Omega_\bbD^1})\text{ and }
    \Coh(\Whit_{G,\Omega_\bbD^1})\simeq\Coh(\Higgs_{\check G,\Omega_\bbD^1}(\bbD)).
  \end{equation}

  (iv) Let $X$ be a smooth projective curve over $\kk$. Let $\Higgs_{G,\Omega_X^1}(X)$ stand for the stack of $\Omega^1_X$-valued $G$-Higgs bundles on $X$. The \emph{global Langlands duality for Hitchin systems\/} predicts an equivalence of categories
  \begin{equation}\label{eq:EquivGlobal}
    \Coh(\Higgs_{G,\Omega_X^1}(X))\simeq\Coh(\Higgs_{\check G,\Omega_X^1}(X)),
  \end{equation}
  see~\cite[Conj.~2.5]{DonagiPantev}. A factorizable version of $\Coh(\St_{G,\Omega^1_\bbD})$ acts on $\Coh(\Higgs_{G,\Omega^1_X}(X))$ and we expect the equivalence~\eqref{eq:EquivGlobal} to be compatible with the actions and the equivalence~\eqref{eq:EquivConjOmega}. On the other hand, Conjecture~\ref{conj:Main}(ii) should be viewed as a ``non-compact'' version of~\eqref{eq:EquivGlobal}. Note that we are forced to break the symmetry and replace $\Higgs_G(\bbD)$ with the stack $\Whit_G$ of ``Higgs bundles with compact support''. It seems plausible that the proof of Conjecture~\ref{conj:Main} will help with the proof of~\eqref{eq:EquivGlobal}, cf.~Remark~\ref{rem:DP}.
\end{remark}

\subsection{Main results}\label{sect:MainRes}
Let $G$ and $\check G$ be compatibly pinned Langlands dual reductive groups over a field $\kk$ of characteristic zero (see Section~\ref{sect:pinning}). We choose an Ad-invariant non-degenerate symmetric bilinear form on $\fg=\Lie(G)$. Let $T\subset G$ be the maximal torus provided by the pinning.

Let $K\supset\kk$ be a field extension and consider the formal scheme $\overline\bbD_K:=\Spf K\dbr t$. Let $\mathbf b$ be a $K$-point of $\Hitch(\bbD)=L^+(\fg/\!/G)=L^+(\ft/\!/W)$, where $\ft:=\Lie(T)$ and $W$ is the Weyl group of $G$. We can view $\mathbf b$ as a morphism $\overline\bbD_K\to\ft/\!/W$. Consider the \emph{cameral cover\/}
\[
  \overline C_{\mathbf b}:=\overline\bbD_K\times_{\ft/\!/W}\ft.
\]
This is a finite $W$-cover of $\overline\bbD_K$ (see Section~\ref{sect:Cameral} for more details). Let $\Hitch^{sm}(\bbD)$ be the locus in $\Hitch(\bbD)$ where the cameral cover is formally smooth. We will see in Section~\ref{sect:Cameral} that $\Hitch^{sm}(\bbD)$ is open in $\Hitch(\bbD)$ and that its complement has codimension 2 in $\Hitch(\bbD)$ (unless $G$ is a torus, in which case $\Hitch^{sm}(\bbD)=\Hitch(\bbD)$). Recall from~\eqref{eq:sp} the spectral Hitchin base $\Hitch^{(2)}:=\Hitch_G^{(2)}$. Set
\[
\begin{split}
  \St_G^{sm}&:=\St_G\times_{\Hitch^{(2)}}\Hitch^{sm}(\bbD),\\
  \Higgs_G^{sm}(\bbD)&:=\Higgs_G(\bbD)\times_{\Hitch(\bbD)}\Hitch^{sm}(\bbD),\\
  \Whit_G^{sm}&:=\Whit_G\times_{\Hitch(\bbD)}\Hitch^{sm}(\bbD).
\end{split}
\]
The morphism $\Hitch^{sm}(\bbD)\to\Hitch^{(2)}$ in the definition of $\St_G^{sm}$ is the composition of the open embedding $\Hitch^{sm}(\bbD)\to\Hitch(\bbD)$ with the diagonal embedding. By Lemma~\ref{lm:PropWhitSm}(iii) $\Whit^{sm}_G$ is a classical ind-scheme. By Lemma~\ref{lm:PropWhitSm}(iv) $\St_G^{sm}$ is classical as opposed to $\St_G$. The category $\Coh(\St_G^{sm})$ also carries a monoidal structure and acts on $\Coh(\Higgs^{sm}_G(\bbD))$ and on $\Coh(\Whit^{sm}_G)$, see Section~\ref{sect:ProofOfMainResults}. The compatibility of the convolutions and actions is the content of Proposition~\ref{pr:ConvOnSm}.

We expect the equivalences of Conjecture~\ref{conj:Main} to be linear over the Hitchin bases, so that they can be restricted to any subscheme of the Hitchin base. Therefore the following theorem, which is the main result of the paper, corroborates Conjecture~\ref{conj:Main}.
\begin{theorem}\label{th:Main1}
  (i) There is a monoidal $\widehat\Aut$-equivariant equivalence of categories
  \begin{equation}\label{eq:MonEquivThm}
    \Coh(\St^{sm}_G)\xrightarrow{\sim}\Coh(\St^{sm}_{\check G}).
  \end{equation}
  This equivalence is t-exact with respect to the usual t-structure.

  (ii) There is a t-exact $\widehat\Aut$-equivariant equivalence of categories
  \begin{equation}\label{eq:MonEquivThm2}
    \Coh(\Whit^{sm}_G)\xrightarrow{\sim}\Coh(\Higgs^{sm}_{\check G}(\bbD)).
  \end{equation}
  This equivalence is compatible with the actions of $\Coh(\St^{sm}_G)$ and of $\Coh(\St^{sm}_{\check G})$ and the equivalence of part~(i).

  (iii) The equivalences of plain categories in parts~(i) and~(ii) can be made $\widetilde\Aut$-equivariant by changing the equivariance datum.
\end{theorem}
This theorem is Theorem~\ref{th:Main2} below.
\begin{remark}\label{rem:DP}
  The global Langlands duality for Hitchin systems (see Remark~\ref{rem:AfterThm}(iv)) has been proved by Ron Donagi and the third author in~\cite{DonagiPantev} over the locus of smooth cameral covers in the Hitchin base. The proof uses analytical methods. It seems plausible that the same results can be obtained by using the above theorem.
\end{remark}

We have a stronger result in the case of $\GL_n$. Let $\mathbf b$ be a $K$-point of $\Hitch_{\GL_n}(\bbD)=L^+(\ft/\!/S_n)$, where the permutation group $S_n$ is the Weyl group of $\GL_n$. We can view $\mathbf b$ as a morphism $\overline\bbD_K\to\ft/\!/S_n$. Consider the \emph{spectral cover\/}
\[
  \overline\Sigma_{\mathbf b}:=\overline\bbD_K\times_{\ft/\!/S_n}(\ft/\!/S_{n-1}).
\]
The locus $\Hitch^{smsp}(\bbD)$ of formally smooth spectral covers is larger than the locus of formally smooth cameral covers when $n>2$, see Section~\ref{sect:SpectralCovers}. In the case of $\GL_n$ we have an analogue of Theorem~\ref{th:Main1} over the locus $\Hitch^{smsp}(\bbD)$, see Theorem~\ref{th:GLn}.

\subsection{Structure of the paper and outline of the proof of Theorem~\ref{th:Main1}}
In Section~\ref{sect:ConvGen} we first recall the definition and various properties of ind-geometric stacks following~\cite{CautisWilliamsIndGeometric,CautisWilliamsTamely}. We also recall the definitions of coherent and ind-coherent sheaves. Then we discuss torsors, loops, and affine Grassmannians in the spectral setting.

We start Section~\ref{sect:HiggsStWhit} with some generalities on reductive groups. In particular, we recall the definition of the Kostant section and the universal regular centralizer, which is a smooth group scheme $\bZ_G$ over $\fg/\!/G$. Then we review the stacks $\Higgs_G(\bbD)$, $\St_G$, and $\Whit_G$ and discuss properties of these stacks. In particular, we show that they are coherent ind-geometric stacks so that we can talk about categories of coherent sheaves on them. We define the monoidal structure on $\Coh(\St_G)$ and the actions of this category on $\Coh(\Higgs_G(\bbD))$ and on $\Coh(\Whit_G)$. We finish the section by formulating the main conjecture precisely.

In Section~\ref{sect:HiggsCentralizers} we identify the locus of regular Higgs bundles (that is, the pairs $(\cE,\Phi)$ such that $\Phi(0)\in\fg^{reg}/G$) in $\Higgs_G(\bbD)$ with the classifying stack $BL^+\bZ_G$, where $L^+\bZ_G$ is the $\Hitch(\bbD)$-group scheme of arcs of the regular centralizer. The corresponding locus in $\Whit_G$ is identified with the ``affine Grassmannian'' $L^\flat\bZ_G/L^+\bZ_G$, where $L^\flat\bZ_G$ is the base change to $\Hitch(\bbD)$ of the $\Hitch(\bbDo)$-group ind-scheme of loops of $\bZ_G$. Let $\St_G^{reg,reg}$ be the stack of modifications of regular Higgs bundles and let $\St_G^{reg,reg,\Delta}$ be its base change to the classical locus of $\Hitch^{(2)}$. We show that $\St_G^{reg,reg,\Delta}\simeq L^+\bZ\backslash L^\flat\bZ/L^+\bZ$. We then discuss smooth cameral covers. The main result of the section is Proposition~\ref{pr:sm}. In particular, we prove that
\[
  \Higgs^{sm}_G(\bbD)\simeq BL^+\bZ|_{\Hitch^{sm}(\bbD)}\text{ and }\Whit^{sm}_G\simeq(L^\flat\bZ/L^+\bZ)|_{\Hitch^{sm}(\bbD)}.
\]

Section~\ref{sect:VersionContouCarrere} is essentially independent of the rest of the paper. We construct a perfect pairing between certain group schemes that generalizes the Contou-Carr\`ere pairing between $L\gms\kk$ and itself. The main result of this section is Theorem~\ref{th:CartierCovers}. This section is characteristic free; we work over an arbitrary noetherian base.

To prove our main theorems, we will have to construct a perfect pairing between $L^\flat\bZ_G$ and $L^\flat\bZ_{\check G}$ in the indecomposable rank 1 cases $G=\check G=\GL_2$ and $G=\PGL_2$, $\check G=\SL_2$. To this end, we need to describe $L^\flat\bZ_G$ and $L^+\bZ_G$, where $G=\GL_2$, $\SL_2$, or $\PGL_2$, as invariants and coinvariants of the $W$-action on certain group ind-schemes $\bL$, $\bL^+$, to which Theorem~\ref{th:CartierCovers} can be applied. These descriptions are obtained in Propositions~\ref{pr:LoopsSingleRootVanishing+} and~\ref{pr:LoopsSingleRootVanishing}, which are the main results of Section~\ref{sect:RankOne}. We reduce them to key lemmas that are proved in Section~\ref{sect:ProofKeyLemmas}. In the case $G=\PGL_2$ the proof is very delicate.

In Section~\ref{sect:CartierHitchin} we will use Theorem~\ref{th:CartierCovers} to construct a perfect pairing between
\[
  L^\flat\bZ_G|_{\Hitch^{sm}(\bbD)}\text{ and }L^\flat\bZ_{\check G}|_{\Hitch^{sm}(\bbD)}
\]
such that $L^+\bZ_G$ and $L^+\bZ_{\check G}$ are each other's orthogonal complements (see Theorem~\ref{th:Cartier}). The equivalences~\eqref{eq:MonEquivThm} and~\eqref{eq:MonEquivThm2} are then obtained in Section~\ref{sect:EquivCat} by applying a generalization of results of Dima Arinkin and Joshua Mundinger~\cite{ArinkinMundinger2025Cartier} (see Theorem~\ref{th:FM}) and a calculation showing that integral transforms preserve convolutions compatibly with actions (see Theorem~\ref{th:GenConv}). We have a slightly stronger result in the $\GL_n$ case (see Theorem~\ref{th:GLn}).

In Section~\ref{sect:FiniteChar} we discuss extending our results to finite characteristic. Finally in Section~\ref{sect:NotationIndex}, for the reader's convenience, we list the notation used in the paper.

\subsection{Relation to the local geometric Langlands equivalence}\label{sect:RelGLC}
Assume that $\kk$ is the field of complex numbers. Let $\Mod_G$ be the stack parameterizing triples $(\cE_1,\cE_2,s)$, where $\cE_i$ are $G$-torsors on $\bbD$, $s$ is an isomorphism of their restrictions to $\bbDo$. Let $\ModLoc_G$ be the stack classifying collections $(\cE_1,\cE_2,\nabla_1,\nabla_2,s)$, where $(\cE_i,\nabla_i)$ are de Rham $G$-local systems on $\bbD$, $s$ is an isomorphism of their restrictions to $\bbDo$. One of the forms of the unramified local Langlands duality is the equivalence (see~\cite[Thm.~12.3.3]{ArinkinGaitsgory}, and also~\cite[Thm.~5]{BezrukavnikovFinkelberg2026Satake} and~\cite{GLC2})
\[
  \Dmod(\Mod_G)\simeq\Coh(\ModLoc_{\check G}),
\]
where the LHS is a certain category of D-modules on $\Mod_G$. Since $T^*\Mod_G=\St_G$ (see Remark~\ref{rem:Cotangent}), in the classical limit $\Dmod(\Mod_G)$ becomes $\Coh(T^*\Mod_G)=\Coh(\St_G)$. On the other hand, the classical limit of $\ModLoc_{\check G}$ is $\St_{\check G}$, so we recover the equivalence~\eqref{eq:EquivConj}.

Next, the Fundamental Local Equivalence (see~\cite[II, Sect.~0.2.2]{GLC2}) is the equivalence of categories
\[
  \hat\fg-\mathrm{mod}^{L^+G}_{crit}\simeq\Coh(\Op_{\check G}^{mon-free}(\bbD)).
\]
Here $\hat\fg$ is the affine Kac--Moody Lie algebra corresponding to $\fg$, and the LHS is a category of its representations on the critical level that are integrable to $L^+G$, while $\Op_{\check G}^{mon-free}(\bbD)$ is the ind-scheme of $\check G$-local systems on $\bbD$ with an oper structure on $\bbDo$. Let us pass to the classical limit. In the LHS we get the category of coherent sheaves on the Hamiltonian reduction
\[
  \fg^\vee\dpr t\,dt/\!/_0L^+G\approx \fg\dbr t/L^+G=\Higgs_G(\bbD).
\]
On the other hand, the classical limit of $\Op_{\check G}^{mon-free}(\bbD)$ is $\Whit_{\check G}$ (cf.~Remark~\ref{rem:WhittakerRed}). We obtain~\eqref{eq:EquivConjWhitHiggs} up to switching $G$ and $\check G$.

\subsection{Future directions}\label{sect:Future}
Recall from Remark~\ref{rem:AfterThm}(ii) the conjecture~\cite[Conj.~1.6]{CautisWilliamsCoulomb} of Cautis and Williams. This conjecture is closely related to our main conjecture. The next step in proving these conjectures is the following weaker version (see~\cite[Conj.~1.7]{CautisWilliamsCoulomb}): there is a monoidal fully faithful functor
\begin{equation}\label{eq:SatakeFun}
    \cH\colon\Rep^f(G)\to\Coh^{\gm\times\gm,\heartsuit}(\St_{\check G}),
\end{equation}
where $\Rep^f$ stands for the category of finite-dimensional representations. Cautis and Williams also have a prediction about the matching of the simple objects. This conjecture has been proved for $G=\GL_n$ in~\cite{Liang2026SatakeA}. We will construct the functor $\cH$ as follows. Assume for simplicity that~$G$ is of adjoint type and denote by $\MH(\bullet)$ the abelian category of Saito's pure polarizable rational Hodge modules (see~\cite{SaitoPolarizable,SaitoMixed}). Then by~\cite[Thm.~1 and what follows]{FedorovSatake} we have a monoidal equivalence of categories
\begin{equation}\label{eq:HodgeSatake}
    \Rep^f_\Q(G_\Q)\boxtimes\MH(\Spec\C)\xrightarrow{\simeq}
    \MH^{L^+\check G}(L\check G/L^+\check G)=\MH(\Mod_{\check G}).
\end{equation}
Here $G_\Q$ is the split $\Q$-form of $G$. Recall that Hodge modules are D-modules with good filtrations. Taking the associated graded, we get a functor
\[
    \MH(\Mod_{\check G})\xrightarrow{\gr}\Coh^{\gm\times\gm}(T^*\Mod_{\check G})=
    \Coh^{\gm\times\gm}(\St_{\check G})
\]
(see Remark~\ref{rem:Cotangent}). The construction of this functor, which is work in progress by the authors, is non-trivial because the ind-scheme $LG/L^+G$, while being formally smooth, cannot be written as a colimit of smooth schemes. An explicit calculation using various properties of Hodge modules shows that this functor is monoidal and lands in the heart of the t-structure of Cautis and Williams. Once the functor $\gr$ becomes available, we compose it with~\eqref{eq:HodgeSatake}, restrict to $\Rep_\Q^f(G_\Q)$ and tensor with $\C$ to obtain the functor~\eqref{eq:SatakeFun}.

The remaining work is to show that the functor is fully faithful and to identify the images of irreducible representations. Our main Theorem~\ref{th:Main1} will be a crucial ingredient in this calculation.

\subsection{Finite characteristic} We expect our conjecture, results, and their proofs to hold outside of ``bad characteristics'' for $G$. More precisely, for Conjecture~\ref{conj:Main} we require that the characteristic of $\kk$ is very good for all Levi subgroups of $G$ and for the results we need it to be very good for $G$ and not equal to 2. In this case, one has to work with simplicial or animated rings. Unfortunately, the results we need (notably, the results from~\cite{CautisWilliamsIndGeometric,CautisWilliamsTamely,GaitsgoryRozenblyumDGIndschemes}) are not yet available in this setup, so our claims are somewhat speculative. See Section~\ref{sect:FiniteChar} for details.

\subsection{Acknowledgements} The authors would like to thank Dima Arinkin, Roman Bez\-ru\-kav\-ni\-kov, Dennis Gaitsgory, and Harold Williams for useful conversations. We also thank Dima Arinkin and Joshua Mundinger for sharing an early version of their manuscript~\cite{ArinkinMundinger2025Cartier}. G.D. was supported by NSF grants nos.~2103387 and 2502740. R.F.~was partially supported by the NSF DMS grants 1764391, 2001516, and 2402553. T.P.~was partially supported by the NSF FRG grant DMS-2245099. This project started when Dima Arinkin and R.F.~stayed at the Max Planck Institute for Mathematics in Bonn in 2018. A~part of the work was done when R.F.~and G.D.~stayed at the Max Planck Institute for Mathematics in Bonn in 2023.

\subsection{AI use} The arguments of the paper were found and written by the authors, with the exceptions of Lemma~\ref{lm:IdealsPrincipal}, a part of Lemma~\ref{lm:GrRepresented}, Section~\ref{sect:GenConvAct}, and the notation index, which were obtained by AI. The authors have reviewed those arguments and attest to their correctness.

\section{Conventions and generalities}\label{sect:ConvGen}
We work in the spectral setting. However, most of our geometric objects turn out to be classical. In particular, we work in the classical setting in Section~\ref{sect:VersionContouCarrere} and all the geometric objects considered in Sections \ref{sect:RankOne}--\ref{sect:CartierHitchin} turn out to be classical. We follow the conventions from~\cite{CautisWilliamsIndGeometric,CautisWilliamsTamely,CautisWilliamsCoulomb} which, in turn, follow~\cite{LurieHTT,LurieHA,LurieSAG}. We prefer to reserve the words ``ring'' and ``algebra'' for ordinary objects, saying explicitly ``spectral ring/algebra'' when the object is not necessarily classical.

\subsection{Ind-geometric stacks}\label{sect:IndGeomStacks}
The notion of an \emph{ind-geometric stack\/} developed in~\cite{CautisWilliamsIndGeometric} is a generalization of both ind-schemes and geometric stacks. All our geometric objects are ind-geometric stacks, so we recall the definitions.

\begin{enumerate}
  \item A category means an $\infty$-category (more precisely, an $(\infty,1)$-category). We write $\tau_{\le n}(\cC)$ for the full subcategory of $n$-truncated objects in an $\infty$-category $\cC$.
  \item The category $\CAlg$ of spectral rings is the category of commutative algebra objects in the category of connective spectra. Thus $\tau_{\le0}\CAlg$ is the category of (ordinary) commutative rings.
  \item Given an object $A\in\CAlg$ we write $\CAlg_A:=\CAlg_{A/}$ for the category of spectral $A$-algebras.
  \item We often fix an (ordinary) noetherian base ring $\kk$ containing $\Q$. In most cases this base will be a field.
  \item A $\kk$-prestack is a functor from $\CAlg_\kk$ to the category of spaces. A $\kk$-prestack is a $\kk$-stack if it is a sheaf in the fpqc topology. We write $\Spec$ for the Yoneda embedding of $\CAlg_\kk$ into the category of $\kk$-stacks.
  \item A $\kk$-stack $\cX$ is called \emph{geometric\/} if its diagonal $\cX\to\cX\times\cX$ is affine and there is a faithfully flat morphism $\Spec A\to\cX$, where $A\in\CAlg_\kk$. A morphism of $\kk$-stacks $\cX\to\cY$ is called geometric if for any morphism $\Spec A\to\cY$, the fiber product $\cX\times_\cY\Spec A$ is geometric (see~\cite[Sect.~3.1]{CautisWilliamsIndGeometric} and~\cite[Ch.~9]{LurieSAG}).
  \item A geometric stack $\cX$ is called \emph{$n$-truncated\/} if there is an fpqc cover $\Spec A\to\cX$, where $A$ is $n$-truncated. A geometric stack is called \emph{truncated\/} if it is $n$-truncated for some $n$ and \emph{classical\/} if it is 0-truncated (see~\cite[Def.~3.4]{CautisWilliamsIndGeometric}).
  \item A $\kk$-prestack $\cX$ is \emph{convergent} if for all $A\in\CAlg_\kk$ the natural morphism $\cX(A)\to\lim\cX(\tau_{\le n}A)$ is an isomorphism. A $\kk$-stack is convergent if it is convergent as a prestack (see~\cite[Sect.~3.8]{CautisWilliamsIndGeometric}). An \emph{ind-geometric $\kk$-stack\/} is a convergent stack that can be written as a colimit of truncated geometric stacks along closed immersions. Such a presentation is called \emph{reasonable\/} if all structure morphisms are almost finitely presentable. An ind-geometric stack is called \emph{reasonable\/} if such a presentation exists.  An ind-geometric stack is called \emph{$n$-truncated\/} if these geometric stacks can be chosen $n$-truncated. It is called \emph{truncated\/} if it is $n$-truncated for some $n$. An ind-geometric stack is called \emph{classical\/} if it is 0-truncated. Note that a geometric stack is ind-geometric (see~\cite[Sect.~4.1]{CautisWilliamsIndGeometric}).
  \item An ind-scheme is a colimit of a countable sequence of spectral schemes along closed immersions. An ind-scheme is an ind-geometric stack if it is convergent and these spectral schemes can be chosen truncated, quasicompact, and semi-separated.
  \item A spectral $A$-algebra $B$ is \emph{strictly tamely presentable\/} if for all $n$, $\tau_{\le n}B$ can be written as a filtered colimit of finitely $n$-presentable spectral $A$-algebras (that is, of compact objects of $\tau_{\le n}\CAlg_A$) such that $\tau_{\le n}B$ is flat over these algebras (see~\cite[Def.~3.2]{CautisWilliamsTamely}). An affine morphism $\cX\to\cY$ is strictly tamely presentable if for any $\Spec A\to\cY$ the coordinate ring of $\Spec A\times_\cY\cX$ is a strictly tamely presentable $A$-algebra. A geometric morphism $\cX\to\cY$ is \emph{tamely presentable\/} if for all $\Spec A\to\cY$ there is a strictly tamely presentable flat cover $\Spec B\to\Spec A\times_\cY\cX$ such that $B$ is a strictly tamely presentable $A$-algebra (see~\cite[Def.~4.6]{CautisWilliamsTamely}). Finally, an ind-geometric morphism $\cX\to\cY$ is ind-tamely presentable if there is a reasonable presentation $\cX=\colim\cX_\alpha$ and for each $\alpha$ a diagram
      \[
      \begin{CD}
        \cX_\alpha @>>> \cX\\
        @VVV  @VVV\\
        \cY_\alpha @>>> \cY
      \end{CD}
      \]
      with a reasonable geometric substack $\cY_\alpha\subset\cY$ and a tamely presentable left arrow (see~\cite[Def.~5.8]{CautisWilliamsTamely}).
\end{enumerate}

\subsection{Categories of coherent and ind-coherent sheaves on ind-geometric stacks}\label{sect:CohIndCoh}
\begin{enumerate}
  \item Let $A$ be a spectral $\kk$-algebra. A spectral $A$-module $M$ is called \emph{coherent\/} if it is bounded and almost perfect, that is, $\tau^{\ge n}M$ is compact in $\Mod_A^{\ge n}$ for all $n$. If $\cX$ is a truncated geometric stack, then $\Coh(\cX)\subset\QCoh(\cX)$ is the full subcategory whose objects are sheaves $\cF$ such that $f^*\cF$ is coherent for some (equivalently, for any) fpqc cover $f\colon\Spec  A\to\cX$ (see~\cite[Def.~3.5]{CautisWilliamsIndGeometric}).
  \item A spectral $\kk$-algebra $A$ is called \emph{coherent\/} if $H^0(A)$ is an (ordinary) coherent ring and $H^n(A)$ is a finitely presentable $H^0(A)$-module for all $n$. A geometric $\kk$-stack $\cX$ is called locally coherent if there is an fpqc cover $\Spec A\to\cX$ with a spectral coherent $\kk$-algebra $A$. In this case, the standard t-structure on $\QCoh(\cX)$ restricts to a t-structure on $\Coh(\cX)$. The stack $\cX$ is called \emph{coherent} if additionally $\QCoh(\cX)^\heart$ is compactly generated. In this case, it is compactly generated by $\Coh(\cX)^\heart$ (see~\cite[Sect.~3.3]{CautisWilliamsIndGeometric}).
  \item A morphism of stacks $\cX\to\cY$ is called \emph{almost finitely presentable\/} if for any $n$ and any filtered colimit $A=\colim A_\alpha$ in $\tau_{\le n}\CAlg_\kk$, the canonical map $\colim(\cX(A_\alpha))\to\cX(A)\times_{\cY(A)}\colim\cY(A_\alpha)$ is an isomorphism (see~\cite[Sect.~3.6]{CautisWilliamsIndGeometric}).
  \item An ind-geometric stack is called \emph{coherent} if it has a reasonable presentation as a colimit of coherent geometric stacks (\cite[Def.~4.2]{CautisWilliamsIndGeometric}).
  \item For a reasonable ind-geometric stack $\cX$ we have the category $\Coh(\cX)$ of coherent sheaves defined by left Kan extending from geometric stacks. If $\cX=\colim\cX_\alpha$ is any reasonable presentation, then $\Coh(\cX)=\colim\Coh(\cX_\alpha)$ (see~\cite[Sect.~5.1]{CautisWilliamsIndGeometric}).
  \item The category of ind-coherent sheaves $\IndCoh(\cX)$ on a geometric stack $\cX$ is defined as the anti-completion of the category of quasi-coherent sheaves. The categories of ind-coherent sheaves on ind-geometric stacks are defined by left Kan extending from geometric stacks. For an ind-geometric stack $\cX$ we have $\IndCoh(\cX)=\colim\IndCoh(\cX_\alpha)$, whenever $\cX=\colim_\alpha\cX_\alpha$, where $\cX_\alpha$ are truncated geometric stacks and the transition morphisms are closed immersions (see~\cite[Sect.~5.3]{CautisWilliamsIndGeometric}). When $\cX$ is coherent, $\IndCoh(\cX)$ is identified with the ind-completion of the category $\Coh(\cX)$ (see~\cite[Prop.~5.30]{CautisWilliamsIndGeometric}).
  \item For an ind-geometric stack $\cX$, the category $\IndCoh(\cX)$ has a canonical t-structure such that
      \[
        \IndCoh^{\ge0}(\cX)=\colim\IndCoh^{\ge0}(\cX_\alpha)=\colim\QCoh^{\ge0}(\cX_\alpha),
      \]
      see~\cite[Prop.~5.21]{CautisWilliamsIndGeometric} and the discussion after~\cite[Def.~5.10]{CautisWilliamsIndGeometric}. These equivalences are compatible with t-structures. (For the second equivalence, this compatibility follows from the proof of~\cite[Prop.~5.9]{CautisWilliamsIndGeometric}.)
  \item A morphism $\cX\to\cY$ of truncated geometric stacks has \emph{stable coherent pullback\/} if for any truncated geometric stack $\cY'$ and any tamely presentable morphism $\cY'\to\cY$, the pullback along $\cX\times_\cY\cY'\to\cY'$ takes $\Coh(\cY')$ into $\Coh(\cX\times_\cY\cY')$. A geometric $\kk$-stack is \emph{weakly smooth\/} if it is tamely presentable over $\kk$ and the diagonal $\cX\to\cX\times_\kk\cX$ has stable coherent pullback (see~\cite[Def.~4.16]{CautisWilliamsTamely}).
  \item\label{item:admissible} A geometric stack is called \emph{admissible\/} if it admits an affine morphism to a locally noetherian geometric stack (see~\cite[Def.~4.12]{CautisWilliamsTamely}). An ind-geometric stack is called admissible if it can be written as a colimit of admissible truncated geometric stacks along closed immersions. Every admissible ind-geometric stack is coherent (see~\cite[Def.~5.11]{CautisWilliamsTamely} and the following discussion).
\end{enumerate}

\begin{lemma}\label{lm:Coherent}
  Let $\cX\to\cY$ be a quasicompact open embedding of ind-geometric stacks. If $\cY$ is coherent, then $\cX$ is also coherent. If $\cY$ is weakly smooth, then $\cX$ is also weakly smooth.
\end{lemma}
\begin{proof}
  By~\cite[Prop.~5.3.3.3]{LurieHTT} we may assume that $\cX$ and $\cY$ are geometric stacks. Since localizations of spectral coherent rings are coherent, $\cX$ is locally coherent. Denote the embedding by $j\colon\cX\to\cY$ and consider the adjoint pair $j^*\colon\QCoh^\heart(\cY)\rightleftarrows\QCoh^\heart(\cX)\colon H^0(j_*)$. Since $j^*$ is left inverse to $H^0(j_*)$, the functor $H^0(j_*)$ is conservative. Next, by~\cite[Prop.~3.7]{CautisWilliamsIndGeometric} $j_*\colon\QCoh^{\ge0}(\cX)\to\QCoh^{\ge0}(\cY)$ is almost continuous. The truncation functor $\tau^{\le0}$ is continuous by~\cite[9.1.3.2(3)]{LurieSAG}. Thus $H^0(j_*)=\tau^{\le0}\circ j_*$ is continuous. It follows that the images of compact objects of $\QCoh^\heart(\cY)$ under $j^*$ are compact and generate $\QCoh^\heart(\cX)$.

  For the weak smoothness, note that the diagonal of $\cX$ is the base change of the diagonal of $\cY$ via the open embedding $\cX\times_\kk\cX\to\cY\times_\kk\cY$ and the diagonal of $\cY$ has stable coherent pullback.
\end{proof}

\subsection{Quotients and torsors}\label{sect:Quotients}
Let $\cX$ be an ind-geometric stack. Let $\bH$ be a (spectral) affine group scheme or an ind-affine group ind-scheme over $\cX$. An $\bH$-torsor on $\cX$ is an $\cX$-stack $\cE$ with an action $\bH\times_\cX\cE\to\cE$ such that $\cE$ is fppf locally isomorphic to $\bH$ as a stack with an action of $\bH$. The quotient $B\bH:=\cX/\bH$ classifies $H$-torsors: for a test morphism $\mathbf b\colon\Spec R\to\cX$, where $R$ is a spectral ring, $B\bH(R)$ is the $\infty$-groupoid of $\mathbf b^*\bH$-torsors on $\Spec R$.

Assume that $S$ is a classical quasicompact semi-separated scheme and $\bH$ is a classical affine $S$-group scheme. Assume that $X$ is a classical $S$-ind-scheme that is a colimit of classical quasicompact semi-separated $S$-schemes along closed immersions. Let $\bH$ act on $X$. Then $X/\bH$ is a classical ind-geometric stack; see~\cite[Sect.~4.2]{CautisWilliamsIndGeometric} (it is assumed in loc.~cit.\ that $S$ is the spectrum of a noetherian ring but the proof goes through in our generality).

If $S=\Spec R$ is a classical affine scheme with an action of a classical affine group $G$, then  $S/\!/G:=\Spec R^G$ denotes the GIT quotient.

\subsection{Loops and arcs}\label{sect:LoopsArcs} Let $R$ be a spectral ring. Let $\bbD_R:=\Spec R\dbr t$ denote the formal disc over $\Spec R$ and $\bbDo_R:=\Spec R\dpr t$ (where $R\dpr t:=R\dbr t[t^{-1}]$) be the punctured formal disc. We also define $\bbD^{(n)}_R:=\Spec R[t]/t^n$. If $R$ is an ordinary ring, then $\bbD_R$, $\bbDo_R$, and $\bbD_R^{(n)}$ are classical affine schemes. The following lemma is standard.

\begin{lemma}\label{lm:LocTriv}
  Let $R$ be a ring and let $\bH$ be a smooth affine classical group scheme over $\bbD_R$. Let $\cE$ be an $\bH$-torsor over $\bbD_R$. Then there is a smooth cover $\Spec R'\to\Spec R$ such that the pullback of $\cE$ to $\bbD_{R'}$ is trivial.
\end{lemma}
\begin{proof}
  Let $\cE_0$ denote the restriction of $\cE$ to the special fiber $\Spec R\subset\bbD_R$. Let $\Spec R'\to\Spec R$ be a smooth cover such that $(\cE_0)_{R'}$ has a section (which exists because $\cE_0$ itself is smooth over $\Spec R$). By smoothness of $\bH$, for all $n$ we can inductively construct a section $s_n$ of $\cE$ over $\bbD^{(n)}_{R'}$ such that $s_{n+1}$ extends $s_n$. Since $\bH$ is affine, this gives a section of $\cE$ over $\bbD_{R'}$. Thus the pullback of $\cE$ to $\bbD_{R'}$ is trivial.
\end{proof}

Let $\kk$ be an ordinary ring containing $\Q$. As in~\cite[Sect.~2.2]{HilburnRaskin2023Tate} we consider the following functors:
\begin{enumerate}
  \item If $\cX$ is a $\kk$-prestack, we define the $\kk$-prestack $L_\kk^{(n)}\cX$ by $L_\kk^{(n)}\cX(R):=\cX(R[t]/t^n)$.
  \item If $\cX$ is a $\kk$-prestack, we define the $\kk$-prestack $L^+_\kk\cX$ by $L_\kk^+\cX(R):=\cX(R\dbr t)$.
  \item If $\cX$ is a $\kk$-prestack, we define the $\kk$-prestack $L_\kk\cX$ by $L_\kk\cX(R):=\cX(R\dpr t)$.
\end{enumerate}
We call these constructions $n$-jets, arcs, and loops respectively. We usually drop the subscript $\kk$ when we work over a fixed base. Note that these constructions are functorial in $\cX$. The proof of the following lemma is straightforward.
\begin{lemma}\label{lm:L_base_change}
  Let $\Spec R'\to\Spec R$ be a morphism of affine spectral $\kk$-schemes. If $\cX$ is an $R$-prestack, then we have $L_\kk(\cX\times_R\Spec R')\simeq L_\kk\cX\times_{L_\kk\Spec R}L_\kk\Spec R'$. We have a similar statement for $L^+$.
\end{lemma}

\begin{lemma}\label{lm:LoopsRepresented}
  (i) Let $S$ be a spectral affine $\kk$-scheme. Then $L^{(n)}S$ and $L^+S$ are represented by spectral affine schemes. If $S$ is almost finitely presentable over $\kk$, then $LS$ is represented by a spectral ind-affine ind-scheme.

  (ii) Assume additionally that $S$ is classical and smooth over $\kk$. Then $L^{(n)}S$ and $L^+S$ are classical and flat over $S$.
\end{lemma}
\begin{proof}
  (i) When $\kk$ is a field, this is~\cite[Prop.~9.2.4]{GaitsgoryRozenblyumDGIndschemes}. The argument goes through in our generality as well.

  (ii) We note that $L^{(n)}S$ is isomorphic to the total space of a vector bundle over $L^{(n-1)}S$. It follows by induction on $n$ that $L^{(n)}S$ is classical. Since $L^+S$ is the limit of $L^{(n)} S$, it is classical as well. (When $\kk$ is a field, this is~\cite[Prop.~9.2.6]{GaitsgoryRozenblyumDGIndschemes}.) Flatness is also clear.
\end{proof}
We do not know whether $LS$ is classical when $S$ is smooth. When $\kk$ is a field, this is~\cite[Conj.~9.2.10]{GaitsgoryRozenblyumDGIndschemes}. When $S$ is a classical group scheme, this is~\cite[Thm.~9.3.5]{GaitsgoryRozenblyumDGIndschemes}. We will generalize this below to the relative setting.

\subsubsection{Restricted loops and affine Grassmannians}\label{sect:L'} Let $S$ be a classical affine scheme over a noetherian base $\kk$. Let $\bH$ be a classical affine $S$-group scheme. Then we have a morphism of affine ind-schemes $L\bH\to LS$ and we set $L^\flat\bH:=L\bH\times_{LS}L^+S$. We note that if $S=\Spec\kk$, then $L^\flat\bH=L\bH$.

Now assume that $S$ is $\kk$-smooth and $\bH$ is $S$-smooth. Then by Lemma~\ref{lm:LoopsRepresented}(ii) $L^+S$ is classical and $L^+\bH$ is a classical group scheme over $L^+S$.

We consider a version of the affine Grassmannian of $\bH$, namely, $L^\flat\bH/L^+\bH$. In Sections~\ref{sect:VersionContouCarrere}--\ref{sect:CartierHitchin} we will consider other versions of affine Grassmannians.

\begin{proposition}\label{pr:L_classical}
  Let, as above, $\bH$ be a smooth classical affine group scheme over a smooth classical affine $\kk$-scheme $S$. Assume additionally that $\bH$ embeds into $\GL_{N,S}$ for some $N$ in such a way that $\GL_{N,S}/\bH$ is represented by a quasi-affine $S$-scheme. Then

  (i) the affine Grassmannian $L^\flat\bH/L^+\bH$ is a formally smooth ind-scheme ind-finitely presentable over $L^+S$. For a test morphism $\Spec R\to L^+S$ with noetherian $R$, the base change of $L^\flat\bH/L^+\bH$ to $\Spec R$ is classical;

  (ii) $L^\flat\bH$ is a formally smooth ind-group-scheme. For a test morphism $\Spec R\to L^+S$ with noetherian $R$, the base change of $L^\flat\bH$ to $\Spec R$ is classical.
\end{proposition}
\begin{proof}
  (i) Let $\Gr_N$ be the affine Grassmannian of $\GL_{N,\kk}$. The standard interpretation of $\Gr_N$ in terms of lattices shows that $\Gr_N$ is an ind-scheme ind-finitely presentable over $\kk$. Arguing as in the proof of~\cite[Sect.~4.5.1, Lemma]{BeilinsonDrinfeldHitchin}, we construct a locally closed embedding
  \[
    L^\flat\bH/L^+\bH\to\Gr_N\times_\kk L^+S.
  \]
  (Note that the RHS is the affine Grassmannian of $\GL_{N,S}$.)

  We see that $L^\flat\bH/L^+\bH$ is almost ind-finitely presentable over $L^+S$. Next, it is easy to see that  $L^\flat\bH/L^+\bH$ is formally smooth over $L^+S$ (see~\cite[Def.~11.2.1.1]{LurieSAG}). The base change of $L^\flat\bH/L^+\bH$ to $\Spec R$ is formally smooth and almost of ind-finite type over $\Spec R$. Now it is classical by~\cite[Thm.~9.1.6]{GaitsgoryRozenblyumDGIndschemes}. (Note that Gaitsgory and Rozenblyum work over a field but their argument extends to arbitrary noetherian bases of characteristic zero).

  (ii) Formal smoothness is clear. By Lemma~\ref{lm:LoopsRepresented} $L^+\bH$ is classical. Thus the morphism $L^\flat\bH\to L^\flat\bH/L^+\bH$ has classical fibers; now part~(i) implies that the base change of $L^\flat\bH$ to $\Spec R$ is classical. (Cf.~the proof of~\cite[Thm.~9.3.5]{GaitsgoryRozenblyumDGIndschemes}).
\end{proof}

\begin{proposition}\label{pr:L+BG}
  Let, as above, $\bH$ be a smooth classical affine group scheme over a smooth classical affine $\kk$-scheme $S$. Then

  (i) $L^+B\bH\simeq B(L^+\bH)$ as group stacks over $L^+S$.

  (ii) There is a canonical fully faithful embedding of the sub-prestack of $L(B\bH)$ classifying $\bH$-torsors over $\bbDo_{R}$ that are trivial fppf $R$-locally into the stack $B(L\bH)$.
\end{proposition}
\begin{proof}
  (i) For a spectral $\kk$-algebra $R$ and a morphism $\mathbf b\colon\Spec R\to L^+S$ (which is the same as a morphism $\mathbf b'\colon\bbD_R\to S$), we need to construct an equivalence of $\infty$-groupoids of $(\mathbf b')^*\bH$-torsors on $\bbD_R$ and of $\mathbf b^*L^+\bH$-torsors on $\Spec R$. We denote by $\Tors(-,-)$ $\infty$-groupoids of torsors.

  Let $\mathbf b_n\colon\Spec R\to L^{(n)}S$ be the composition of $\mathbf b$ with the truncation $L^+S\to L^{(n)}S$. Let $\mathbf b_n$ correspond to $\mathbf b'_n\colon\bbD^{(n)}_R\to S$. We have the truncation morphism $\mathbf b^*L^+\bH\to\mathbf b_n^*L^{(n)}\bH$ inducing a morphism $\Tors(\Spec R,\mathbf b^*L^+\bH)\to\Tors(\Spec R,\mathbf b_n^*L^{(n)}\bH)$. We claim that
  \[
    \Tors(\Spec R,\mathbf b^*L^+\bH)=\lim_n\Tors(\Spec R,\mathbf b_n^*L^{(n)}\bH).
  \]
  Indeed, we have a morphism from the LHS to the RHS, which is easily seen to be fully faithful. Let  $(\cE_n)\in\lim_n\Tors(\Spec R,\mathbf b_n^*L^{(n)}\bH)$ be a compatible sequence of $\mathbf b_n^*L^{(n)}\bH$-torsors. We obtain an action of $\mathbf b^*L^+\bH$ on the affine scheme $\cE:=\lim_n\cE_n$ and we have to show that there is an fppf cover $\Spec R'\to\Spec R$ such that $\cE_{R'}\simeq(\mathbf b^*L^+\bH)_{R'}$ as schemes with an action of $(\mathbf b^*L^+\bH)_{R'}$. Since the group schemes $\Ker(\mathbf b_{n+1}^*L^{(n+1)}\bH\to\mathbf b_n^*L^{(n)}\bH)$ are unipotent and all torsors under a unipotent group scheme on an affine scheme are trivial, it is enough to take a cover trivializing $\cE_1$. On the other hand, the group scheme $\mathbf b_n^*L^{(n)}\bH$ is the Weil restriction of $(\mathbf b'_n)^*\bH$ along the projection $\bbD^{(n)}_R\to\Spec R$. Thus,
  \[
    \Tors(\Spec R,\mathbf b_n^*L^{(n)}\bH)=\Tors(\bbD_R^{(n)},(\mathbf b'_n)^*\bH).
  \]
  Finally, by~\cite[Cor.~1.5]{BhattHalpernLeistner2015Tannaka} applied to $B\bH$, we have
  \[
    \Tors(\bbD_R,(\mathbf b')^*\bH)=\lim_n\Tors(\bbD_R^{(n)},(\mathbf b'_n)^*\bH).
  \]
  It remains to combine the last three displayed equations.

  (ii) For a spectral $\kk$-algebra $R$ and a morphism $\mathbf b\colon\Spec R\to LS$ (which is the same as a morphism $\mathbf b'\colon\bbDo_R\to S$), we need to construct a fully faithful embedding of the $\infty$-groupoid of $(\mathbf b')^*\bH$-torsors on $\bbDo_R$ that are trivial fppf $R$-locally into the $\infty$-groupoid of $\mathbf b^*L\bH$-torsors on $\Spec R$.

  We introduce some notation. Let $\cE$ be an affine scheme over $\bbDo_R$. We denote by $\fL\cE$ the $R$-presheaf $R'\mapsto\cE(R'\dpr t)$. Similarly to Lemma~\ref{lm:LoopsRepresented}(i), we see that $\fL\cE$ is represented by a spectral ind-scheme ind-affine over $R$.

  Now let $\cE$ be an fppf $R$-locally trivial $(\mathbf b')^*\bH$-torsor on $\bbDo_R$. It is easy to check that $\fL\cE$ is a $\mathbf b^*L\bH$-torsor on $\Spec R$. On the other hand, let $\cE_1$ and $\cE_2$ be fppf $R$-locally trivial $(\mathbf b')^*\bH$-torsors on $\bbDo_R$. Consider the prestack $\Iso_{(\mathbf b')^*\bH}(\cE_1,\cE_2)$ sending a spectral $R\dpr t$-algebra $A$ to the groupoid of isomorphisms of $(\mathbf b')^*\bH$-torsors $(\cE_1)_A\to(\cE_2)_A$. By descent, it is represented by an affine $\bbDo_R$-scheme. We claim that the groupoid of $\mathbf b^*L\bH$-torsor isomorphisms $\fL\cE_1\to\fL\cE_2$ coincides with the groupoid of sections of the ind-affine $R$-scheme $\fL\Iso_{(\mathbf b')^*\bH}(\cE_1,\cE_2)$.

  Indeed, consider an fppf cover $\Spec R'\to\Spec R$ and trivializations of torsors $(\cE_1)_{\bbDo_{R'}}$ and  $(\cE_2)_{\bbDo_{R'}}$. These trivializations induce an isomorphism $((\mathbf b')^*\bH)_{\bbDo_{R'}}\xrightarrow{\sim}(\Iso_{(\mathbf b')^*\bH}(\cE_1,\cE_2))_{\bbDo_{R'}}$. This, in turn, gives an isomorphism $(\mathbf b^*L\bH)_{R'}\xrightarrow{\sim}(\fL\Iso_{(\mathbf b')^*\bH}(\cE_1,\cE_2))_{R'}$. An isomorphism $\fL\cE_1\to\fL\cE_2$ is a section of $(\mathbf b^*L\bH)_{R'}$ satisfying an appropriate cocycle condition. By fppf descent, it is the same as a section of the sheaf $\fL\Iso_{(\mathbf b')^*\bH}(\cE_1,\cE_2)$, which proves the claim. By definition, the groupoid of sections of $\fL\Iso_{(\mathbf b')^*\bH}(\cE_1,\cE_2)$ is the groupoid of $R\dpr t$-points of $\Iso_{(\mathbf b')^*\bH}(\cE_1,\cE_2)$, that is, the groupoid of $(\mathbf b')^*\bH$-torsor isomorphisms $\cE_1\to\cE_2$.
\end{proof}

\begin{proposition}\label{pr:HomoSurj}
  Let $\bH'\to\bH$ be a smooth and surjective homomorphism of smooth classical affine $\kk$-group schemes, where $\kk$ is an ordinary noetherian ring. Then the induced morphism $L^+\bH'\to L^+\bH$ is surjective locally in the smooth topology over $\kk$.
\end{proposition}
\begin{proof}
  Let $R$ be a spectral $\kk$-algebra and $s\in L^+\bH(R)=\bH(\bbD_R)$. Let $s_n\in\bH(\bbD^{(n)}_R)$ be its $n$-truncation. Replacing $R$ with a smooth cover we may assume that $s_1\in\bH(R)$ can be lifted to a section $s'_1\in\bH'(R)$. We may also assume that $\Spec R$-vector bundles $\Lie(\bH')$ and $\Lie(\bH)$ are trivial.
  It is enough to construct a system of compatible elements $s'_n\in L^{(n)}\bH'(R)$ that map to $s_n$.

  We proceed by induction on $n$. Let $s'_n\in L^{(n)}\bH'(R)$ and $s_{n+1}\in L^{(n+1)}\bH(R)$ be elements with the same image in $L^{(n)}\bH(R)$. We need to lift them to an element $s'_{n+1}\in L^{(n+1)}\bH'(R)$. Let $\bK_n$ be the kernel of the morphism $L^{(n+1)}\bH\to L^{(n)}\bH$ and $\bK'_n$ be the kernel of the morphism $L^{(n+1)}\bH'\to L^{(n)}\bH'$. We have a diagram
  \[
    \begin{CD}
    0 @>>> \bK'_n(R) @>>> L^{(n+1)}\bH'(R) @>>> L^{(n)}\bH'(R) @>>> 0 \\
    @. @VVV @VVV @VVV\\
    0 @>>> \bK_n(R) @>>> L^{(n+1)}\bH(R) @>>> L^{(n)}\bH(R) @>>> 0.
    \end{CD}
  \]
  The left vertical arrow is surjective as $\bK'_n$ and $\bK_n$ are group schemes associated to vector bundles over $\Spec\kk$, and every surjective morphism of vector bundles over an affine scheme splits. We also see that the rows are exact. Now a quick diagram chase completes the proof.
\end{proof}

\section{Stack of Higgs bundles, affine spherical Steinberg Stack, and affine spherical Whittaker ind-scheme}\label{sect:HiggsStWhit}
In this section, after some generalities on reductive groups, we review the definitions of our main characters $\Higgs_G(\bbD)$, $\St_G$, and $\Whit_G$. We prove some properties of these spaces, showing, in particular, that $\Higgs_G(\bbD)$ is a classical geometric stack, $\St_G$ is an ind-geometric stack, and $\Whit_G$ is an ind-geometric ind-scheme. Thus, we have well-defined stable $\infty$-categories of coherent sheaves on these spaces.

The reader may have noticed that we only consider trivially twisted Higgs bundles. We explain in Section~\ref{sect:Equivariance} how to obtain results about the Higgs bundles twisted by a line bundle from the non-twisted case. Next, in Section~\ref{sect:ConvActions} we define the convolution on $\Coh(\St_G)$ (essentially following~\cite[Sect.~5]{CautisWilliamsCoulomb}) and the actions of $\Coh(\St_G)$ on $\Coh(\Higgs_G(\bbD))$ and on $\Coh(\Whit_G)$. We remark that these convolutions and actions are natural from the point of view of groupoids (cf.~Section~\ref{sect:GroupoidConvAct}). Finally, in Section~\ref{sect:MainConj2} we give the precise formulation of the conjectural local Langlands duality for Hitchin systems.

Recall that $\bbD_R=\Spec R\dbr t$, $\bbDo_R=\Spec R\dpr t$, and $L^+_\kk$ and $L_\kk$ stand for the arc and loop spaces (see Section~\ref{sect:LoopsArcs}). As our base field $\kk$ is fixed, we will write $L^+$ and $L$ instead of $L^+_\kk$ and $L_\kk$. Similarly, $\gm$ means $\gms\kk$. In this section we work in the spectral setting and assume that $\kk$ has characteristic zero.

Whenever the affine spherical Whittaker ind-scheme $\Whit_G$ is involved, we need to choose a Kostant slice as in Section~\ref{sect:Kostant}, so we assume that $G$ is pinned (see Section~\ref{sect:pinning}).

\subsection{Generalities on reductive groups}\label{sect:GenReductive}
We will need some general facts about reductive groups over arbitrary fields and their universal regular centralizers. All schemes and stacks in this subsection are classical. We follow the conventions of~\cite{SGA3-3}. In particular, reductive groups are assumed to be connected (see~\cite[exp.~XIX, def.~2.7]{SGA3-3}).

\subsubsection{Langlands dual groups and pinnings}\label{sect:pinning}
We assume that $G$ is a split reductive group over a field $\kk$ of characteristic 0. Fix a split maximal torus $T\subset G$. Let $X^*(T)$ and $X_*(T)$ be the character and cocharacter lattices, respectively. We obtain a root datum $(X^*(T),\Phi,X_*(T),\Phi^\vee)$ of $G$. A reductive $\kk$-group $\check G$ with the root datum $(X_*(T),\Phi^\vee,X^*(T),\Phi)$ is called a \emph{Langlands dual group of $G$}. We obtain a split maximal torus $\check T\subset\check G$.

Let $B\subset G$ be a Borel subgroup of $G$ containing $T$. Then we have notions of positive and simple roots. A \emph{pinning\/} of $G$ is a choice of basis vectors in root subspaces of $\Lie(G)$ for every simple root (see~\cite[exp.~XXIII, def~1.1]{SGA3-3}). The pinning of $G$ determines a Borel subgroup of $\check G$ containing $\check T$. Choosing basis vectors in root subspaces of $\Lie(\check G)$ for every simple root, we obtain a pinning of $\check G$. In this situation we say that $G$ and $\check G$ are \emph{compatibly pinned}.

Set $\fg:=\Lie(G)$, $\ft:=\Lie(T)$. Note that $\Lie(\check T)$ is the dual vector space $\ft^\vee$. We have the Weyl $\kk$-group $W:=N_G(T)/T$. We abuse notation by denoting the corresponding finite group by $W$ as well. Fix once and for all an Ad-invariant non-degenerate symmetric bilinear form on $\fg$. This form restricts to a $W$-invariant non-degenerate symmetric bilinear form on $\ft$ and thus gives a $W$-invariant non-degenerate symmetric bilinear form on $\Lie(\check T)$. It is well-known that this form can be uniquely extended to an Ad-invariant non-degenerate symmetric bilinear form on $\Lie(\check G)$.

\subsubsection{Kostant sections and universal centralizers}\label{sect:Kostant}
We let $\fg^{rs}\subset\fg^{reg}\subset\fg$ be the regular semisimple and the regular loci respectively (see~\cite[Sect.~4.1.5, Sect.~4.2.1]{BouthierCesnaviciusOnHitchin}). We have the Chevalley isomorphism of GIT quotients (see~\cite[Thm.~4.1.10]{BouthierCesnaviciusOnHitchin})
\[
  \ft/\!/W\xrightarrow{\sim}\fg/\!/G.
\]
Assume that $G$ is pinned. The pinning of $G$ provides basis elements in the root spaces $\fg_\alpha$, where $\alpha$ are simple roots. Let $e$ be the sum of these elements. Let $2\rho^\vee$ be the sum of the positive coroots of $G$. Then there is a unique $f\in\fg(\kk)$ such that $\{e,2\rho^\vee,f\}\subset\fg(\kk)$ is an  $\mathfrak{sl}_2$-triple. Set $\cS:=e+\Ker[f,-]$. We recall the following well-known facts.

\begin{lemma}\label{lm:Kostant}
  We have $\cS\subset\fg^{reg}$ and the composition $\cS\hookrightarrow\fg\to\fg/\!/G$ is an isomorphism. Let $\kappa_G\colon\fg/\!/G\to\cS\hookrightarrow\fg^{reg}$ be the inverse isomorphism. Then $\kappa_G$ is $\gms\kk$-equivariant, where $\gms\kk$ acts on $\fg^{reg}$ by $\lambda\cdot x:=\lambda^2\Ad(2\rho^\vee(\lambda^{-1}))(x)$, while the action on $\fg/\!/G$ is induced by $\lambda\cdot x:=\lambda^2x$.
\end{lemma}

We call $\kappa_G$ \emph{the Kostant section}.

\begin{proposition}\label{pr:UniversalCentralizer}
  (i) There is a canonical $\fg/\!/G$-group scheme $\bZ_G$ whose pullback to $\fg^{reg}$ is the subgroup scheme of $G\times\fg^{reg}$ of centralizers. The group scheme $\bZ_G$ is smooth and affine and there is an action of $\gms\kk$ on $\bZ_G$. We have a canonical isomorphism of stacks $\fg^{reg}/G\simeq B\bZ_G$.

  (ii) This isomorphism is $\gms\kk$-equivariant where $\lambda\in\gms\kk$ acts on the LHS through the scaling by $\lambda^2$ and on $B\bZ_G$ through the corresponding action of $\lambda^2$ on $\bZ_G$.

  (iii) Assume that $\nu^\vee$ is a central cocharacter of $G$ such that $\nu^\vee(-1)=(2\rho^\vee)(-1)$. (Such $\nu^\vee$ exists, e.g., when $G=\GL_n$ or $G$ is of adjoint type.) Then the isomorphism is $\gms\kk$-equivariant where $\lambda\in\gms\kk$ acts on the LHS through the scaling by $\lambda$ and on $B\bZ_G$ through the corresponding action of $\lambda$ on $\bZ_G$.

\end{proposition}
\begin{proof}
  (i) The statements about $\bZ_G$ follow from~\cite[Thm.~4.2.8, Prop.~4.2.11, Rem.~4.2.10]{BouthierCesnaviciusOnHitchin} (note that scaling an element of $\fg$ does not change the centralizer). It also follows that $\fg^{reg}/G$ is a gerbe bound by $\bZ_G$. We use the Kostant section to trivialize the gerbe (see~\cite[Rem.~4.2.9]{BouthierCesnaviciusOnHitchin}).

  (ii) The equivariance follows from the equivariance in Lemma~\ref{lm:Kostant}.

  (iii) There is a unique cocharacter $\mu^\vee$ of $G$ such that $2\rho^\vee-\nu^\vee=2\mu^\vee$. Then the Kostant section $\kappa_G$ is $\gms\kk$-equivariant, where $\gms\kk$ acts on $\fg^{reg}$ by $\lambda\cdot x:=\lambda\Ad(\mu^\vee(\lambda^{-1}))(x)$, while the action on $\fg/\!/G$ is induced by $\lambda\cdot x:=\lambda x$. Thus the Kostant section gives an equivariant trivialization of the gerbe.
\end{proof}
\begin{remark}\label{rem:Equivariant}
We can form a twisted product
\[
   \widehat\bZ_G:=\bZ_G\times^{\mu_2}\gms{\fg/\!/G}=
   (\bZ_G\times_{\fg/\!/G}\gms{\fg/\!/G})/((2\rho^\vee)_{\fg/\!/G}\times\iota)(\mu_2)),
\]
where $\iota\colon\mu_{2,{\fg/\!/G}}\to\gms{\fg/\!/G}$ is the standard embedding. We get an extension
\begin{equation}\label{eq:Extension}
    1\to\bZ_G\to\widehat\bZ_G\to\gms{\fg/\!/G}\to1,
\end{equation}
which is split exactly when there is a central cocharacter $\nu^\vee$ with $\nu^\vee(-1)=(2\rho^\vee)(-1)$. This extension gives an action of $\gms\kk$ on $B\bZ_G$ that lifts the action on $\bZ_G$ from Proposition~\ref{pr:UniversalCentralizer}(i). One can show that the isomorphism $\fg^{reg}/G\to B\bZ_G$ of Proposition~\ref{pr:UniversalCentralizer}(i) is $\gms\kk$-equivariant where $\gms\kk$ acts on the LHS by scaling and on the RHS through extension~\eqref{eq:Extension}.
\end{remark}

\subsubsection{Levi subgroups}\label{sect:Levi}
In Section~\ref{sect:CartierHitchin} we will need a statement about the relation between the universal centralizer of $G$ and that of a Levi factor of a parabolic subgroup of $G$. Let $\Phi\subset X^*(T)$ be the set of roots of $G$ with respect to $T$. Let $L\subset G$ be a Levi factor of a parabolic subgroup of $G$ containing $T$ and $\Phi'\subset\Phi$ be the set of roots of $L$. Let $\ft_{\Phi'}$ denote the affine open subscheme of $\ft=\Lie(T)$ defined by the condition $\beta(t)\ne0$ for any root $\beta\notin\Phi'$. Let $W_L=N_L(T)/T$ be the Weyl group of $L$. We have a finite flat cover $\ft_{\Phi'}\to\ft_{\Phi'}/\!/W_L$ and an \'etale morphism $\ft_{\Phi'}/\!/W_L\to\ft/\!/W$.
\begin{proposition}\label{pr:LeviCentralizer}
  There is a canonical $\gms\kk$-equivariant isomorphism $\bZ_G|_{\ft_{\Phi'}/\!/W_L}\simeq\bZ_L|_{\ft_{\Phi'}/\!/W_L}$.
\end{proposition}
\begin{proof}
  We have the identification $\Lie(L)/\!/L=\ft/\!/W_L$, inducing a flat surjective morphism $\Lie(L)^{reg}\to\ft/\!/W_L$. Let $\fl'$ be the preimage of $\ft_{\Phi'}/\!/W_L$ in $\Lie(L)^{reg}$. The pullback of $\bZ_L|_{\ft_{\Phi'}/\!/W_L}$ to $\fl'$ is the universal centralizer in $L\times\fl'$. The pullback of $\bZ_G|_{\ft_{\Phi'}/\!/W_L}$ to $\fl'$ is the same. Indeed, we may assume that $\kk$ is algebraically closed. Take $x\in\fl'\subset\Lie(L)$ and let $x=s+n$ be the Jordan decomposition. Conjugating, we may assume that $s\in\ft$. Then the image of $x$ in $\ft/\!/W_L$ is equal to the image of $s$. Since this image is in $\ft_{\Phi'}/\!/W_L$, the centralizers of $s$ in $L$ and $G$ coincide. Denoting these centralizers by $M$, we obtain $Z_G(x)=Z_M(n)=Z_L(x)$. Since the group schemes are smooth, the claim follows.

  The identification of pullbacks is $L$-equivariant, so we obtain the required isomorphism by descent (cf.~the proof of~\cite[Them.~4.2.8]{BouthierCesnaviciusOnHitchin}). The $\gms\kk$-equivariance is clear from the construction.
\end{proof}

\subsection{Higgs bundles}\label{sect:Higgs} Consider the $\kk$-stack $\Higgs_G(\bbD)$ sending a spectral $\kk$-algebra $R$ to the $\infty$-groupoid of pairs $(\cE,\Phi)$, where $\cE$ is a $G$-torsor on $\bbD_R$ and $\Phi$ is a section of $\ad\cE:=\cE\times^G\fg$ (we will see momentarily that this is indeed a stack). Recall that $L^+\fg$ is a classical affine $\kk$-scheme and $L^+G$ is a classical affine $\kk$-group scheme (see Lemma~\ref{lm:LoopsRepresented}).
\begin{proposition}\label{pr:HiggsD}
(i) We have
\[
  \Higgs_G(\bbD)\simeq L^+(\fg/G)\simeq L^+\fg/L^+G.
\]

(ii) The stack $\Higgs_G(\bbD)$ is a classical, weakly smooth, admissible coherent geometric stack.
\end{proposition}
\begin{proof}
  (i) For the first equality it is enough to note that when $\cE$ is a $G$-torsor over $\bbD_R$, a section of $\ad\cE$ is the same as a $G$-equivariant morphism $\cE\to\fg$. For the second equality, in view of Proposition~\ref{pr:L+BG}(i), we have a forgetful morphism
  \[
    \Higgs_G(\bbD)\to L^+BG=BL^+G\colon(\cE,\Phi)\mapsto\cE.
  \]
  We get a cartesian diagram
  \[
  \begin{CD}
    L^+\fg @>>> \Spec\kk \\
    @V L^+G VV @VV L^+G V \\
    \Higgs_G(\bbD) @>>> BL^+G.
  \end{CD}
  \]
  The claim follows.

  (ii) It follows from part~(i), Lemma~\ref{lm:LoopsRepresented}(ii), and Section~\ref{sect:Quotients} that $\Higgs_G(\bbD)$ is a classical geometric stack. The above cartesian diagram and~\cite[Prop.~4.9]{CautisWilliamsTamely} show that it is tamely presentable. The stack is admissible as it admits an affine morphism to the locally noetherian stack $BL^+G$. Thus it is coherent by Section~\ref{sect:CohIndCoh}\eqref{item:admissible}. The weak smoothness follows from~\cite[Prop.~4.18]{CautisWilliamsTamely}.
\end{proof}
Similarly, we define the prestack $\Higgs_G(\bbDo)$ of $G$-Higgs bundles on a punctured formal disc. As above, we have
\[
  \Higgs_G(\bbDo)\simeq L(\fg/G).
\]
Denote by $\Higgs'_G(\bbDo)$ the following full sub-prestack of $\Higgs_G(\bbDo)$: $\Higgs'_G(\bbDo)(R)$ consists  of Higgs pairs $(\cE,\Phi)$ on $\bbDo_R$ such that $\cE$ is fppf $R$-locally trivial. From Proposition~\ref{pr:L+BG}(ii) we obtain a fully faithful embedding
\begin{equation}\label{eq:LfullyFaithful}
    \Higgs'_G(\bbDo)\to L\fg/LG.
\end{equation}

\subsection{Affine spherical Steinberg stack}\label{sect:St} We call the product
\[
  \St_G:=\Higgs_G(\bbD)\times_{\Higgs_G(\bbDo)}\Higgs_G(\bbD)
\]
the \emph{affine spherical Steinberg stack}. We usually drop the adjectives ``affine'' and ``spherical''.
\begin{proposition}\label{pr:St}
(i) We have
\[
    \St_G\simeq(L^+\fg/L^+G)\times_{L\fg/LG}(L^+\fg/L^+G).
\]
(ii) The stack $\St_G$ is a coherent and ind-tamely presentable ind-geo\-met\-ric stack.
\end{proposition}
The proof will be given at the end of the subsection. There is a modular description of the Steinberg stack: $\St_G(R)$ classifies quintuples $(\cE_1,\cE_2,\Phi_1,\Phi_2,s)$ where $(\cE_i,\Phi_i)$ is a $G$-Higgs bundle on $\bbD_R$, $s$ is an isomorphism of the restrictions of these Higgs bundles to $\bbDo_R$.

Our next goal is to explain that $\St_G$ is a particular case of the stack $\cR_{G,N}/L^+G$ considered in~\cite{CautisWilliamsCoulomb}. Let $\SchSt_G$ be the spectral ind-scheme defined as follows. For a spectral $\kk$-algebra $R$, $\SchSt_G(R)$ is the groupoid of triples $(\cE,\Phi,s)$, where $\cE$ is a $G$-torsor on $\bbD_R$, $s$ is a trivialization of $\cE$ over $\bbDo_R$, and $\Phi$ is a section of $\ad\cE$ that is sent by $s$ to a morphism $\bbDo\to\fg$ that extends to $\bbD$. Then $\SchSt_G=\cR_{G,\fg}$ is an instance of a space of triples of Braverman--Finkelberg--Nakajima corresponding to the adjoint representation of $G$ (see~\cite{BravermanFinkelbergNakajima}).

More precisely, let $\Gr_G=LG/L^+G$ be the affine Grassmannian (we recall that $\Gr_G$ classifies pairs $(\cE,s)$ as above). As a group over a field, $G$ can be embedded into $\GL_{N,\kk}$ for some $N$. Since $G$ is reductive, $\GL_{N,\kk}/G$ is affine, e.g., by~\cite[cor.~6.12(ii)]{ColliotQuadratique}. Since $\kk$ is noetherian,  Proposition~\ref{pr:L_classical}(i) shows that $\Gr_G$ is represented by a classical ind-scheme finitely presentable over $\kk$.

Next, let, as in~\cite[Sect.~4.1]{CautisWilliamsCoulomb}, $\cT_G=LG\times^{L^+G}L^+\fg$ denote the vector bundle over $\Gr_G$ classifying triples $(\cE,\Phi,s)$, where $(\cE,\Phi)$ is a Higgs bundle on $\bbD$, $s$ is a trivialization of $\cE$ on $\bbDo$ (note that, upon choosing an Ad-invariant non-degenerate symmetric bilinear form on $\fg$, one identifies $\cT_G$ with the cotangent bundle of $\Gr_G$). The trivialization $s$ gives a morphism
\[
  \cT_G\to\Gr_G\times L\fg\colon(\cE,\Phi,s)\mapsto(\cE,s,s(\Phi)).
\]
Then $\SchSt_G$ is defined by the following cartesian diagram (cf.~\cite[Def.~4.2]{CautisWilliamsCoulomb})
\[
\begin{CD}
  \SchSt_G @>>> \Gr_G\times L^+\fg\\
  @VVV @VVV \\
  \cT_G @>>> \Gr_G\times L\fg.
\end{CD}
\]

\begin{lemma}\label{lm:SteinbergAsQuotient}
\[
  \St_G\simeq\SchSt_G/L^+G
\]
\end{lemma}
\begin{proof}
  According to Proposition~\ref{pr:L+BG}(i), we have a morphism $\St_G\to BL^+G$ given by
  \[
    (\cE_1,\cE_2,\Phi_1,\Phi_2,s)\mapsto\cE_2.
  \]
  Now, since $s$ is assumed to be an isomorphism, the natural commutative diagram
  \[
  \begin{CD}
    \SchSt_G @>>> \Spec\kk\\
    @VVV @VVV \\
    \St_G @>>> BL^+G
  \end{CD}
  \]
  is cartesian. This proves the lemma.
\end{proof}

\begin{proof}[Proof of Proposition~\ref{pr:St}]
  (i) The morphism $\Higgs_G(\bbD)\to\Higgs_G(\bbDo)$ factors through the full sub-prestack $\Higgs'_G(\bbDo)$ in view of Lemma~\ref{lm:LocTriv}. Combining this with the full embedding~\eqref{eq:LfullyFaithful}, we get
  \[
    \St_G=\Higgs_G(\bbD)\times_{L\fg/LG}\Higgs_G(\bbD).
  \]
  It remains to use Proposition~\ref{pr:HiggsD}(i). (Cf.~\cite[Prop.~4.8]{CautisWilliamsCoulomb}.)

  (ii) By Lemma~\ref{lm:SteinbergAsQuotient}, $\St_G$ is identified with the space $\cR/\widehat{G}_\cO$ from~\cite{CautisWilliamsCoulomb} up to a quotient by the torus $\gm\times\gm$ (in our notation, $\widehat{G}_\cO$ is $(L^+G\rtimes\gm)\times\gm$). Thus it follows from the first part of~\cite[Prop.~4.11]{CautisWilliamsCoulomb} that $\St_G$ is an admissible and ind-tamely presentable ind-geometric stack (note that the cited proposition is formulated over the field of complex numbers, however, it holds with the same proof over any field of characteristic zero). Now it follows from Section~\ref{sect:CohIndCoh}\eqref{item:admissible} that $\St_G$ is coherent.
\end{proof}

\begin{remark}\label{rem:Cotangent}
  One can show that the stack $\St_G$ is isomorphic to the cotangent stack of $\Mod_G=L^+G\backslash LG/L^+G$ (see~Section~\ref{sect:RelGLC}). This point of view will be important for us in future publications (see Section~\ref{sect:Future}).
\end{remark}

\subsection{Hitchin morphism and Hitchin section}
Recall from Section~\ref{sect:GenReductive} the Chevalley base $\fg/\!/G$. In Section~\ref{sect:HitchinKostant} we defined the Hitchin bases: the classical affine scheme $\Hitch(\bbD):=L^+(\fg/\!/G)$ and the classical ind-affine ind-scheme $\Hitch(\bbDo):=L(\fg/\!/G)$ (cf.~Lemma~\ref{lm:LoopsRepresented}). Applying the functors $L^+$ and $L$ to the projection $\fg/G\to\fg/\!/G$, we get the Hitchin morphisms
\[
  h_{G,\bbD}\colon\Higgs_G(\bbD)\to\Hitch(\bbD)
  \text{ and }h_{G,\bbDo}\colon\Higgs_G(\bbDo)\to\Hitch(\bbDo).
\]
Applying the functors $L^+$ and $L$ to the composition $\fg/\!/G\xrightarrow{\kappa_G}\fg\to\fg/G$, where $\kappa_G$ is the Kostant section defined in Lemma~\ref{lm:Kostant}, we get the Hitchin sections $\kappa_{G,\bbD}$ and $\kappa_{G,\bbDo}$ of the Hitchin morphisms. Consider the spectral Hitchin base
\[
  \Hitch^{(2)}=\Hitch(\bbD)\times_{\Hitch(\bbDo)}\Hitch(\bbD).
\]
We have a Hitchin morphism
\[
    h_{G,\bbD}\times h_{G,\bbD}\colon\St_G\to\Hitch^{(2)}.
\]

\subsection{Affine spherical Whittaker ind-scheme}\label{sect:Whittaker}
Set
\[
  \Whit_G:=\Hitch(\bbDo)\times_{\Higgs_G(\bbDo)}\Higgs_G(\bbD).
\]
Here the morphism $\Hitch(\bbDo)\to\Higgs_G(\bbDo)$ is the Hitchin section $\kappa_{G,\bbDo}$. We call $\Whit_G$ \emph{the affine spherical Whittaker ind-scheme}. We usually drop the adjectives ``affine'' and ``spherical''.

\begin{proposition}\label{pr:Whit}
  (i)
  \[
    \Whit_G=L(\fg/\!/G)\times_{L\fg/LG}(L^+\fg/L^+G).
  \]
  (ii) $\Whit_G$ is an ind-geometric ind-scheme. It is ind-tamely presentable and coherent.
\end{proposition}
\begin{proof}
  (i) Completely similar to the proof of Proposition~\ref{pr:St}(i).

  (ii) Recall from Section~\ref{sect:St} that $\Gr_G$ is the affine Grassmannian of $G$ and we have a vector bundle $\cT_G$ over $\Gr_G$. We will now construct a cartesian diagram
  \begin{equation}\label{eq:WhitCartesian}
  \begin{CD}
    \Whit_G @>>> L(\fg/\!/G)\\
    @VVV @V \kappa_{G,\bbDo} VV\\
    \cT_G @>>> L\fg.
  \end{CD}
  \end{equation}
  Let $(\cE,\Phi,s)$ be an $R$-point of $\Whit_G$, where $(\cE,\Phi)$ is a Higgs bundle on $\bbD_R$, $s$ is an isomorphism from $\kappa_{G,\bbDo}\bigl(h_{G,\bbDo}((\cE,\Phi)|_{\bbDo_R})\bigr)$ to $(\cE,\Phi)|_{\bbDo_R}$. Since the morphism $\kappa_{G,\bbDo}$ factors through $L\fg$, we get a trivialization of $\cE$ on $\bbDo_R$. This gives the left morphism in the diagram. The bottom morphism sends $(\cE,\Phi,s)$ to $s(\Phi)$. The rest of the construction is clear.

  Write $\Gr_G=\colim\Gr_\alpha$ with projective $L^+G$-invariant closed subschemes $\Gr_\alpha$. Set $\cT_\alpha:=\cT_G\times_{\Gr_G}\Gr_\alpha$. We use the Kostant section $\kappa_G$ to identify $\fg/\!/G$ with an affine subspace of $\fg$ (see Lemma~\ref{lm:Kostant}). Then for $k\ge0$ we have a closed subspace $t^{-k}L^+(\fg/\!/G)\subset t^{-k}L^+\fg$ (here $t$ is the coordinate on $\bbD$). For every $\alpha$ there is $k(\alpha)$ such that the composition $\cT_\alpha\to\cT\to L\fg$ factors through $t^{-k(\alpha)}L^+\fg$. Thus, for $k>k(\alpha)$, we can define the spectral scheme $\Whit_\alpha^k$ by the cartesian diagram
  \[
  \begin{CD}
    \Whit_\alpha^k @>>>t^{-k}L^+(\fg/\!/G)\\
    @VVV @VVV \\
    \cT_\alpha @>>> t^{-k}L^+\fg.
  \end{CD}
  \]
  Comparing this diagram with~\eqref{eq:WhitCartesian}, we see that $\Whit_G=\colim\Whit_\alpha^k$ is a presentation as a colimit of spectral schemes. In particular, $\Whit_G$ is an ind-scheme. For a given $\alpha$, $\cT_\alpha$ contains $\Gr_\alpha\times t^lL^+\fg$, where $l$ is large enough, so the bottom morphism is finitely presentable and of finite Tor-dimension. Now it follows from~\cite[Prop.~4.9]{CautisWilliamsTamely} that the top morphism is geometric (being affine) and tamely presentable. Using~\cite[Prop.~4.9]{CautisWilliamsTamely} again, we see that $\Whit_\alpha^k$ are geometric and tamely presentable, since $t^{-k}L^+(\fg/\!/G)$ satisfy these properties.

  The morphisms $\Whit_\alpha^k\to\Whit_\alpha^{k+1}$ are almost finitely presentable truncated closed immersions as they are base changes of the morphisms
  \[
    t^{-k}L^+(\fg/\!/G)\to t^{-k}L^+\fg\times_{t^{-(k+1)}L^+\fg}t^{-(k+1)}L^+(\fg/\!/G)
  \]
  (\cite[Prop.~4.8]{CautisWilliamsTamely}). Similarly, the morphisms $\Whit_\alpha^k\to\Whit_\beta^k$ for $k>\max(k(\alpha),k(\beta))$ are almost finitely presentable closed immersions. Thus $\Whit_G$ is ind-tamely presentable by~\cite[Prop.~5.10]{CautisWilliamsTamely}. Each $\Whit_\alpha^k$ is admissible, since it is affine over $\Gr_\alpha$. Thus $\Whit_G$ is admissible. By Section~\ref{sect:CohIndCoh}\eqref{item:admissible}, $\Whit_G$ is coherent.
\end{proof}

\begin{remark}\label{rem:WhittakerRed}
  The reason for the name affine spherical Whittaker ind-scheme is that it is obtained from the cotangent bundle of the affine Grassmannian via the Kostant--Whittaker reduction:
  \[
    \Whit_G\simeq T^*\Gr_G/\!/_\chi LN_-,
  \]
  where $N_-$ is the unipotent radical of the Borel subgroup $B_-$ (see Section~\ref{sect:Kostant}) and $\chi$ is a non-degenerate character $\chi\colon LN_-\to L\ga\to\kk$ (after choosing an Ad-invariant non-degenerate symmetric bilinear form on $\fg$). We obtain an isomorphism $LG\times\Whit_G\approx T^*\Gr_G\times_{L\fg}L(G\times\cS)$, where $\cS\subset\fg^{reg}$ is the Kostant slice. It seems plausible that one can use this to show that $\Whit_G$ is a classical ind-scheme.
\end{remark}

\subsection{Equivariance and twists}\label{sect:Equivariance} Consider the $\kk$-group scheme $\Aut^0(\bbD)$ of automorphisms of $\bbD$ preserving the origin. More precisely, it represents the sheaf sending a spectral $\kk$-algebra $R$ to the space of continuous $R$-algebra automorphisms of $R\dbr t$ preserving the augmentation ideal. Thus, $\Aut^0(\bbD)(R)=\{f\in tR\dbr t\colon f'(0)\in R^\times\}$. Writing $\Aut^0(\bbD)=\lim\Aut^0(\bbD^{(n)})$, one sees that $\Aut^0(\bbD)$ is a classical affine $\kk$-group scheme. Recall that $L^+\gm$ is the group scheme of arcs; we have a semidirect product $\widetilde\Aut:=L^+\gm\rtimes\Aut^0(\bbD)$.

Let $\ell$ be an $\Aut^0(\bbD)$-equivariant line bundle on $\bbD$. By definition, an $\ell$-twisted $G$-Higgs bundle is a pair $(\cE,\Phi)$, where $\cE$ is a $G$-torsor on $\bbD$, $\Phi\in H^0(\bbD,\ad\cE\otimes_{\cO_\bbD}\ell)$. Let $\Higgs_{G,\ell}(\bbD)$ denote the stack of $\ell$-twisted $G$-Higgs bundles. The group $L^+\gm$ acts on Higgs fields by scaling, so $\widetilde\Aut$ acts on
$\Higgs_{G,\ell}(\bbD)$. Since $\ell$ can be trivialized, the stack $\Higgs_{G,\ell}(\bbD)$ is independent of $\ell$ up to isomorphism. However, $\ell$ cannot be trivialized $\Aut^0(\bbD)$-equivariantly, so, as a \emph{stack with an action of $\widetilde\Aut$}, $\Higgs_{G,\ell}(\bbD)$ does depend on $\ell$. These stacks for different $\ell$ can be obtained from each other by twisting as we will now explain.

Choosing a trivialization of the $\Aut^0(\bbD)$-equivariant line bundle $\ell$ on $\bbD$, we obtain a 1-cocycle $c_\ell\colon\Aut^0(\bbD)\to L^+\gm$. For example, $(\Omega^1_\bbD)^{\otimes n}$ corresponds to the 1-cocycle $f\mapsto(f'(t))^n$, while $\cO_\bbD(n0)$ corresponds to $f\mapsto (f(t)/t)^n$. If $\cX$ is a $\kk$-stack with an action of $\widetilde\Aut$, we can consider the stack $\cX^\ell$ that is equal to $\cX$ as a stack but the action of $\widetilde\Aut$ is twisted:
\[
  (\lambda f)\cdot^{new}x=\lambda c_\ell(f)f\cdot x,
\]
for any $\lambda\in L^+\gm$, $f\in\Aut^0(\bbD)$. Moreover, this stack does not depend on the trivialization of $\ell$ up to an isomorphism.

Similarly, for a category $\cC$ with an action of $\widetilde\Aut$, we can construct a category $\cC^\ell$ that is equal to $\cC$ as a category but the action of $\widetilde\Aut$ is twisted. If $\cX$ is an ind-geometric stack, then $\Coh(\cX^\ell)\simeq\Coh(X)^\ell$ as categories with actions of $\widetilde\Aut$.

The group $\widetilde\Aut$ acts on $\Higgs_G(\bbD)$, $\Higgs_G(\bbDo)$, $\Hitch(\bbD)$, and $\Hitch(\bbDo)$, where the action of $L^+\gm$ is induced by the scaling action of $\gm$ on $\fg$. The morphism $\Higgs_G(\bbD)\to\Higgs_G(\bbDo)$ is $\widetilde\Aut$-equivariant, so we obtain an action of $\widetilde\Aut$ on $\St_G$. It is easy to see that
\[
  \Higgs_{G,\ell}(\bbD)\simeq\Higgs_{G,\cO_\bbD}(\bbD)^\ell=\Higgs_G(\bbD)^\ell
\]
as $\widetilde\Aut$-stacks. Thus, $\Coh(\Higgs_{G,\ell}(\bbD))\simeq\Coh(\Higgs_G(\bbD))^\ell$. Similarly, let
\[
  \St_{G,\ell}:=\Higgs_{G,\ell}(\bbD)\times_{\Higgs_{G,\ell}(\bbDo)}\Higgs_{G,\ell}(\bbD)
\]
be the stack of modifications of $\ell$-twisted $G$-Higgs bundles. Then $\St_{G,\ell}\simeq\St_G^\ell$. Consequently, $\Coh(\St_{G,\ell})\simeq\Coh(\St_G)^\ell$. We see that an $\widetilde\Aut$-equivariant equivalence of categories $\Coh(\St_{\check G})\simeq\Coh(\St_G)$ would give rise to an $\widetilde\Aut$-equivariant equivalence of categories
\[
  \Coh(\St_{\check G,\ell})\simeq\Coh(\St_{G,\ell}).
\]

The situation with the Whittaker ind-scheme is a bit more complicated. Recall that $2\rho^\vee$ is the sum of positive coroots. Let $(\cE,\Phi,s)$ be an $R$-point of $\Whit_G$, where $(\cE,\Phi)$ is a Higgs bundle on $\bbD_R$, $s$ is an isomorphism from $\kappa_{G,\bbDo}\bigl((h_{G,\bbDo}((\cE,\Phi)|_{\bbDo_R})\bigr)$ to $(\cE,\Phi)|_{\bbDo_R}$. By construction, the Kostant section $\kappa_{G,\bbDo}$ factors through $L\fg$, so the $G$-torsor underlying $\kappa_{G,\bbDo}(h_{G,\bbDo}(\cE,\Phi)|_{\bbDo_R})$ is trivial and we can view $s$ as a section of $\cE|_{\bbDo_R}$. For $\lambda\in L^+\gm(R)$ fppf locally we can write $\lambda=(\lambda')^2$ and set $\lambda\cdot(\cE,\Phi,s):=(\cE,\lambda\Phi,2\rho^\vee(\lambda')s)$. The equivariance statement in Lemma~\ref{lm:Kostant} shows that $(2\rho^\vee)(\lambda')s$ indeed takes $\lambda\Phi|_{\bbDo_R}$ to the Kostant slice.

This is independent of the choice of a square root $\lambda'$, because $(\cE,\lambda\Phi,2\rho^\vee(\lambda')s)$ is isomorphic to $(\cE,\lambda\Phi,2\rho^\vee(-\lambda')s)$: the automorphism of $\cE$ given by the central element $(2\rho^\vee)(-1)\in G(\kk)$ takes one point to the other. This means that the action is well-defined because points of $\Whit_G$ have no automorphisms by Proposition~\ref{pr:Whit}(ii). We get an action of $\widetilde\Aut$ on $\Whit_G$. Similarly to the case of Steinberg stacks, an $\widetilde\Aut$-equivariant equivalence of categories $\Coh(\Higgs_{\check G})\simeq\Coh(\Whit_G)$ would give rise to an $\widetilde\Aut$-equivariant equivalence of categories $\Coh(\Higgs_{\check G,\ell})\simeq\Coh(\Whit_{G,\ell})$.

Let the double cover $\widehat\Aut$ be defined by the cartesian diagram
\[
\begin{CD}
  L^+\gm @>t\,\mapsto t^2>> L^+\gm\\
   @VVV @VVV\\
  \widehat\Aut @>>> \widetilde\Aut.
\end{CD}
\]
\begin{lemma}\label{lm:ProjEquiv}
(i) The projection $p_2\colon\Whit_G\to\Higgs_G(\bbD)$ is $\widehat\Aut$-equivariant.

(ii) Assume that there is a central cocharacter $\nu^\vee$ with $\nu^\vee(-1)=(2\rho^\vee)(-1)$. Then the projection is $\widetilde\Aut$-equivariant.
\end{lemma}
\begin{proof}
  For (ii), write $2\rho^\vee-\nu^\vee=2\mu^\vee$, where $\mu^\vee$ is a cocharacter of $G$ and note that the action of $L^+\gm$ on $\Whit_G$ is $\lambda\cdot(\cE,\Phi,s):=(\cE,\lambda\Phi,\mu^\vee(\lambda)s)$, which does not involve square roots. Part~(i) is clear.
\end{proof}
We note that the equivariance datum used in part~(ii) depends on the choice of $\nu^\vee$. It is different from that used in part~(i) unless $\nu^\vee=0$.

\subsection{Convolution on~\texorpdfstring{$\Coh(\St_G)$}{Coh(St G)} and actions on \texorpdfstring{$\Coh(\Higgs_G(\bbD))$}{Coh(Hitch G(\bbD))} and \texorpdfstring{$\Coh(\Whit_G)$}{Coh(Whit G)}}\label{sect:ConvActions}
Set
\[
    \St_G^{(2)}:=\Higgs_G(\bbD)\times_{\Higgs_G(\bbDo)}\Higgs_G(\bbD)\times_{\Higgs_G(\bbDo)}\Higgs_G(\bbD).
\]
We have three projection morphisms
\[
  p_{12},p_{23},p_{13}\colon\St^{(2)}_G\to\Higgs_G(\bbD)\times_{\Higgs_G(\bbDo)}\Higgs_G(\bbD)=\St_G.
\]
The convolution of $\cF_1,\cF_2\in\QCoh(\St_G)$ is defined by
\begin{equation}\label{eq:convolution}
  \cF_1\star\cF_2:=p_{13,*}(p_{12}^*\cF_1\otimes p_{23}^*\cF_2).
\end{equation}
\begin{proposition}\label{pr:Conv}
  The convolution~\eqref{eq:convolution} preserves coherence and makes the category $\Coh(\St_G)$ monoidal. Moreover, the convolution is $\widetilde\Aut$-equivariant.
\end{proposition}
\begin{proof}
  We show first that the convolution preserves coherence. Let $\Delta\colon\St^{(2)}_G\to\St^{(2)}_G\times\St^{(2)}_G$ be the diagonal embedding. Define the morphism $\delta$ by the cartesian diagram
  \[
  \begin{CD}
    \St^{(2)}_G @>\delta>>\St_G\times\St_G\\
    @V p_2 VV @VV p_2\times p_1 V \\
    \Higgs_G(\bbD) @> \Delta' >> \Higgs_G(\bbD)\times\Higgs_G(\bbD),
  \end{CD}
  \]
  where $\Delta'$ is the diagonal embedding (see~\cite[(5.2)]{CautisWilliamsCoulomb}). Then $(p_{12}\times p_{23})\circ\Delta=\delta$. Thus,
  \[
    p_{12}^*\cF_1\otimes p_{23}^*\cF_2=\Delta^*(p_{12}\times p_{23})^*(\cF_1\boxtimes\cF_2)=\delta^*(\cF_1\boxtimes\cF_2).
  \]
  Since $\Higgs_G(\bbD)$ is weakly smooth (see Proposition~\ref{pr:HiggsD}(ii)) and $p_2\times p_1$ is ind-tamely presentable, this shows that $p_{12}^*\cF_1\otimes p_{23}^*\cF_2$ is coherent. Thus $\cF_1\star\cF_2$ is coherent, since $p_{13}$ is ind-proper and almost ind-finitely presentable (see~\cite[Sect.~5.1--5.2]{CautisWilliamsCoulomb}). We also see that our convolution coincides with that defined in~\cite[Sect.~5]{CautisWilliamsCoulomb}. Now~\cite[Prop.~5.5 and~5.7]{CautisWilliamsCoulomb} show that $\Coh(\St_G)$ is monoidal (it is assumed that $\kk$ is the field of complex numbers in~\cite{CautisWilliamsCoulomb} but the statements hold over any field of characteristic zero with the same proofs). The $\widetilde\Aut$-equivariance follows from the equivariance of the projections $p_{ij}$.
\end{proof}

Next, let $p_1,p_2\colon\St_G\to\Higgs_G(\bbD)$ be the projections to the factors.
\begin{proposition}\label{pr:ActHitch}
  The formula $\cF\star\cF':=p_{1,*}(\cF\otimes p_2^*\cF')$ defines an $\widetilde\Aut$-equivariant action of $\Coh(\St_G)$ on $\Coh(\Higgs_G(\bbD))$.
\end{proposition}
\begin{proof}
  Define the morphism $\delta'$ by the cartesian diagram
  \[
  \begin{CD}
    \St_G @>\delta'>>\St_G\times\Higgs_G(\bbD)\\
    @V p_2 VV @VV p_2\times\Id V \\
    \Higgs_G(\bbD) @> \Delta' >> \Higgs_G(\bbD)\times\Higgs_G(\bbD).
  \end{CD}
  \]
  To show that $\cF\star\cF'$ is coherent, we re-write
  \[
    \cF\star\cF'=p_{1,*}(\delta')^*(\cF\boxtimes\cF'),
  \]
  and conclude as in the proof of Proposition~\ref{pr:Conv}. Now similarly to~\cite[Prop.~5.5 and~5.7]{CautisWilliamsCoulomb} one shows that this is indeed an action (one replaces the reference to~\cite[Cor.~9.4.4.5]{GaitsgoryRozenblyumStudy1} with the reference to~\cite[Sect.~9.4.5]{GaitsgoryRozenblyumStudy1}). The $\widetilde\Aut$-equivariance follows from the equivariance of the projections $p_i$.
\end{proof}
We have the projections
\[
\begin{CD}
  \cX:=\Hitch(\bbDo)\times_{\Higgs_G(\bbDo)}\Higgs_G(\bbD)\times_{\Higgs_G(\bbDo)}\Higgs_G(\bbD)
  @> p_{23} >> \St_G\\
  @V p_{12},p_{13} VV\\
  \Hitch(\bbDo)\times_{\Higgs_G(\bbDo)}\Higgs_G(\bbD)=\Whit_G.
\end{CD}
\]
\begin{proposition}\label{pr:ActWhit}
  The formula $\cF\star\cF':=p_{12,*}(p_{23}^*\cF\otimes p_{13}^*\cF')$ defines an action of $\Coh(\St_G)$ on $\Coh(\Whit_G)$. This action is $\widetilde\Aut$-equivariant when there is a central cocharacter $\nu^\vee$ with $\nu^\vee(-1)=(2\rho^\vee)(-1)$ and $\widehat\Aut$-equivariant in general.
\end{proposition}
\begin{proof}
Define $\delta''$ by the cartesian diagram
  \[
  \begin{CD}
    \cX @>\delta''>>\St_G\times\Whit_G\\
    @V p_2 VV @VV p_2\times p_2 V \\
    \Higgs_G(\bbD) @> \Delta' >> \Higgs_G(\bbD)\times\Higgs_G(\bbD),
  \end{CD}
  \]
  To show that $\cF\star\cF'$ is coherent, we re-write
  \[
    \cF\star\cF'=p_{13,*}(\delta'')^*(\cF\boxtimes\cF').
  \]
  We show that this is indeed an action similarly to the proof of Proposition~\ref{pr:ActHitch}. Next, the points of $\cX$ have only trivial automorphisms and we define an action of $\widetilde\Aut$ on $\cX$ similarly to the definition of the action on $\Whit_G$.

  By construction, the projections $p_{12}$ and $p_{13}$ are $\widetilde\Aut$-equivariant. However, the projection $p_{23}$ is only $\widehat\Aut$-equivariant in general. It is $\widetilde\Aut$-equivariant if there is a central cocharacter $\nu^\vee$ with $\nu^\vee(-1)=(2\rho^\vee)(-1)$ (cf.~Lemma~\ref{lm:ProjEquiv}). The equivariance of the action follows.
\end{proof}

\begin{remark}
  The projection morphisms above do not have coherent pullback. This is because their fibers are ind-geometric stacks rather than geometric. For example, the classical locus of the fiber over $(\cE,0)$ of the projection $p_1\colon\St_G\to\Higgs_G(\bbD)$ is isomorphic to the affine Grassmannian of $G$.
\end{remark}

\subsection{Main conjecture}\label{sect:MainConj2}
The following conjecture is the local Langlands duality for Hitchin systems. We assume that $G$ and $\check G$ are Langlands dual split and compatibly pinned reductive groups over the field $\kk$ of characteristic zero (see Section~\ref{sect:pinning}). We also choose an Ad-invariant non-degenerate symmetric bilinear form on $\fg$, which induces an Ad-invariant non-degenerate symmetric bilinear form on $\Lie(\check G)$ (see Section~\ref{sect:pinning}). We use the form to identify the Hitchin bases for $G$ and $\check G$. Recall that we suppress $G$ and $\check G$ from the notation of the Hitchin bases, denoting both by $\Hitch(\bbD)$.
\begin{conjecture}\label{conj:Main2}
  (i) There is a canonical $\widehat\Aut$-equivariant monoidal equivalence of categories
  \[
    \Coh(\St_G)\simeq\Coh(\St_{\check G}).
  \]
  (ii) There is a canonical $\widehat\Aut$-equivariant equivalence of categories
  \[
    \Coh(\Whit_G)\simeq\Coh(\Higgs_{\check G}(\bbD))
  \]
  compatible with the equivalence of part~(i) and the actions of $\Coh(\St_G)$ on $\Coh(\Whit_G)$ and of $\Coh(\St_{\check G})$ on $\Coh(\Higgs_{\check G}(\bbD))$.

  (iii) By changing the equivariance data the equivalences of categories can be made $\widetilde\Aut$-equivariant.
\end{conjecture}
\begin{remark}
  We emphasize that the $\widetilde\Aut$-equivariance of part~(iii) is not expected to be compatible with the monoidal structure and the actions. It seems possible to obtain $\widetilde\Aut$-equivariance compatible with the monoidal structure and the actions by modifying the action itself on the blocks, see the proof of Lemma~\ref{lm:regQCoh}.
\end{remark}

\section{Higgs bundles and regular centralizers}\label{sect:HiggsCentralizers}
Recall that $G$ is a reductive group over the field $\kk$ of characteristic zero. We assume that $G$ is split and pinned (see Section~\ref{sect:pinning}). We start by describing the Higgs, Whittaker, and Steinberg stacks (defined in Section~\ref{sect:HiggsStWhit} above) over the regular locus in terms of loops and arcs of regular centralizers, see Proposition~\ref{pr:reg}. We then define the cameral covers and discuss the locus $\Hitch^{sm}(\bbD)$ of the formally smooth cameral covers in $\Hitch(\bbD)$. Finally, in the case $G=\GL_n$, we define and discuss spectral covers. Our conventions are similar to those in Section~\ref{sect:HiggsStWhit}. In particular, we work in the spectral setting. We write $L^+$ and $L$ instead of $L^+_\kk$ and $L_\kk$. Also, $\gm$ means $\gms\kk$.

\subsection{Regular Higgs bundles}\label{sect:HiggsRegular} Recall from Section~\ref{sect:GenReductive} that $\fg/\!/G$ is the Chevalley base and $\bZ_G$ is the universal regular centralizer; this is a smooth affine group scheme over $\fg/\!/G$ (see Proposition~\ref{pr:UniversalCentralizer}(i)). We obtain a classical affine group scheme $L^+\bZ_G$ over $L^+(\fg/\!/G)=\Hitch(\bbD)$ (see Lemma~\ref{lm:LoopsRepresented}). Similarly, we have the loop group ind-scheme $L\bZ_G$ over $\Hitch(\bbDo)$. As in Section~\ref{sect:L'}, we denote by $L^\flat\bZ_G$ its base change to $\Hitch(\bbD)$.

\begin{lemma}\label{lm:L'BZ}
  $L^\flat\bZ_G$ is an ind-affine group ind-scheme over $\Hitch(\bbD)$. The affine Grassmannian $L^\flat\bZ_G/L^+\bZ_G$ is a formally smooth ind-scheme ind-finitely presentable over $\Hitch(\bbD)$. The base changes of $L^\flat\bZ_G$ and of $L^\flat\bZ_G/L^+\bZ_G$ along $\Spec R\to\Hitch(\bbD)$ are classical whenever $R$ is noetherian.
\end{lemma}
\begin{proof}
  As in Section~\ref{sect:St} we embed $G$ into $\GL_{N,\kk}$ for some $N$ and note that the quotient $\GL_{N,\kk}/G$ is affine by~\cite[cor.~6.12(ii)]{ColliotQuadratique}. We have $\bZ_G\subset G\times(\fg/\!/G)$ and the quotient $(G\times(\fg/\!/G))/\bZ_G\simeq\fg^{reg}$ is quasi-affine. By composing the two embeddings, we get an embedding $\bZ_G\hookrightarrow\GL_{N,\fg/\!/G}$ with a quasi-affine quotient
  \[
    \GL_{N,\fg/\!/G}/\bZ_G=\GL_N\times^G\fg^{reg},
  \]
  which is quasi-affine being open in the affine scheme $\GL_N\times^G\fg$. Now our statements follow from Proposition~\ref{pr:L_classical}(i) and Proposition~\ref{pr:UniversalCentralizer}(i).
\end{proof}

Let $\Higgs^{reg}_G(\bbD)$ be the open substack of $\Higgs_G(\bbD)$ classifying Higgs bundles $(\cE,\Phi)$ such that $\Phi$ is regular at the special point of $\bbD$ (this condition makes sense as $\fg^{reg}$ is $G$-invariant).
Since $\fg^{reg}$ is scaling invariant, this open substack is $\widetilde\Aut$-invariant.

Set $\Whit^{reg}_G:=\Hitch(\bbDo)\times_{\Higgs_G(\bbDo)}\Higgs^{reg}_G(\bbD)$; this is an open $\widetilde\Aut$-invariant substack of $\Whit_G$.

Define $\St_G^{reg,reg}$ as the open substack of $\St_G$ classifying collections $(\cE_1,\Phi_1,\cE_2,\Phi_2,s)$, where $\Phi_1$ and $\Phi_2$ are both regular at the special point of $\bbD$. Recall that $\St_G$ is a stack over the spectral Hitchin base
\[
  \Hitch^{(2)}=\Hitch(\bbD)\times_{\Hitch(\bbDo)}\Hitch(\bbD).
\]
Let $\Delta_{\Hitch}\colon\Hitch(\bbD)\to\Hitch^{(2)}$ be the diagonal embedding of the classical locus. We let $\St_G^{reg,reg,\Delta}$ be defined by the cartesian diagram
\[
\begin{CD}
  \St^{reg,reg,\Delta}_G @>>> \St^{reg,reg}_G\\
  @VVV @VVV\\
  \Hitch(\bbD) @> \Delta_{\Hitch}>> \Hitch^{(2)},
\end{CD}
\]
so that $\St_G^{reg,reg,\Delta}$ is an $\widetilde\Aut$-invariant locally closed substack of $\St_G$.

\begin{proposition}\label{pr:reg}
  We have canonical isomorphisms

  (i) $\Higgs^{reg}_G(\bbD)\simeq BL^+\bZ_G$.

  (ii) $\Whit^{reg}_G\simeq L^\flat\bZ_G/L^+\bZ_G$.

  (iii) $\St_G^{reg,reg,\Delta}\simeq L^+\bZ_G\backslash L^\flat\bZ_G/L^+\bZ_G$.

  The isomorphisms (i) and (iii) are $\widetilde\Aut$-equivariant if there is a central cocharacter $\nu^\vee$ of $G$ such that $\nu^\vee(-1)=2\rho^\vee(-1)$ and $\widehat\Aut$-equivariant in general. The isomorphism (ii) is $\widetilde\Aut$-equivariant.
\end{proposition}
\begin{proof}
  (i) By Proposition~\ref{pr:UniversalCentralizer}(i) we have $\fg^{reg}/G=B\bZ_G$. Since $\fg^{reg}$ is open in $\fg$, Proposition~\ref{pr:HiggsD}(i) tells us that an $R$-point of $\Higgs^{reg}_G(\bbD)$ is the same as a morphism $\bbD_{R}\to\fg^{reg}/G=B\bZ_G$, so that $\Higgs^{reg}_G(\bbD)=L^+B\bZ_G$. Now Proposition~\ref{pr:L+BG}(i) completes the proof of part~(i). The equivariance follows from Proposition~\ref{pr:UniversalCentralizer}(ii,iii).

  (ii) Let $\Higgs_G^{reg}(\bbDo)=L(\fg^{reg}/G)$ be the prestack of regular Higgs bundles on $\bbDo$. Note that the morphism $\kappa_{G,\bbDo}\colon\Hitch(\bbDo)\to\Higgs_G(\bbDo)$ factors through $\Higgs_G^{reg}(\bbDo)$. Also, the morphism $\fg^{reg}/G\to\fg/G$ is fully faithful, so the morphism
  \[
    LB\bZ_G=L(\fg^{reg}/G)\to L(\fg/G)=\Higgs_G(\bbDo)
  \]
  is fully faithful as well. Thus we have
  \begin{multline*}
    \Whit^{reg}_G=\Hitch(\bbDo)\times_{\Higgs_G(\bbDo)}\Higgs^{reg}_G(\bbD)=
    \Hitch(\bbDo)\times_{L(\fg^{reg}/G)}L^+(\fg^{reg}/G)\\
    =\Hitch(\bbDo)\times_{LB\bZ_G}L^+B\bZ_G.
  \end{multline*}
  Denote by $\cX$ the full sub-prestack of $LB\bZ_G$ such that $\cX(R)$ is the groupoid of $\bZ_G$-torsors over $\bbDo_R$ that are $R$-locally trivial. By Lemma~\ref{lm:LocTriv}, the morphism $L^+B\bZ_G\to LB\bZ_G$ factors through $\cX$. By Proposition~\ref{pr:L+BG}(ii) we have a fully faithful embedding $\cX\to BL\bZ_G$. Together with Proposition~\ref{pr:L+BG}(i) this gives
  \[
    \Hitch(\bbDo)\times_{LB\bZ_G}L^+B\bZ_G=\Hitch(\bbDo)\times_{BL\bZ_G}BL^+\bZ_G.
  \]
  Next, the cartesian diagram
  \[
  \begin{CD}
    \Hitch(\bbD) @>>> BL^\flat\bZ_G\\
    @VVV @VVV\\
    \Hitch(\bbDo) @>>> BL\bZ_G
  \end{CD}
  \]
  shows that
  \[
    \Hitch(\bbDo)\times_{BL\bZ_G}BL^+\bZ_G=\Hitch(\bbD)\times_{BL^\flat\bZ_G}BL^+\bZ_G.
  \]
  The Hitchin section $\kappa_{G,\bbD}\colon\Hitch(\bbD)\to\Higgs^{reg}_G(\bbD)=BL^+\bZ_G$ gives rise to an $L^+\bZ_G$-torsor $\cF_0$ on the Hitchin base $\Hitch(\bbD)$. By inspecting the construction, we see that $\cF_0$ is, in fact, the trivial $L^+\bZ_G$-torsor. Let $R$ be a spectral $\kk$-algebra and $\mathbf b\colon\Spec R\to L^+(\fg/\!/G)=\Hitch(\bbD)$ be a morphism. We see that an $R$-point of $\Whit_G^{reg}$ lying over $\mathbf b$ is the same as a pair $(\cF,s)$, where $\cF$ is an $L^+\bZ_G$-torsor on $\Spec R$, $s$ is a trivialization of $\iota_*\cF$, where $\iota\colon L^+\bZ_G\to L^\flat\bZ_G$ is the embedding. This is $(L^\flat\bZ_G/L^+\bZ_G)(R)$, see, e.g.,~\cite[Lemma~2.2.3]{SorgerLecturesBundles}.

  The $\widehat\Aut$-equivariance follows from the equivariance in Proposition~\ref{pr:UniversalCentralizer}. Since $\Whit^{reg}_G$ is an ind-scheme (the points have no non-trivial automorphisms), this automatically descends to $\widetilde\Aut$-equivariance.

  (iii) Similarly to part~(ii), we have
  \[
    \St_G^{reg,reg}=\Higgs^{reg}_G(\bbD)\times_{\Higgs_G(\bbDo)}\Higgs^{reg}_G(\bbD)=
    BL^+\bZ_G\times_{BL\bZ_G} BL^+\bZ_G.
  \]
  Using the cartesian diagram
  \[
  \begin{CD}
    BL^\flat\bZ_G @>>> BL^\flat\bZ_G\times_{\Hitch(\bbDo)}\Hitch(\bbD)\\
    @VVV @VVV\\
    \Hitch(\bbD) @>\Delta_{\Hitch}>> \Hitch(\bbD)\times_{\Hitch(\bbDo)}\Hitch(\bbD)=\Hitch^{(2)},
  \end{CD}
  \]
  we calculate
  \begin{multline*}
    \St_G^{reg,reg,\Delta}=
    (BL^+\bZ_G\times_{BL\bZ_G} BL^+\bZ_G)\underset{\Hitch(\bbD)\times_{\Hitch(\bbDo)}\Hitch(\bbD)}\times\Hitch(\bbD)\\=
    (BL^+\bZ_G\times_{BL\bZ_G} BL^+\bZ_G)\underset{BL^\flat\bZ_G\times_{\Hitch(\bbDo)}\Hitch(\bbD)}{\times}BL^\flat\bZ_G\\=
    (BL^+\bZ_G\times_{BL\bZ_G} BL^+\bZ_G)\underset{BL^\flat\bZ_G\times_{BL\bZ_G}BL^\flat\bZ_G}{\times}BL^\flat\bZ_G\\=
    BL^+\bZ_G\times_{BL^\flat\bZ_G}BL^+\bZ_G=L^+\bZ_G\backslash L^\flat\bZ_G/L^+\bZ_G.\qedhere
  \end{multline*}
  Again, the equivariance follows from Proposition~\ref{pr:UniversalCentralizer}(ii,iii).
\end{proof}

\begin{remarks}
  (i) The extension~\eqref{eq:Extension} gives an extension
  \[
    1\to L^+\bZ_G\to L^+\widehat\bZ_G\to L^+\gms{\fg/\!/G}\to1,
  \]
  which induces an action of $L^+\gm$ on $BL^+\bZ_G$ and, in turn, an action of $\widetilde\Aut$ on $BL^+\bZ_G$. The equivalence of part~(i) is $\widetilde\Aut$-equivariant if one considers the above twisted action on $BL^+\bZ_G$. A similar statement holds for part~(iii).

  (ii) It seems plausible that we have
  \begin{multline*}
    \St_G^{reg,reg}\simeq(L^+\bZ_G\backslash L^\flat\bZ_G/L^+\bZ_G)\times_{\Hitch(\bbDo)}\Hitch(\bbD)\simeq (L^+\bZ_G\backslash L^\flat\bZ_G/L^+\bZ_G)\times_{\Hitch(\bbD)}\Hitch^{(2)}
    \\ \simeq\Whit^{reg}_G\times_{\Hitch(\bbDo)}\Higgs^{reg}_G(\bbD).
  \end{multline*}
  More generally, let $\St_G^{reg,any}$ be given by the condition that $\Phi_1$ is regular at the special point of $\bbD$. Using the action of the group stack $\Higgs^{reg}_G(\bbD)$ on $\Higgs_G(\bbD)$, we should be able to show that
  \[
    \St_G^{reg,any}\simeq\Whit_G\times_{\Hitch(\bbDo)}\Higgs^{reg}_G(\bbD).
  \]
  However, it seems that these isomorphisms are not coordinate independent.
\end{remarks}

Despite two of the isomorphisms in Proposition~\ref{pr:reg} being only $\widehat\Aut$-equivariant, the full $\widetilde\Aut$-equivariance can be restored on the categorical level.
\begin{lemma}\label{lm:regQCoh}
  We have canonical t-exact $\widetilde\Aut$-equivariant equivalences of categories

  (i) $\QCoh(\Higgs^{reg}_G(\bbD))\simeq\QCoh(BL^+\bZ_G)$;

  (ii) $\QCoh(\St_G^{reg,reg,\Delta})\simeq\QCoh(L^+\bZ_G\backslash L^\flat\bZ_G/L^+\bZ_G$).
\end{lemma}
\begin{proof}
  An $\widehat\Aut$-equivariant equivalence of categories comes from Proposition~\ref{pr:reg}; denote it by $\Psi$. To upgrade this to an $\widetilde\Aut$-equivariance, we will modify the equivariance datum for $\widehat\Aut$. Consider the central element $z:=(2\rho^\vee)(-1)\in G(\kk)$ whose square is 1. This element acts trivially on $\bZ_G$ and thus on $BL^+\bZ_G$. Note that $z$ acts on Higgs bundles via automorphisms. Let
  \[
    \QCoh(\Higgs^{reg}_G(\bbD))=\cC^-\times\cC^+
  \]
  be the decomposition according to characters of $\mu_2$. Then the ``blocks'' $\cC^\pm$ are preserved by the action of $\widehat\Aut$. For an object $\cF\in\QCoh(\Higgs^{reg}_G(\bbD))$ and $g\in\widehat\Aut$, we have an equivariance isomorphism $\alpha_{g,\cF}\colon g(\Psi(\cF))\xrightarrow{\sim}\Psi(g(\cF))$. Let the character $\epsilon\colon\widehat\Aut\to\gm$ be the composition of the projection to $L^+\gm$ and the evaluation at 0. For $-1\in L^+\gm(\kk)\subset\widehat\Aut(\kk)$, we have $\alpha_{-1,\cF}\colon\Psi(\cF)\to\Psi(\cF)$ and $\alpha_{-1,\cF}=\pm1$ for $\cF\in\cC^\pm$. We replace $\alpha_{g,\cF}$ by $\epsilon(g)^{-1}\alpha_{g,\cF}$ on $\cC^-$. The new equivariance datum is trivial on $\mu_2\subset\widehat\Aut$ so descends to $\widetilde\Aut$. This proves~(i). Part~(ii) is proved similarly.
\end{proof}

\subsection{Cameral covers}\label{sect:Cameral}
Let $\overline\bbD_R=\Spf R\dbr t$ be the formal scheme version of the formal disc. Note that we can recover the ``usual'' formal disc as $\bbD_R=\Spec\Gamma(\overline\bbD_R)$, where $\Gamma(-)$ stands for the ring of global functions. We will write $\overline\bbD$ for $\overline\bbD_\kk$.

Recall that $\Hitch(\bbD)=\Hitch_G(\bbD)=L^+(\fg/\!/G)$ is the Hitchin base. Let $\mathbf b\colon\Spec R\to\Hitch(\bbD)$ be a test morphism. We can also view it as a morphism $\overline\bbD_R\to\fg/\!/G$. (Note that for a scheme $X$ finitely presentable over $\kk$ there is no difference between morphisms from $\overline\bbD_R$ to $X$ and morphisms from $\bbD_R$ to $X$.) \emph{The cameral cover\/} $\overline C_{\mathbf b}\to\overline\bbD_R$ is the fiber product
\[
\begin{CD}
  \overline C_{\mathbf b} @>>> \ft\\
  @VVV @VVV\\
  \overline\bbD_R @>\mathbf b>> \ft/\!/W,
  \end{CD}
\]
where we identify $\fg/\!/G$ with $\ft/\!/W$. Thus, a cameral cover is a finite $W$-cover of $\overline\bbD_R$. It is classical because the morphism $\ft\to\ft/\!/W$ is flat. We have the universal cameral cover $\overline C_{univ}\to\overline\bbD\times\Hitch(\bbD)$ so that $\overline C_{\mathbf b}=\overline C_{univ}\times_{\Hitch(\bbD)}\Spec R$.

\begin{remark}\label{rem:cameral}
  Alternatively, we can work with the schematic version of cameral covers $C_{\mathbf b}:=\bbD_R\widehat\times_{\ft/\!/W}\ft$, which can be recovered as $\Spec\Gamma(\overline C_{\mathbf b})$, where $\Gamma$ stands for the ring of global functions. The advantage of working with formal schemes is that they behave well with respect to base changes.
\end{remark}

Recall from Section~\ref{sect:MainRes} that $\Hitch^{sm}(\bbD)$ stands for the locus of formally smooth cameral covers. A cameral cover $\overline C_{\mathbf b}$ is formally smooth if and only if $b$ is transversal to the branch divisor. Let us be more precise. Let $\widetilde\divisor\subset\ft$ be the union of the root hyperplanes and $\widetilde\divisor_2\subset\widetilde\divisor$ be the union of pairwise intersections of root hyperplanes. These subschemes are $W$-invariant, so they descend to the subschemes $\divisor_2\subset\divisor\subset\ft/\!/W$.

\begin{proposition}\label{pr:Hitchsm}
  (i) For a field $K\supset\kk$ and $b\in\Hitch(\bbD)(K)$, the cameral cover $\overline C_{\mathbf b}\to\overline\bbD_K$ is formally smooth over $K$ if and only if $\mathbf b\colon\overline\bbD_K\to\ft/\!/W$ is such that $\mathbf b(0)\notin\divisor$ or $\mathbf b(0)\in \divisor-\divisor_2$ and $\mathbf b$ is transversal to $\divisor-\divisor_2$ at 0. In particular, every smooth cameral cover is unramified or simply-ramified.

  (ii) The locus $\Hitch^{sm}(\bbD)$ is an open $\widetilde\Aut$-invariant quasicompact subscheme of $\Hitch(\bbD)$ whose complement has codimension 2, unless $G$ is a torus, in which case $\Hitch^{sm}(\bbD)=\Hitch(\bbD)$. More precisely, let $T(\ft/\!/W)$ denote the total space of the tangent bundle of $\ft/\!/W$ and let
  \[
    \pi_{(2)}\colon\Hitch(\bbD)=L^+(\ft/\!/W)\to L^{(2)}(\ft/\!/W)=T(\ft/\!/W)
  \]
  be the truncation morphism. Then there is an open subscheme $T'\subset T(\ft/\!/W)$ whose complement has codimension 2, unless $G$ is a torus, and such that $\pi_{(2)}^{-1}(T')=\Hitch^{sm}(\bbD)$.
\end{proposition}
\begin{proof}
  (i) We may assume that $K$ is algebraically closed. The cameral cover $\overline C_{\mathbf b}$ is formally smooth if and only if for every closed point $x\in\overline C_{\mathbf b}(K)$, the tangent space $T_x\overline C_{\mathbf b}$ is 1-dimensional. By definition of $\overline C_{\mathbf b}$, we can write $x=(0,y)$, where $0\in\overline\bbD_K$, $y\in\ft$ is a point over $\mathbf b(0)\in\ft/\!/W$.

  Assume that $\mathbf b(0)\in\divisor_2$ so that $y\in\widetilde\divisor_2$. We have $\dim\Ker(T_y\ft\to T_{\mathbf b(0)}(\ft/\!/W))\ge2$, so $\dim T_x\overline C_{\mathbf b}\ge2$.

  Assume that $\mathbf b(0)\in\divisor-\divisor_2$ and $d\mathbf b(T_0\overline\bbD)\ne0$. Then $T_x\overline C_{\mathbf b}$ is identified with the preimage of $d\mathbf b(T_0\overline\bbD)$ in $T_y\ft$, which is 2- or 1-dimensional depending on whether $d\mathbf b(T_0\overline\bbD)$ is tangent to $\divisor$. If $d\mathbf b(T_0\overline\bbD)=0$, then $T_x\overline C_{\mathbf b}$ is 2-dimensional.

  Finally, if $\mathbf b(0)\notin\divisor$, then $\overline C_{\mathbf b}$ is formally smooth because $\ft-\widetilde\divisor\to\ft/\!/W-\divisor$ is \'etale.

  (ii) Let $T'$ denote the subset of $T(\ft/\!/W)$ consisting of pairs $(p,v)$, where $p\in\ft/\!/W-\divisor$, or $p\in\divisor-\divisor_2$ and $v$ is not tangent to $\divisor$. It is clear that $T'$ is open and its complement has codimension 2 (unless $G$ is a torus). By construction, $\Hitch^{sm}(\bbD)=\pi_{(2)}^{-1}(T')$. The $\widetilde\Aut$-invariance is clear.
\end{proof}

Set
\[
  \Higgs^{sm}_G(\bbD):=\Hitch^{sm}(\bbD)\times_{\Hitch(\bbD)}\Higgs_G(\bbD).
\]
\begin{proposition}\label{pr:SmoothRegular}
  We have
  \[
    \Higgs^{sm}_G(\bbD)\subset\Higgs^{reg}_G(\bbD).
  \]
\end{proposition}
\begin{proof}
  Let $\mathbf b\colon\bbD_R\to\fg/G$ be a point of the LHS; we need to show that its restriction to $\Spec R$ factors through $\fg^{reg}/G$. We may also assume that $R$ is an algebraically closed field and lift $\mathbf b$ to a morphism $\mathbf{\tilde b}\colon\bbD_R\to\fg$. We need to show that $x:=\mathbf{\tilde b}(0)\in\fg^{reg}$. Let $x=s+n$ be the Jordan decomposition. By Proposition~\ref{pr:Hitchsm}(i), the image of $x$ in $\fg/\!/G=\ft/\!/W$ is in the complement of $\divisor_2$. If this image is not in $\divisor$, then $x$ is regular semisimple and we are done. If $x\in\divisor-\divisor_2$, then the centralizer $\fz$ of $s$ in $\fg$ has semisimple rank 1 and we only need to show that $n\ne0$. If $n=0$, then the reduced divisor $\fg-\fg^{rs}$ is singular at $x$. Indeed, smooth locally near $x$, $\fg-\fg^{rs}$ is isomorphic to the product of a smooth scheme with $\fz-\fz^{rs}$, so we reduce the question to the obvious case $\fg=\sl_2$. Since $\fg-\fg^{rs}$ is the preimage of $\divisor$, the composition $\bbD_R\xrightarrow{\mathbf{\tilde b}}\fg\to\ft/\!/W$ cannot intersect $\divisor-\divisor_2$ transversally, contradicting Proposition~\ref{pr:Hitchsm}(i).
\end{proof}
Set
\[
\begin{split}
  \St_G^{sm}&:=\Hitch^{sm}(\bbD)\times_{\Hitch^{(2)}}\St_G=
  \Hitch^{sm}(\bbD)\times_{\Hitch(\bbD)}\St_G^{reg,reg,\Delta},\\
  \Whit_G^{sm}&:=\Hitch^{sm}(\bbD)\times_{\Hitch(\bbD)}\Whit_G=\Hitch^{sm}(\bbD)\times_{\Hitch(\bbD)}\Whit_G^{reg}.
\end{split}
\]
We will see in Lemma~\ref{lm:PropWhitSm} that $\St_G^{sm}$ and $\Whit_G^{sm}$ are classical. Combining Proposition~\ref{pr:reg}, Lemma~\ref{lm:regQCoh}, and Proposition~\ref{pr:SmoothRegular}, we obtain the following proposition.
\begin{proposition}\label{pr:sm}
(i) We have isomorphisms
  \[
  \begin{split}
    \Higgs^{sm}_G(\bbD)&\simeq BL^+\bZ_G|_{\Hitch^{sm}(\bbD)},\\
    \Whit_G^{sm}&\simeq (L^\flat\bZ_G/L^+\bZ_G)|_{\Hitch^{sm}(\bbD)},\\
    \St^{sm}_G&\simeq(L^+\bZ_G\backslash L^\flat\bZ_G/L^+\bZ_G)|_{\Hitch^{sm}(\bbD)}.
  \end{split}
  \]
The second isomorphism is $\widetilde\Aut$-equivariant. The first and the third isomorphisms are $\widetilde\Aut$-equivariant if there is a central cocharacter $\nu^\vee$ of $G$ such that $\nu^\vee(-1)=2\rho^\vee(-1)$ and $\widehat\Aut$-equivariant in general.

(ii) The induced $\widehat\Aut$-equivariant equivalences of categories
\[
\begin{split}
  \QCoh(\Higgs^{sm}_G(\bbD))&\xrightarrow{\sim}\QCoh(BL^+\bZ_G|_{\Hitch^{sm}(\bbD)})\text{ and }\\ \QCoh(\St^{sm}_G)&\xrightarrow{\sim}\QCoh((L^+\bZ_G\backslash L^\flat\bZ_G/L^+\bZ_G)|_{\Hitch^{sm}(\bbD)})
\end{split}
\]
can be made $\widetilde\Aut$-equivariant by changing the equivariance data.
\end{proposition}

\subsection{Spectral covers}\label{sect:SpectralCovers}
Assume that $G=\GL_{n,\kk}$. Then $W=S_n$ is a permutation group. Let $\mathbf b\colon\Spec R\to\Hitch(\bbD)$ be a test morphism. We view it as a morphism $\overline\bbD_R\to\fg/\!/G=\ft/\!/S_n$ and define the \emph{spectral cover\/} $\overline\Sigma_{\mathbf b}\to\overline\bbD_R$ as the fiber product
\[
\begin{CD}
  \overline\Sigma_{\mathbf b} @>>> \ft/\!/S_{n-1}\\
  @VVV @VVV\\
  \overline\bbD_R @>\mathbf b>> \ft/\!/S_n,
  \end{CD}
\]
where we identify the stabilizer of $n\in\{1,\ldots,n\}$ in $S_n$ with $S_{n-1}$. Thus, a spectral cover is a finite cover of $\overline\bbD_R$ of degree $n$. We have the universal spectral cover $\overline\Sigma_{univ}\to\overline\bbD\times\Hitch(\bbD)$ so that $\overline\Sigma_{\mathbf b}=\overline\Sigma_{univ}\times_{\Hitch(\bbD)}\Spec R$. We note that there is no difference between spectral covers and cameral covers when $n\le2$.
\begin{proposition}\label{pr:HitchSmSp}
  (i) The locus $\Hitch^{smsp}(\bbD)$ of formally smooth spectral covers is an open $\widetilde\Aut$-invariant quasicompact subscheme of $\Hitch(\bbD)$ whose complement has codimension 2 when $n>1$. More precisely, let $\pi_{(2)}$ be as in Proposition~\ref{pr:Hitchsm}. Then there is an open subscheme $T''\subset T(\ft/\!/W)$ whose complement has codimension 2 when $n>1$ and such that $\pi_{(2)}^{-1}(T'')=\Hitch^{smsp}(\bbD)$.

  (ii) The locus of smooth spectral covers contains the locus of smooth cameral covers. The containment is strict when $n>2$.
\end{proposition}
\begin{proof}
  (ii) Let $K$ be a field and $\mathbf b\in\Hitch(\bbD)(K)$. Notation being as in Proposition~\ref{pr:Hitchsm}, it is easy to see that the spectral cover $\overline\Sigma_{\mathbf b}\to\overline\bbD_K$ is formally smooth over $K$ if $\mathbf b(0)\notin\divisor$ or $\mathbf b(0)\in\divisor-\divisor_2$ and $\mathbf b$ is transversal to $\divisor-\divisor_2$ at 0. Now the containment follows from Proposition~\ref{pr:Hitchsm}(i). To show that the containment is strict when $n>2$, it is enough to take any $\mathbf b\in\Hitch(\bbD)(K)$ such that $\overline\Sigma_{\mathbf b}$ is smooth and has a ramification point of index greater than 2.

  The proof of part (i) is an easy explicit calculation.
\end{proof}

Set
\[
  \Higgs^{smsp}_{\GL_n}(\bbD):=\Hitch^{smsp}(\bbD)\times_{\Hitch(\bbD)}\Higgs_{\GL_n}(\bbD).
\]

\begin{proposition}\label{pr:SmoothSpRegular}
  We have
  \[
    \Higgs^{smsp}_{\GL_n}(\bbD)\subset\Higgs^{reg}_{\GL_n}(\bbD).
  \]
\end{proposition}
\begin{proof}
   As in the proof of Proposition~\ref{pr:SmoothRegular} let $R$ be an algebraically closed field and $\mathbf{\tilde b}\colon\overline\bbD_R\to\gl(n)$ be such that the corresponding spectral cover is formally smooth. We need to show that $\mathbf{\tilde b}(0)$ is regular. If not, let $\lambda_0\in R$ be an eigenvalue of $\mathbf{\tilde b}(0)$ with geometric multiplicity at least 2. Then both partial derivatives of $P(\lambda,t):=\det(\mathbf{\tilde b}(t)-\lambda\Id)$ vanish at $(\lambda_0,0)$, so the spectral cover is singular at this point.
\end{proof}

\section{A version of Contou-Carr\`ere duality}\label{sect:VersionContouCarrere}
In this section, after defining the notion of a perfect pairing between fppf sheaves of commutative groups, we construct a perfect pairing generalizing the Contou-Carr\`ere duality, which is a perfect pairing between $L\gm$ and itself. The pairing is basically an instance of a construction in~\cite{BeilinsonBlochEsnault2001epsilon}. The pairing will be used in Section~\ref{sect:CartierHitchin} as a starting point for constructing the duality for the Hitchin systems. The proof is inspired by~\cite[Thm.~5.2.1]{CampbellHayash2017CFT}. The main results of this section are Theorem~\ref{th:CartierCovers} and Corollary~\ref{cor:Contou}.

All schemes and ind-schemes in this section are classical by default and we mostly work over affine noetherian bases. We work with fppf sheaves of commutative groups; the quotients are always sheaf quotients.

\subsection{Generalities on Cartier duality}
Let $H$ be a scheme and $\bA$ and $\bA^\vee$ be fppf sheaves of commutative groups.
\begin{definition}\label{def:PerfPair}
  A \emph{perfect pairing\/} between the fppf sheaves of commutative groups $\bA$ and $\bA^\vee$ is a bilinear morphism
  \[
    \bA\times_H\bA^\vee\to\gms{H}
  \]
  that induces isomorphisms
  \[
    D_1\colon\bA^\vee\xrightarrow{\sim}\uHom_{H\grp}(\bA,\gms{H})
    \text{  and }
    D_2\colon\bA\xrightarrow{\sim}\uHom_{H\grp}(\bA^\vee,\gms{H}),
  \]
  where $\uHom_{H\grp}$ stands for the fppf sheaf of homomorphisms of sheaves of groups over $H$. In this case we also say that $\bA$ and $\bA^\vee$ are \emph{Cartier dual}.
\end{definition}
We note that in Section~\ref{sect:EquivCat} we will extend this definition to the case when the base is allowed to be a geometric stack.

Similarly to~\cite[Def.~2.5.7]{ArinkinMundinger2025Cartier} we define the notion of a coflat ind-scheme. Our definition is slightly more restrictive as we assume that our ind-scheme is ind-finite.
\begin{definition}\label{def:coflat}
  Let $R$ be a classical ring and $X$ be an $R$-ind-scheme. We say that $X$ is \emph{coflat\/} over $R$ if we can write $X=\colim_{i=1}^\infty\Spec B_i$, where $B_i$ are $R$-algebras locally free of finite rank as $R$-modules and the morphisms $\Spec B_i\to\Spec B_{i+1}$ are closed embeddings. An $R$-group ind-scheme is coflat if the underlying $R$-ind-scheme is.
\end{definition}

Recall from~\cite{RaynaudGruson1971} that a countably generated $R$-module $M$ is flat Mittag-Leffler if and only if it is projective.
The following easy corollary of~\cite{ArinkinMundinger2025Cartier} allows us to check that only one morphism in Definition~\ref{def:PerfPair} is an isomorphism in the coflat and flat Mittag-Leffler cases.
\begin{proposition}\label{pr:D2suffices}
  Let $\bA$ and $\bA^\vee$ be fppf sheaves of commutative groups over an affine noetherian scheme $\Spec R$.
  Let $\langle\ ,\ \rangle\colon\bA\times_R\bA^\vee\to\gms{R}$ be a pairing such that the induced morphism
  \begin{equation}\label{eq:D2}
    D_2\colon\bA\to\uHom_{R\grp}(\bA^\vee,\gms{R})
  \end{equation}
  is an isomorphism. Assume that $\bA^\vee$ is represented by a coflat $R$-group ind-scheme or $\bA^\vee$ is represented by $\Spec B$, where $B$ is a flat Mittag-Leffler $R$-module. Then the pairing is perfect.
\end{proposition}
\begin{proof}
  We just need to check that $D_1$ in Definition~\ref{def:PerfPair} is an isomorphism. By~\cite[Def.~2.5.7, Thm.~3.1.5, Cor.~3.1.6]{ArinkinMundinger2025Cartier} $\bA^\vee$ has a Cartier dual group scheme or ind-scheme $\bA'$ and isomorphism~\eqref{eq:D2} identifies $\bA$ with $\bA'$.
\end{proof}

\begin{lemma}\label{lm:Ext}
  Let $\bA$ and $\bA^\vee$ be fppf sheaves of commutative groups over a scheme $H$ and let $\langle\ ,\ \rangle\colon \bA\times_H\bA^\vee\to\gms{H}$ be a bilinear pairing. Let $\bA^+\subset\bA$ and $\bA^{\vee,+}\subset\bA^\vee$ be subsheaves of groups. Assume that the restriction of the pairing to $\bA^+\times_H\bA^{\vee,+}$ is trivial. Assume additionally that the induced pairings $\bA/\bA^+\times_H\bA^{\vee,+}\to\gms{H}$ and $\bA^+\times_H\bA^\vee/\bA^{\vee,+}\to\gms{H}$ are perfect. Then $\langle\ ,\ \rangle$ is perfect and $\bA^+$ and $\bA^{\vee,+}$ are each other's orthogonal complements.
\end{lemma}
\begin{proof}
  We show that $D_1\colon\bA^\vee\to\uHom_{H\grp}(\bA,\gms{H})$ is an isomorphism of sheaves (then, by symmetry, $D_2$ is an isomorphism as well). Since $\uHom_{H\grp}(\bA,\gms{H})$ is the sheafification of $H'\mapsto\Hom(\bA_{H'},\gms{H'})$, this boils down to two statements:

  (i) If $\alpha\in\bA^\vee(H')$ is such that $\langle-,\alpha\rangle=0$, then $\alpha|_{H''}=0$ for a certain cover $H''\to H'$.

  (ii) If $\hat\beta\in\Hom(\bA_{H'},\gms{H'})$, then for a certain cover $H''\to H'$, there is $\alpha\in\bA^\vee(H'')$ such that $\langle-,\alpha\rangle=\hat\beta|_{H''}$.

  To prove (i), note that since the pairing $\bA^+\times_H\bA^\vee/\bA^{\vee,+}\to\gms{H}$ is perfect, replacing $H'$ with a cover, we may assume that $\alpha\in\bA^{\vee,+}(H')$. Now the statement follows because the pairing $\bA/\bA^+\times_H\bA^{\vee,+}\to\gms{H}$ is perfect.

  To prove (ii), note that replacing $H'$ with a cover, we may assume that there is $\alpha'\in\bA^\vee(H')$ such that $\langle-,\alpha'\rangle$ agrees with $\hat\beta$ on $\bA^+$. Replacing $\hat\beta$ with $\hat\beta D_1(\alpha')^{-1}$, we may assume that $\hat\beta|_{\bA^+}=1$. Thus, $\hat\beta$ factors through a homomorphism $\tilde\beta\colon\bA/\bA^+\to\gms{H'}$. Since the pairing $\bA/\bA^+\times_H\bA^{\vee,+}\to\gms{H}$ is perfect, $\tilde\beta$ comes from an element of $\bA^{\vee,+}$ (possibly, after passing to a cover).

  It is also clear that $\bA^+$ is the orthogonal complement of $\bA^{\vee,+}$. By symmetry, $\bA^{\vee,+}$ is the orthogonal complement of $\bA^+$.
\end{proof}

It is easy to check whether an ind-scheme over a Dedekind base is coflat. We formulate and prove the necessary statement for ind-schemes over affine lines, leaving generalizations to the reader.
\begin{proposition}\label{pr:FsmoothCoflat}
  Let $\kk$ be a field. Let $X$ be an ind-finite ind-scheme formally smooth over $\A^1_\kk$ without isolated points. Then $X$ is $\A^1_\kk$-coflat.
\end{proposition}
\begin{proof}
  We start with a lemma.
  \begin{lemma}
    Let $Y$ be a scheme finite over $\A^1_\kk$ and having no isolated points. Then the projection factors as $Y\to Y'\to\A^1_\kk$, where $Y'$ is a nilpotent thickening of $Y$ (in particular, $Y$ is a closed subscheme of $Y'$) and $Y'$ is flat over $\A^1_\kk$.
  \end{lemma}
  \begin{proof}
    Write $Y=\Spec B$ and $\A^1_\kk=\Spec\kk[a]$. Let $\pi\colon\kk[a,x_1,\ldots,x_n]\to B$ be a surjective $\kk[a]$-morphism and $I$ be its kernel. Consider a primary decomposition
    \[
      I=\fp'_1\cap\ldots\cap\fp'_m
    \]
    and set $\fp_i:=\sqrt{\fp'_i}$. Then $\sqrt I=\cap_{i=1}^m\fp_i$. Reordering if necessary, we may assume that, for some integer $l$, $\fp_i$ are height $n$ primes for $i=1,\ldots,l$ and are maximal primes for $i=l+1,\ldots,m$. Let $N$ be such that $\fp_i^N\subset\fp'_i$ for all $i$. Let $\fp_i^{(j)}$ stand for the $j$-th symbolic power of $\fp_i$ (the $\fp_i$-primary component of $\fp_i^j$). By~\cite[Thm.~1.1(a)]{HochsterHunekeSymbolicPowers}, we have $\fq_i:=\fp_i^{((n+1)N)}\subset\fp_i^N$. Note also that, since $Y$ has no isolated points, for all $j>l$, there is $j'\le l$ such that $\fp_{j'}\subset\fp_j$. Thus
    \[
      J:=\cap_{i=1}^l\fq_i\subset\cap_{i=1}^l\fp_i^N\subset\cap_{i=1}^m\fp_i^N\subset I.
    \]
    Also, $\sqrt I=\sqrt J$, so $Y':=\Spec(\kk[a,x_1,\ldots,x_n]/J)$ is a nilpotent thickening of $Y$.

    It remains to show that $Y'$ is flat over $\kk[a]$. Since finitely generated modules over Dedekind domains are flat if and only if they have no torsion, we need to show the following: if $f\in\kk[a,x_1,\ldots,x_n]/J$ is such that $pf=0$, for some $p\in k[a]-0$, then $f=0$. For all $i$ we have $p\tilde f\in J\subset\fq_i$, where $\tilde f\in\kk[a,x_1,\ldots,x_n]$ is a lift of $f$. Since the fibers of $Y\to\A_\kk^1$ are finite, $p\notin\fp_i$ for $i=1,\ldots,l$, so $\tilde f\in\fq_i$ because $\fq_i$ is $\fp_i$-primary. We conclude that $\tilde f\in J$, so $f=0$.
  \end{proof}
  We return to the proof of Proposition~\ref{pr:FsmoothCoflat}. Write $X=\colim X_i$, where $X_i$ are $\A^1_\kk$-finite schemes and $X_i\to X_j$ is a closed embedding when $i<j$. Write $X_i=X'_i\sqcup F_i$, where $F_i$ is the closed subscheme of isolated points of $X_i$. Since $X$ has no isolated points, $X_i\to X_j$ factors through $X'_j$ for $j\gg i$. Thus $X=\colim X'_i$ and we may assume from the beginning that $X_i$ have no isolated points.

  Write $X_i=\Spec B_i$. The $\kk[a]$-torsion submodule $T_i\subset B_i$ is an ideal of $B_i$. Set $B_i':=B_i/T_i$ and $X_i':=\Spec B_i'$. Then $X_i'$ are $\A^1_\kk$-flat.

  Set $X':=\colim X_i'$ so that $X'$ is $\A^1_\kk$-coflat. We claim that $X' =X$. It is enough to show that $X_i\to X$ factors through $X_j'$ for $j\gg i$. Let us factor $X_i\to Y\to\A^1_\kk$ as in the lemma. Since $X$ is formally smooth over $\A^1_\kk$, $X_i\to X$ lifts to an $\A_\kk^1$-morphism $Y\to X$, which factors through $X_j$ for some $j$, so through $X_j'$ as well, as $Y$ is $\A^1_\kk$-flat.
\end{proof}

\subsection{A Contou-Carr\`ere pairing for spectral covers}\label{sect:ContouCarrere}
\begin{theorem}\label{th:CartierCovers}
  Let $R$ be a noetherian ring and $\Spec B$ be a finite, flat, and surjective cover of $\bbD_R=\Spec R\dbr t$ such that $\Spec B$ is formally smooth over $\Spec R$. Denote by $\bL^+$ and $\bL$ the presheaves sending an $R$-algebra $R'$ to $(B\otimes_{R\dbr t}R'\dbr t)^\times$ and $(B\otimes_{R\dbr t}R'\dpr t)^\times$ respectively. Then $\bL^+$ and $\bL$ are sheaves and there is a perfect pairing between $\bL$ and itself such that $\bL^+$ is its own orthogonal complement. This pairing is invariant under $R$-automorphisms of $B$ and functorial with respect to base changes $\Spec R'\to\Spec R$.
\end{theorem}
We will prove this theorem at the end of the subsection.
First of all, we want to justify that $\bL^+$ and $\bL$ are sheaves. This follows from the next lemma.
\begin{lemma}\label{lm:L+Lrepresented}
  The presheaves $\bL^+$ and $\bL$ are represented by an affine scheme and an ind-affine ind-scheme respectively. Moreover, the ring of functions of $\bL^+$ is countably generated over $R$.
\end{lemma}
\begin{proof}
  Consider the presheaf $\bE'$ sending an $R$-algebra $R'$ to the set of $R'\dpr t$-module endomorphisms of $B\otimes_{R\dbr t}R'\dpr t$. This presheaf is represented by an ind-affine ind-scheme. Indeed, since $B$ is finite and flat over the noetherian ring $R\dbr t$, we can find a locally free $R\dbr t$-module $M$ such that $B\oplus M\simeq R\dbr t^m$ for some $m$. The presheaf $R'\to\End_{R'\dpr t}R'\dpr t^m\simeq L_R\A_R^{m^2}$ is represented by an ind-affine ind-scheme according to Lemma~\ref{lm:LoopsRepresented}(i). Now $\bE'$ is seen to be its closed sub-ind-scheme by passing to a Zariski cover such that $B$ and $M$ become free $R\dbr t$-modules.

  Let $\bL'$ be the presheaf $R'\mapsto B\otimes_{R\dbr t}R'\dpr t$. For an $R$-algebra $R'$, we have a regular representation $\iota_{R'}\colon\bL'(R')\to\bE'(R')$ whose left inverse $\pi_{R'}$ is given by applying an endomorphism of $B\otimes_{R\dbr t}R'\dpr t$ to the unity of the ring $B\otimes_{R\dbr t}R'\dpr t$. The maps $\iota_{R'}$ and $\pi_{R'}$ give the morphisms of presheaves $\iota\colon\bL'\to\bE'$ and $\pi\colon\bE'\to\bL'$ such that $\pi\circ\iota=\Id_{\bL'}$. Thus, $\iota$ identifies $\bL'$ with the subpresheaf of $\bE'$ given by
  \[
    \{b\in\End_{R'\dpr t}(B\otimes_{R\dbr t}R'\dpr t)\colon\iota_{R'}(\pi_{R'}(b))=b\}.
  \]
  This is easily seen to be a closed condition. Thus $\bL'$ is represented by an ind-affine ind-scheme. Embedding $\bL$ into $\bL'$ as $\bL(R')=\{(b_1,b_2)\in\bL'(R')\times\bL'(R')\colon b_1b_2=1\}$, we prove that $\bL$ is represented by an ind-affine ind-scheme. The statement about $\bL^+$ is proved similarly. The statement about countable generation follows from the similar statement about $L^+_R\A_R^{m^2}$.
\end{proof}

Set $\overline C:=\Spf B$, where we equip $B$ with the $t$-adic topology. We start with two lemmas about $\overline C$.
\begin{lemma}\label{lm:LocPrincipal}
  Let $\sigma\colon\Spec R\to\overline C$ be a section. Then its image is a Zariski $R$-locally principal closed subset of $\overline C$. More precisely, its ideal is locally generated by an element of $B$ dividing $t^n$ for some $n$.
\end{lemma}
\begin{proof}
  Since $\overline C=\colim_n\Spec B/t^nB$, $\sigma$ corresponds to an ideal $I\subset B$ such that $t^n\in I$ for some $n$. Let $\fm\subset R$ be a maximal ideal. We have an isomorphism of $R$-modules $B\approx I\oplus R$, which shows that $\fm I=\fm B\cap I$. By formal smoothness $B/\fm B$ is the product of finitely many semilocal Dedekind domains (use~\cite[Tag~0H7U]{StacksProject}). Since such domains are principal ideal domains, the ideal $I/\fm I=I/(\fm B\cap I)\subset B/\fm B$ is generated by some $s\in B/\fm B$. Let $\tilde s\in I$ be a lift of $s$. Since $R$ is noetherian and $I/t^{2n}B$ is a finitely generated $R$-module, Nakayama's Lemma shows that $\tilde s+t^{2n}B$ generates $I/t^{2n}B$ in a neighborhood of $\fm$. Localizing, we may assume that $\tilde s+t^{2n}B$ generates $I/t^{2n}B$ so that $t^n(I/\tilde sB)=I/\tilde sB$. Since $B$ is finite over $R\dbr t$, $t$ is in the Jacobson radical of $B$, so Nakayama's Lemma shows that $\tilde sB=I$. Since $t^n\in I$, $\tilde s$ divides $t^n$.
\end{proof}

\begin{lemma}\label{lm:IdealsPrincipal}
  Let $I\subset B$ be an ideal such that $t^n\in I$ for some $n$ and $B/I$ is a locally free $R$-module of rank $d$. Then there are an fppf cover $R\to R'$ and elements $s_1,\ldots,s_d\in B':=B\otimes_{R\dbr t}R'\dbr t$ such that $IB'=s_1\cdots s_dB'$ and each $s_i$ generates the ideal of an $R'$-point of $\overline C$. That is, each $s_i$ divides a power of $t$ and $B'/s_iB'\simeq R'$.
\end{lemma}
\begin{proof}
  We argue by induction on $d$. If $d=0$, then $I=B$ and there is nothing to prove.

  Let $d\ge1$ and set $R_1:=B/I$. This is a finite locally free $R$-algebra of rank $d\ge1$, so $R\to R_1$ is an fppf cover; note that $R_1$ is noetherian. Set $B_1:=B\otimes_{R\dbr t}R_1\dbr t$. Since $t^n\in I$, the homomorphism $B\to R_1$ is an $R_1$-point $\sigma$ of $\overline C$. Let $J\subset B_1$ be its ideal, so that $B_1/J\simeq R_1$. Since $\sigma$ annihilates $I$, we have $IB_1\subset J$.

  By Lemma~\ref{lm:LocPrincipal}, after replacing $R_1$ by a Zariski cover, we may assume that $J=s_1B_1$, where $s_1$ divides a power of $t$. In particular, $s_1$ is a non-zero divisor in $B_1$. Set
  \[
    I_1:=\{b\in B_1\colon s_1b\in IB_1\}.
  \]
  This is an ideal of $B_1$ containing $t^n$, and $IB_1=s_1I_1$ because $IB_1\subset J=s_1B_1$. Multiplication by $s_1$ gives an exact sequence
  \[
    0\to B_1/I_1\xrightarrow{\cdot s_1}B_1/IB_1\to B_1/J\to0.
  \]
  Here $B_1/IB_1\simeq(B/I)\otimes_RR_1$ is locally free of rank $d$ over $R_1$, and $B_1/J\simeq R_1$. Hence $B_1/I_1$ is a locally free $R_1$-module of rank $d-1$.

  By the induction hypothesis applied to $R_1$, $B_1$, and $I_1$, there are an fppf cover $R_1\to R'$ and elements $s_2,\ldots,s_d\in B'$ such that $I_1B'=s_2\cdots s_dB'$ and each of them generates the ideal of an $R'$-point of $\overline C$. Then $IB'=s_1s_2\cdots s_dB'$. Moreover, $s_1$ generates the ideal of the $R'$-point of $\overline C$ obtained from $\sigma$ by base change.
\end{proof}

Consider the sheaf quotient $\Gr:=\bL/\bL^+$ (the ``affine Grassmannian'').
\begin{lemma}\label{lm:GrRepresented}
  The sheaf $\Gr$ is represented by an ind-scheme of ind-finite type over $R$.
\end{lemma}
\begin{proof}
  Let notation be as in the proof of Lemma~\ref{lm:L+Lrepresented}. Consider the presheaf $\bE$ sending an $R$-algebra $R'$ to the set of $R'\dpr t$-module automorphisms of $B\otimes_{R\dbr t}R'\dpr t$. We identify $\bE$ with a closed sub-ind-scheme of $\bE'\times\bE'$ given by
  \[
    \bE(R')=\{(b,b')\in\bE'(R')\times\bE'(R')\colon b'b=1\}
  \]
  via $b\mapsto(b,b^{-1})$. In particular, we see that $\bE$ is a sheaf. Similarly, we have a sheaf $\bE^+$ sending an $R$-algebra $R'$ to the set of $R'\dbr t$-module automorphisms of $B\otimes_{R\dbr t}R'\dbr t$.

  Similarly to~\cite[Sect.~4.5.1, Lemma]{BeilinsonDrinfeldHitchin}, one checks that the sheaf quotient $\bE/\bE^+$ is isomorphic to a closed sub-ind-scheme of the affine Grassmannian of $\GL_{m,R}$. In more detail, consider the embedding $\bE\to L_R\GL_{m,R}$ sending an automorphism $b$ of $B\otimes_{R\dbr t}R'\dpr t$ to $b\oplus\Id_{M'}$, where $M'=M\otimes_{R\dbr t}R'\dpr t$. It is easy to see that $R'\mapsto\bE(R')\cdot L^+_R\GL_{m,R}(R')$ is represented by a closed sub-ind-scheme $Y$ of $L_R\GL_{m,R}$. Since $Y$ is $L^+_R\GL_{m,R}$-invariant, there is a unique closed sub-ind-scheme $Y'$ of $\Gr_{\GL_{m,R}}$ whose preimage in $L_R\GL_{m,R}$ is equal to $Y$. The natural projection $\bE\to Y'$ is an $\bE^+$-torsor, so $Y'\simeq\bE/\bE^+$. We see that $\bE/\bE^+$ is represented by an ind-scheme of ind-finite type over $R$, because the same is true for the affine Grassmannian of $\GL_{m,R}$ (see Proposition~\ref{pr:L_classical}(i)).

  Now it suffices to show that $\Gr$ is isomorphic to a closed sub-ind-scheme of $\bE/\bE^+$. Let $R'$ be an $R$-algebra and set $B':=B\otimes_{R\dbr t}R'\dbr t$, so that $B\otimes_{R\dbr t}R'\dpr t=B'[t^{-1}]$. Then the $R'$-points of $\bE/\bE^+$ are the $R'\dbr t$-submodules $\Lambda\subset B'[t^{-1}]$ such that $t^NB'\subset\Lambda\subset t^{-N}B'$ for $N\gg0$ and $t^{-N}B'/\Lambda$ is a finitely generated projective $R'$-module. We call such $\Lambda$ \emph{lattices}. The point of $\bE/\bE^+$ given by $b\in\bE(R')$ is the lattice $b(B')$.

  The condition that a lattice $\Lambda$ is $B'$-stable is closed. Indeed, let $b_1,\dots,b_k$ generate $B$ as an $R\dbr t$-module. Each $b_j$ induces an endomorphism of the finitely generated projective $R'$-module $V:=t^{-N}B'/t^NB'$. The lattice $\Lambda$ is $B'$-stable if and only if each composition
  \[
    \Lambda/t^NB'\hookrightarrow V\xrightarrow{b_j}V\to V/(\Lambda/t^NB')
  \]
  vanishes. Let $Z\subset\bE/\bE^+$ be the closed sub-ind-scheme of $B'$-stable lattices. We will show that $\Gr$ is isomorphic to $Z$.

  For $s\in\bL(R')$ the lattice $sB'$ is $B'$-stable, so we get a morphism $\Gr\to Z$ given by $s\mapsto sB'$. It is a monomorphism: if $sB'=s'B'$, then $s^{-1}s'$ and $s'^{-1}s$ lie in $B'$, so $s^{-1}s'\in(B')^\times=\bL^+(R')$.

  It remains to show that every $\Lambda\in Z(R')$ is fppf locally on $R'$ of the form $sB'$ with $s\in\bL$. Since $\bE/\bE^+$ is an ind-scheme of ind-finite type over the noetherian ring $R$, the point $\Lambda$ is obtained by base change from a point over a finitely generated $R$-subalgebra of $R'$. Thus we may assume that $R'$ is noetherian. Let $N$ be as above and set $I:=t^N\Lambda$. Then $I$ is an ideal of $B'$ containing $t^{2N}$, and $B'/I\simeq t^{-N}B'/\Lambda$ is a finitely generated projective $R'$-module. By Lemma~\ref{lm:IdealsPrincipal}, fppf locally on $R'$ we have $I=sB'$ for some $s\in B'$ dividing a power of $t$. Then $s$ is invertible in $B'[t^{-1}]$, so $t^{-N}s\in\bL(R')$ and $\Lambda=t^{-N}sB'$.
\end{proof}
\begin{remarks}
  (i) In fact, a stronger statement is true, see Lemma~\ref{lm:Generates}.

  (ii) The above lemma allows us to work with noetherian test rings $R'$. This is important because for such $R'$, $B\otimes_{R\dbr t}R'\dbr t$ is $R'$-flat (being locally free over $R'\dbr t$).

  (iii) The proof shows that $\Gr$ is the closed sub-ind-scheme of $\bE/\bE^+$ parameterizing $B\otimes_{R\dbr t}R'\dbr t$-stable lattices.
\end{remarks}

Let $\bL^{\ge0}$ be the closed sub-ind-scheme of $\bL$ given by
\[
  \bL^{\ge0}(R'):=(B\otimes_{R\dbr t}R'\dbr t)\cap(B\otimes_{R\dbr t}R'\dpr t)^\times.
\]
In other words, $\bL^{\ge0}(R')$ consists of the elements of $B\otimes_{R\dbr t}R'\dbr t$ that divide $t^n$ for some $n\ge0$. Set $\Gr^{\ge0}:=\bL^{\ge0}/\bL^+$; this is a closed sub-ind-scheme of $\Gr$. In terms of the proof of Lemma~\ref{lm:GrRepresented}, $\Gr^{\ge0}$ parameterizes the $B'$-stable lattices contained in $B'$. Indeed, such a lattice is fppf locally of the form $sB'$ with $s\in\bL$, and then $s\in sB'\subset B'$.

The following lemma allows us to decompose $\Gr^{\ge0}$ according to a degree that we will define below.
\begin{lemma}\label{lm:LocFree}
  Let $R'$ be a noetherian $R$-algebra and let $s\in B':=B\otimes_{R\dbr t}R'\dbr t$ divide $t^n$ for some $n$. Then $B'/sB'$ is locally free as an $R'$-module.
\end{lemma}
\begin{proof}
  Since $s$ is a non-zero divisor, $0\to B'\xrightarrow{\cdot s}B'\to B'/sB'\to0$ is a flat resolution of $B'/sB'$. Thus for a maximal ideal $\fm\subset R'$ we have $\Tor_1^{R'}(R'/\fm,B'/sB')=\Ker(B'/\fm B'\xrightarrow{\cdot s}B'/\fm B')$. It remains to note that by $(R'/\fm)\dbr t$-flatness of $B'/\fm B'$, $t^n$ is a non-zero divisor in $B'/\fm B'$, hence so is $s$.
\end{proof}
\begin{remark}
  Using Lemmas~\ref{lm:IdealsPrincipal} and~\ref{lm:LocFree}, we can identify $\Gr^{\ge0}$ with the moduli space of $R$-relative effective Cartier divisors in $\overline C$, as in~\cite[Sect.~4.6]{CampbellHayash2017CFT}. We can also identify $\Gr$ with the moduli space of line bundles on $\Spec B$ trivialized on $\Spec B[t^{-1}]$, cf.~\cite[Sect.~4.5]{CampbellHayash2017CFT}.
\end{remark}
We want to decompose $\Gr^{\ge0}$ as $\bigsqcup_{n\ge0}\Gr^n$. To this end, we need to assign a nonnegative integer to each $R$-algebra $R'$ with connected $\Spec R'$ and each point $s\in\Gr^{\ge0}(R')$. By Lemma~\ref{lm:GrRepresented} it is enough to consider the case when $R'$ is noetherian. We may also assume that $s$ lifts to an element $s'\in B'=B\otimes_{R\dbr t}R'\dbr t$. Then by the previous lemma $B'/s'B'$ is locally free, and we define the integer to be its $R'$-rank. This rank does not depend on the lift, since $B'/s'B'$ only depends on the lattice $s'B'$. By Lemma~\ref{lm:IdealsPrincipal}, $\Gr^n$ is identified with the space of ideals $I\subset B'$ containing a power of $t$ such that $B'/I$ is locally free of rank $n$.

It is clear that $\Gr^0=\Spec R$ is the unit section. Our next goal is to define the Abel--Jacobi morphism.

\begin{lemma}\label{lm:AJ}
  There is a canonical isomorphism $\AJ\colon\overline C\xrightarrow{\sim}\Gr^1$.
\end{lemma}
\begin{proof}
  Let $R'$ be a noetherian $R$-algebra. Giving a point $s\in\overline C(R')$ is the same as giving a morphism of $R'$-algebras $\sigma\colon B'\to R'$ such that $t^n$ is in the kernel for some $n$ (again, $B'=B\otimes_{R\dbr t}R'\dbr t$). Applying Lemma~\ref{lm:LocPrincipal} to $R'$ and $\Spf B'$, we see that the kernel of $\sigma$ is a locally principal ideal. The local generators of this ideal give local sections of $\bL^{\ge0}$ whose images in $\Gr^{\ge0}$ glue to an element of $\Gr^1(R')$.

  Conversely, if $s\in\Gr^1(R')$, then we may assume that $s$ lifts to an element $\tilde s\in B'$. Localizing further, we may assume that $B'/\tilde sB'\simeq R'$. The composition $B\to B'/\tilde sB'\xrightarrow{\sim}R'$ is an $R'$-point of $\overline C$. It is clear that these two constructions are inverse to each other.
\end{proof}

\begin{lemma}\label{lm:Generates}
  (i) The multiplication morphism $\Gr^1\times_R\Gr^1\times_R\ldots\times_R\Gr^1\to\Gr^n$ is finite, flat,  surjective, and has degree $n!$.

  (ii) The image of $\AJ$ generates $\Gr$ fppf locally as a group ind-scheme. In particular, $\Gr$ is ind-finite and formally smooth over $R$.

  (iii) We have $\Gr^n\simeq\Sym^n_R\Gr^1$.

  (iv) $\Gr$ is $R$-coflat.
\end{lemma}
\begin{proof}
  (i) Surjectivity follows from Lemma~\ref{lm:IdealsPrincipal}. To show that the morphism is finite and flat, we proceed by induction on $n$, the cases $n=0,1$ being obvious. To prove the step of induction it suffices to show that the surjective multiplication morphism
  \begin{equation}\label{eq:Addition}
    \overline C\times_R\Gr^n\to\Gr^{n+1}.
  \end{equation}
  is finite, flat, and has degree $n+1$. Now let $R'$ be a noetherian ring and $\sigma\colon\Spec R'\to\Gr^{n+1}$ be a morphism corresponding to $s\in B'=B\otimes_{R\dbr t}R'\dbr t$. It is enough to check that the pullback of~\eqref{eq:Addition} via $\sigma$ is isomorphic to $\Spec B'/sB'\to\Spec R'$, which is finite and flat by Lemma~\ref{lm:LocFree}, and has degree $n+1$ by definition of the degree. To prove this claim, note that for an f  $R'$-algebra $R''$, to lift the morphism $\Spec R''\to\Spec R'\xrightarrow{\sigma}\Gr^{n+1}$ to $\Gr^1\times_R\Gr^n$ is equivalent (up to localization) to factoring the image of $s$ in $B'':=B\otimes_{R\dbr t}R''\dbr t$ as $s_1s_n$ in such a way that $B''/s_1B''\simeq R''$ as an $R''$-module. By Lemma~\ref{lm:LocPrincipal} this is the same (again, up to localization) as giving a morphism $B''\to R''$ of $R''$-algebras that sends $s$ to 0. But this is the same as giving an $R'$-morphism $\Spec R''\to\Spec B'/sB'$. The claim is proved. (The above proof shows that~\eqref{eq:Addition} is identified with the universal degree $n+1$ effective Cartier divisor over $\Gr^{n+1}$.)

  (ii) Clearly, $\Gr^{\ge0}$ generates $\Gr$ fppf locally (cf.~\cite[Prop.~4.6.1]{CampbellHayash2017CFT}). Thus (ii) follows from~(i) (formal smoothness follows by descent).

  (iii) It is clear that the morphism from part~(i) factors as
  \[
    \Gr^1\times_R\Gr^1\times_R\ldots\times_R\Gr^1\xrightarrow{\alpha}\Sym^n_R\Gr^1\xrightarrow{\beta}\Gr^n.
  \]
  We need to show that $\beta$ is an isomorphism. By part~(i) it is enough to show that $\alpha$ is finite, flat,  surjective, and has degree $n!$. We have $\Gr^1\times_R\Gr^1\times_R\ldots\times_R\Gr^1=\Spf B_n$, where $B_n=B\hat\otimes_R B\hat\otimes_R\ldots\hat\otimes_RB$ is the $n$-fold completed tensor product. Localizing, we may assume that $B$ is a free $R\dbr t$-module. Let $b_1,\ldots,b_l$ be a basis, so that $B_n$ is a free $R\dbr{t_1,\ldots,t_n}$-module with a basis given by elements of the form $b_{i_1}\otimes\ldots\otimes b_{i_n}$.
  We see that $\alpha$ is finite and that $B_n$ is a permutation module for the action of $S_n$. The latter means that $S_n$-invariants commute with arbitrary base changes, so the fiberwise flatness criterion (see~\cite[Tag~039B]{StacksProject}) reduces to the case when $R=K$ is a field.

  Replacing $K$ with a finite field extension, we may assume that all closed points of $B$ are $K$-rational. Since $B$ is formally smooth over $K$, it is regular (use~\cite[Tag~0H7U]{StacksProject}), so by Cohen's structure theorem (or more precisely~\cite[Tag~0C0S]{StacksProject}) $B\simeq\prod_{j=1}^rK\dbr{y_j}$ for some $r\le l$. Thus $\Spf B_n$ is the disjoint union over $\{1,\ldots,r\}^n$ of polydiscs $\overline\bbD^n:=\Spf K\dbr{y_1,\ldots,y_n}$. Let $I\in\{1,\ldots,r\}^n$ and let $\mathbf O$ be the $S_n$ orbit of $I$. Then $\bigsqcup_{\mathbf O}\overline\bbD^n$ is $S_n$-stable, and the restriction of the projection $\Spf B_n\to\Spf B_n^{S_n}$ to this union is identified with the natural projection
  \[
    \bigsqcup_{\mathbf O}\overline\bbD^n\to\prod_i\Sym^{\lambda_i}\overline\bbD,
  \]
  where $\lambda_i$ is the number of occurrences of $i$ in $I$. This projection is finite, flat, and has degree $n!$.

  (iv) It is enough to show that $\Gr^n$ is $R$-coflat for all $n$. The case $n=0$ is clear. For $n\ge1$, using part~(iii), we identify $\Gr^n$ with $\Sym^n_R\Gr^1$. Let $B_n$ be as in the proof of part~(iii). Consider the ideal of $B_n^{S_n}$ generated by $s_i:=e_i(t_1^m,\ldots,t_n^m)$ where $e_i$ are the elementary symmetric polynomials, $i=1,\ldots,n$. Let $\Gr^{n,[m]}$ be the corresponding closed subscheme of $\Sym^n_R\Gr^1\simeq\Gr^n$. It is easy to see that $\Gr^{n,[m]}\subset\Gr^{n,[m']}$ whenever $m$ divides $m'$ and $\Gr^n=\colim\Gr^{n,[m]}$, so we just need to show that $\Gr^{n,[m]}$ is finite and flat over $R$. As above, we may assume that $B$ is a free $R\dbr t$-module with a basis $b_1,\ldots,b_l$. Decomposing the basis $b_{i_1}\otimes\ldots\otimes b_{i_n}$ of $B_n$ into $S_n$-orbits, we see that $B_n^{S_n}$ is free of finite rank over $R\dbr{t_1,\ldots,t_n}^{S_n}$. Next, $R\dbr{t_1,\ldots,t_n}$ is a free module over $R\dbr{s_1,\ldots,s_n}$ so its direct summand $R\dbr{t_1,\ldots,t_n}^{S_n}$ is a finite projective module. We see that $B_n^{S_n}$ is finite and flat over ${R\dbr{s_1,\ldots,s_n}}$. Thus
  \[
    B_n^{S_n}/(s_1,\ldots,s_n)\simeq B_n^{S_n}\otimes_{R\dbr{s_1,\ldots,s_n}}R
  \]
  is finite and flat over $R$.
\end{proof}
\begin{proof}[Proof of Theorem~\ref{th:CartierCovers}]
  Since $R\dbr t$ is noetherian, $B$ is locally free so that $B[t^{-1}]$ is a Tate $R$-module (see~\cite[Sect.~2.11, Example~(ii)]{BeilinsonBlochEsnault2001epsilon}). Thus, we get the commutator pairing $\bL\times_R\bL\to\gms{R}$ (see~\cite[(3.1.2)]{BeilinsonBlochEsnault2001epsilon}). By construction, it is invariant with respect to $R$-automorphisms of $B$ and functorial with respect to base changes.

  We need to show that the pairing is perfect. This pairing is trivial on $\bL^+\times_R\bL^+$ (cf.~\cite[Prop.~4.7.1]{CampbellHayash2017CFT}). We will show that the induced pairing $\bL^+\times_R\Gr\to\gms{R}$ is perfect. This pairing induces a homomorphism
  \begin{equation}\label{eq:ContouCarrere}
    D\colon\bL^+\to\uHom_{R\grp}(\Gr,\gms{R}).
  \end{equation}
  Explicitly, let $\alpha\in\bL^+(R')=(B')^\times$, where the ring $R'$ is noetherian (which we may assume by Lemma~\ref{lm:GrRepresented}) and $B'=B\otimes_{R\dbr t}R'\dbr t$. Then the restriction of the corresponding homomorphism to $\Gr^{\ge0}$ is described as follows. We may assume that an $R'$-point of $\Gr^{\ge0}$ lifts to an element $s\in B'$ such that $B'/sB'$ is a locally free $R'$-module (see Lemma~\ref{lm:LocFree}). Then $D(\alpha)$ sends $s$ to an element of $R'$ by which $\alpha$ acts on $\det_{R'}(B'/sB')$ (cf.~\cite[Prop.~4.7.1]{CampbellHayash2017CFT}).

  Note that the restriction along $\AJ$ is a morphism
  \[
    \uHom_{R\grp}(\Gr,\gms{R})\to\uMor_R(\overline C,\gms{R})=\bL^+,
  \]
  where $\uMor_R$ stands for the sheaf of morphisms of $R$-ind-schemes. The previous description of $D(\alpha)$ shows that the restriction along $\AJ$ is left inverse to~\eqref{eq:ContouCarrere}. It follows from Lemma~\ref{lm:Generates}(ii) that the restriction is injective. We see that~\eqref{eq:ContouCarrere} is an isomorphism. Now it follows from Proposition~\ref{pr:D2suffices} and Lemma~\ref{lm:Generates}(iv) that the pairing between $\bL^+$ and $\Gr=\bL/\bL^+$ is perfect. It remains to use Lemma~\ref{lm:Ext}.
\end{proof}
\begin{remark}
  In fact, we only need this theorem when the base is $\A^1_\kk$, so we can use Proposition~\ref{pr:FsmoothCoflat} instead of Lemma~\ref{lm:Generates}(iv).
\end{remark}

The following corollary of the proof will be needed in Section~\ref{sect:CartierHitchin}.
\begin{lemma}\label{lm:L+Projective}
  In the notation of Theorem~\ref{th:CartierCovers}, the sheaf $\bL^+$ is represented by $\Spec B'$, where $B'$ is a projective $R$-module.
\end{lemma}
\begin{proof}
  By Lemma~\ref{lm:L+Lrepresented} we can write $\bL^+\simeq\Spec B'$, where $B'$ is countably generated as an $R$-algebra, so also as an $R$-module. Since $\bL/\bL^+$ is coflat by Lemma~\ref{lm:Generates}(iv), the perfect pairing between $\bL^+$ and $\bL/\bL^+$ obtained from Theorem~\ref{th:CartierCovers} together with~\cite[Thm.~3.1.5, Cor.~3.1.6]{ArinkinMundinger2025Cartier} show that $B'$ is flat Mittag-Leffler. Finally, flat countably generated Mittag-Leffler modules are projective by~\cite{RaynaudGruson1971}.
\end{proof}

We call the $R$-tori $\bT$ and $\check\bT$ \emph{dual\/} if we are given an isomorphism between the group schemes $X_*(\bT):=\uHom_{R\grp}(\gms{R},\bT)$ and $X^*(\check\bT):=\uHom_{R\grp}(\check\bT,\gms{R})$ (cf.~Section~\ref{sect:pinning}).

\begin{corollary}\label{cor:Contou}
  In the notation of the theorem, let $\bT$ and $\check\bT$ be dual $R$-tori. Then there is a perfect $R$-functorial pairing between the fppf sheaves
  \[
    R'\mapsto\bT(B\otimes_{R\dbr t}R'\dpr t)\text{ and }
    R'\mapsto\check\bT(B\otimes_{R\dbr t}R'\dpr t).
  \]
  such that the subsheaves
  \[
    R'\mapsto\bT(B\otimes_{R\dbr t}R'\dbr t)\text{ and }
    R'\mapsto\check\bT(B\otimes_{R\dbr t}R'\dbr t)
  \]
  are each other's orthogonal complements. This pairing is invariant with respect to the $R$-automorphisms of $B$ and the group automorphisms of $\bT$.
\end{corollary}
\begin{proof}
  Replacing $R$ with a flat cover, we may assume that $\bT$ is split. A splitting of $\bT$ induces a splitting of $\check\bT$. In this case, the statement follows from Theorem~\ref{th:CartierCovers} (one checks easily that the pairing is independent of the choice of a splitting).
\end{proof}

\section{Universal centralizers of groups of semisimple rank 1}\label{sect:RankOne}
In this section $G$ is a split and pinned reductive group over the field $\kk$ of characteristic zero with a maximal torus $T$, see Section~\ref{sect:pinning}. We mostly assume that $G$ has semisimple rank 1, though the results of Section~\ref{sect:DonagiGaitsgory} hold for any reductive $G$, and we consider the case of $\GL_n$ in Section~\ref{sect:ZGLn}. If $G$ has semisimple rank 1, then the Weyl group $W$ of $G$ is canonically isomorphic to $\Z/2\Z$. We work in the classical setup in Section~\ref{sect:DonagiGaitsgory} and after Lemma~\ref{lm:L0}. Our base field $\kk$ is fixed for the rest of the paper, so we will write $L^+$ and $L$ instead of $L^+_\kk$ and $L_\kk$. Similarly, $\gm$ means $\gms\kk$.

We start by reducing the questions about the universal centralizer for $G$ of semisimple rank 1 to the indecomposable cases $G=\SL_2$, $G=\GL_2$, and $G=\PGL_2$. Recall from Section~\ref{sect:Cameral} that $\Hitch^{sm}(\bbD)\subset\Hitch(\bbD)$ stands for the open locus of smooth cameral covers. In Section~\ref{sect:Hitch'} we define an open subscheme $\Hitch'\subset\Hitch^{sm}(\bbD)$ such that $\Hitch'$ and $\Hitch^{rs}(\bbD)=L^+(\fg^{rs}/\!/G)$ form an open cover of $\Hitch^{sm}(\bbD)$. In Propositions~\ref{pr:LoopsSingleRootVanishing+} and~\ref{pr:LoopsSingleRootVanishing} we describe in terms of cameral covers the arcs and loops of universal centralizers over $\Hitch'$ in the cases when $G=\SL_2$, $G=\GL_2$, or $G=\PGL_2$. These descriptions use surjectivity of certain norm morphisms in the fppf topology. In the case of loops and $G=\PGL_2$ this surjectivity is very delicate, see Section~\ref{sect:NormSurj}.

\subsection{Groups of semisimple rank 1}\label{sect:ssRank1} We first recall the classification.
\begin{lemma}\label{lm:Rank1}
  (i) Let $G$ be a split reductive group of semisimple rank 1. There is an isomorphism
  \begin{equation}\label{eq:decomposition}
    G\xrightarrow{\sim}G_0\times S,
  \end{equation}
  where $G_0=\SL_{2,\kk}$, $G_0=\PGL_{2,\kk}$, or $G_0=\GL_{2,\kk}$ and $S$ is a split torus. This isomorphism induces an isomorphism $T\xrightarrow{\sim}T_0\times S$, where $T_0$ is the diagonal maximal torus in $G_0$.

  (ii) Let $\check G$ be the Langlands dual group. Any isomorphism~\eqref{eq:decomposition} induces similar isomorphisms $\check G\xrightarrow{\sim}\check G_0\times\check S$ and $\check T\xrightarrow{\sim}\check T_0\times\check S$ such that $\check G_0$ is the Langlands dual group of $G_0$, the torus $T_0$ is dual to $\check T_0$, and the torus $S$ is dual to $\check S$.
\end{lemma}
\begin{proof}
  (i) See~\cite[Thm.~21.55]{MilneAlgebraicGroups}.

  (ii) Let $(X^*(T),\Phi,X_*(T),\Phi^\vee)$ be the root datum of $G$. The decomposition~\eqref{eq:decomposition} gives an isomorphism $T\xrightarrow{\sim}T_0\times S$, so we can identify $X^*(T_0)$ and $X_*(T_0)$ with sublattices of $X^*(T)$ and $X_*(T)$ respectively. It is easy to see that $\Phi\subset X^*(T_0)$, $\Phi^\vee\subset X_*(T_0)$ and $(X^*(T_0),\Phi,X_*(T_0),\Phi^\vee)$ is a root datum of
  $G_0$. Passing to duals, we get isomorphisms $\check T\xrightarrow{\sim}\check T_0\times\check S$. Let $\check G_0$ be the unique reductive $\kk$-subgroup of $\check G$ with the root datum $(X_*(T_0),\Phi^\vee,X^*(T_0),\Phi)$. Then $\check G_0$ is Langlands dual to $G_0$ and we have $\check G=\check G_0\times\check S$.
\end{proof}
\begin{remark}
  In the cases $G\approx\SL_{2,\kk}\times S$ and $G\approx\PGL_{2,\kk}\times S$ the decompositions of part~(i) are canonical as $G_0$ is the derived group of $G$, $S$ is the neutral connected component of the kernel of the root, and $T_0$ is the image of the coroot. When $G\approx\GL_2\times S$, the decomposition is not canonical.
\end{remark}
Choose an isomorphism~\eqref{eq:decomposition}. We obtain a projection $T\to T_0$, which gives a projection $q\colon\ft/\!/W\to\Lie(T_0)/\!/W$. We obtain an isomorphism $\bZ_G=q^*(\bZ_{G_0}\times_\kk S)$. The following lemma is now clear.

\begin{lemma}\label{lm:Rank1Z}
  Notation being as above, a choice of an isomorphism~\eqref{eq:decomposition} gives isomorphisms
  \[
    L^+\bZ_G=(L^+q)^*(L^+\bZ_{G_0}\times_\kk L^+S)\text{ and }L^\flat\bZ_G=(L^+q)^*(L^\flat\bZ_{G_0}\times_\kk LS).
  \]
\end{lemma}
Note that $L^+\bZ_G$ is a classical scheme by Lemma~\ref{lm:LoopsRepresented}(ii). We will see that $L^\flat\bZ_G$ is a classical ind-scheme in Lemma~\ref{lm:L0}(ii).

\subsection{The ``small'' Hitchin base}\label{sect:Hitch'} In this subsection, $G$ is an arbitrary reductive group of semisimple rank 1. Let $\alpha\colon T\to\gm$ be the unique positive root of $G$. We can view $d\alpha$ as a linear function on $\ft=\Lie(T)$ so that $(d\alpha)^2$ is a function on $\ft/\!/W$ whose scheme of zeros is the image of the root hyperplane. Let $\Hitch'=\Hitch'_G\subset\Hitch(\bbD)$ be the affine open subscheme of $\mathbf b\colon\bbD_K\to\ft/\!/W$ such that the function $(d\alpha)^2\circ\mathbf b$ has non-zero derivative at $0\in\bbD_K$ (here $K$ is a field extension of $\kk$). Note that if $\mathbf b(0)$ is in the root hyperplane, then this is exactly the transversality condition from Proposition~\ref{pr:Hitchsm}. Thus, we have an affine open cover
\[
  \Hitch^{sm}(\bbD)=\Hitch'\cup\Hitch^{rs}(\bbD),
\]
where $\Hitch^{rs}(\bbD)$ consists of arcs that do not intersect the image of the root hyperplane in $\ft/\!/W$.

It will be convenient for us to replace the Hitchin base $\Hitch'$ with the ``small'' Hitchin base $\A^1$. Consider the morphism $\rho\colon\Hitch'\to\A^1$ sending $\mathbf b\colon\bbD\to\ft/\!/W$ to $((d\alpha)^2\circ\mathbf b)(0)$. Write $\A^1=\Spec\kk[a]$, so that $\overline\bbD_{\A^1}=\Spf\kk[a]\dbr t$, and consider the double cover of $\overline\bbD_{\A^1}$ given by
\begin{equation}\label{eq:overlineC}
  \overline C:=\Spf\kk[a,y]\dbr t/(y^2-t-a).
\end{equation}
Recall also from Section~\ref{sect:Cameral} the universal cameral cover $\overline C_{univ}\to\Hitch(\bbD)$. The following lemma lets us work with group schemes over $\A^1$ rather than over $\Hitch'$.

\begin{lemma}\label{lm:SmallHitchinBase}
  The $\Hitch'$-ind-schemes $\rho^*\overline C=\overline C\times_{\A^1}\Hitch'$ and $\overline C_{univ}|_{\Hitch'}$ are isomorphic.
\end{lemma}
\begin{proof}
  Choose linear coordinates $b_1,\ldots,b_r$ on $\ft$ such that $b_1=d\alpha$ and $b_2$, \ldots, $b_r$ are $W$-invariant. We obtain the coordinates $a_1,\ldots,a_r$ on $\ft/\!/W$ with $a_1=(d\alpha)^2$. Let $a_{i,j}$ with $i=1,\ldots,r$ and $j\ge0$ be the corresponding arc coordinates. Then $\Hitch'=\Spec\kk[a_{i,j},a_{1,1}^{-1}]$ and $\rho$ is given by $a_{1,0}$. Consider the automorphism $\iota$ of $\bbD_{\Hitch'}$ over $\Hitch'$ given by $t\mapsto\sum_{i\ge1}a_{1,i}t^i$. Then
  \[
    \iota^*\rho^*\overline C:=\Spf\kk[a_{i,j},a_{1,1}^{-1},y]\dbr t\Bigl/\Bigl(y^2-\sum_{i\ge0}a_{1,i}t^i\Bigr)=\overline C_{univ}. \qedhere
  \]
\end{proof}

Consider the morphism $\sigma\colon\A^1\to\Hitch'$ given in the coordinates $a_i$ on $\ft/\!/W$ constructed in the proof of Lemma~\ref{lm:SmallHitchinBase} by $\sigma(a)=(a+t,0,\ldots,0)$. We have

\begin{equation}\label{eq:retraction}
  \rho\circ\sigma=\Id_{\A^1}.
\end{equation}

Choose an isomorphism~\eqref{eq:decomposition}. By Lemma~\ref{lm:Rank1}(ii) we obtain isomorphisms $\Hitch_{G_0}(\bbD)=\Hitch_{\check G_0}(\bbD)$ compatible with the projections
\[
  q\colon\ft/\!/W\to\Lie(G_0)/\!/W\text{ and }\check q\colon\check\ft/\!/W\to\Lie(\check G_0)/\!/W.
\]
Set $\Hitch'_0:=\Hitch'_{G_0}=\Hitch'_{\check G_0}$. The following lemma is clear.
\begin{lemma}\label{lm:Rank1sm}
  We have $\Hitch'=(L^+q)^{-1}\Hitch'_0$.
\end{lemma}

\subsection{Arcs and loops of universal centralizers as invariants and coinvariants}\label{sect:JetsLoopsCentr}
Recall that $\Gamma(-)$ stands for the ring of functions on ind-affine ind-schemes. Recall also the morphism $\rho\colon\Hitch'\to\A^1$ from Section~\ref{sect:Hitch'} and ``the small universal cameral cover'' $\overline C$ from~\eqref{eq:overlineC}.

\begin{proposition}\label{pr:LoopsSingleRootVanishing+}
  Let $\bL^+$ be the fppf sheaf of commutative groups on $\A^1$ sending a point $\mathbf b\colon\Spec R\to\A^1$ to
  \[
    T(\Gamma(\overline C\times_{\A^1}\Spec R)).
  \]
 Let $W\simeq\Z/2\Z$ act on $\bL^+$ diagonally through its actions on $T$ and on $\overline C$. Let $\bL^+_{inv}$ and $\bL^+_{coinv}$ be the sheaves of invariants and coinvariants respectively. We have
  \[
    L^+\bZ_G|_{\Hitch'}\simeq
    \begin{cases}
      \rho^*\bL^+_{inv}\text{ if }G=\GL_2\text{ or }G=\SL_2\\
      \rho^*\bL^+_{coinv}\text{ if }G=\GL_2\text{ or }G=\PGL_2.
    \end{cases}
  \]
\end{proposition}

\begin{remarks}\label{rem:sheaves}
  (i) It is implicit here that $\bL^+$ is a sheaf. In fact, it is represented by a classical scheme, see Lemma~\ref{lm:L0}(ii).

  (ii) If $G=\GL_2$, then we have two different descriptions of $L^+\bZ_G|_{\Hitch'}$.
\end{remarks}

\begin{proposition}\label{pr:LoopsSingleRootVanishing}
  Let $\bL$ be the fppf sheaf of commutative groups sending a point $\mathbf b\colon\Spec R\to\A^1$ to
  \[
    T(\Gamma(\overline C\times_{\A^1}\Spec R)[t^{-1}]),
  \]
  where $t$ is the coordinate on $\overline\bbD=\Spf\kk\dbr t$. Let $W\simeq\Z/2\Z$ act on $\bL$ diagonally through its actions on $T$ and on $\overline C$. Let $\bL_{inv}$ and $\bL_{coinv}$ be the sheaves of invariants and coinvariants respectively. We have canonical isomorphisms
  \[
  L^\flat\bZ_G|_{\Hitch'}=
  \begin{cases}
    \rho^*\bL_{inv}\text{ if }G=\GL_2\text{ or }G=\SL_2\\
    \rho^*\bL_{coinv}\text{ if }G=\GL_2\text{ or }G=\PGL_2.
  \end{cases}
\]
\end{proposition}

\begin{remarks}\label{rem:inj}
  (i) It is implicit here that $\bL$ is a sheaf. In fact, it is represented by a classical ind-scheme,  see Lemma~\ref{lm:L0}(ii).

  (ii) The two propositions imply that the natural morphism $\bL^+_{coinv}\to\bL_{coinv}$ is injective, that is, $\aNm(\bL)\cap\bL^+=\aNm(\bL^+)$. Indeed, the morphism $L^+\bZ_G|_{\Hitch'}\to L^\flat\bZ_G|_{\Hitch'}$ is injective. Pulling it back via $\sigma$ from~\eqref{eq:retraction}, we get the statement.
\end{remarks}

We will first reduce the propositions to the key lemmas; this will occupy the rest of the section. These key lemmas will be proved in Section~\ref{sect:ProofKeyLemmas}. We start by recalling the description of universal centralizers in terms of cameral covers.

\subsection{Donagi--Gaitsgory description of universal regular centralizers}\label{sect:DonagiGaitsgory}
Our next goal is to recall the description of $\bZ_G$ given in~\cite{DonagiGaitsgory}. We will only need this description in the cases when $G$ is $\SL_{2,\kk}$, $\PGL_{2,\kk}$, or $\GL_{2,\kk}$. However, the results of this subsection are valid for all split and pinned reductive groups $G$ over fields of characteristic zero. We work in the classical setting in this subsection. Consider the $W$-cover $\pi\colon\ft\to\ft/\!/W$. Recall that the Kostant section identifies $\fg/\!/G$ with $\ft/\!/W$. Consider the $\ft/\!/W$-group scheme $\widetilde\bR_G:=\pi_*(T\times\ft)$ and its subgroup scheme $\overline\bR_G:=(\pi_*(T\times\ft))^W$. More explicitly, for a test $\ft/\!/W$-scheme $S$, $\overline\bR_G(S)$ is the set of $W$-equivariant morphisms of $\kk$-schemes $S\times_{\ft/\!/W}\ft\to T$.

For a root $\alpha\colon T\to\gm$, denote by $D_\alpha\subset\ft$ its root hyperplane. We define a subgroup scheme $\bR_G\subset\overline\bR_G$ as follows. Let $S\to\ft/\!/W$ be a morphism. Then $\bR_G(S)$ consists of those $W$-equivariant morphisms $S\times_{\ft/\!/W}\ft\to T$ for which the composition
\[
  S\times_{\ft/\!/W}D_\alpha\to S\times_{\ft/\!/W}\ft\to T\xrightarrow{\alpha}\gm
\]
avoids $-1$ for all roots $\alpha$. There is a unique action of $\gm$ on $\ft/\!/W$ such that the morphism $\pi$ is $\gm$-equivariant, where $\gm$ acts on $\ft$ by scaling (cf.~Section~\ref{sect:Cameral}). We obtain an action of $\gm$ on the group schemes $\overline\bR_G$ and $\bR_G$ such that the projections to $\ft/\!/W$ are $\gm$-equivariant.

\begin{proposition}\label{pr:DonagiGaitsgory}
  There is a canonical isomorphism $\bZ_G\to\bR_G$ equivariant with respect to the $\gm$-actions.
\end{proposition}
\begin{proof}
  Let $\cZ\subset\Gr_{\rk G}(\fg)$ be the scheme of regular centralizers of $\fg$ denoted by $\overline{G/N}$ in~\cite[Sect.~1.2]{DonagiGaitsgory}. Let $\widetilde\cZ$ be the scheme of pairs $(\fz,\fb)$, where $\fz\in\cZ$ is a regular centralizer and $\fb\supset\fz$ is a Borel subalgebra (denoted by $\overline{G/T}$ in~\cite[Sect.~1.2]{DonagiGaitsgory}). Using~\cite[Prop.~10.3]{DonagiGaitsgory}, we get a $W$-equivariant cartesian diagram
  \[
  \begin{CD}
    \ft @>>>\widetilde\cZ\\
    @VVV @VVV\\
    \ft/\!/W @>>>\cZ,
  \end{CD}
  \]
  where the bottom is the composition of the Kostant section $\ft/\!/W\to\fg^{reg}$ with the canonical morphism     $\fg^{reg}\to\cZ$ (cf.~\cite[Sect.~10.2]{DonagiGaitsgory}). Now our proposition is the base change of~\cite[Thm.~11.6]{DonagiGaitsgory}. The $\gm$-equivariance follows from the construction.
\end{proof}

Since $\bR_G\simeq\bZ_G$ is smooth over $\ft/\!/W$, it has an open subgroup scheme of neutral connected components (see~\cite[exp.~VI$_B$, sect.~3.4 and thm.~3.10]{SGA3-1}) that we denote by $\bR^0_G$: the fibers of $\bR^0_G$ are the neutral connected components of the fibers of $\bR_G$. Since $\bR_G$ is open in $\overline\bR_G$, the fibers of $\bR^0_G$ are also the neutral connected components of the fibers of $\overline\bR_G$. We have the following classical group schemes over $\ft/\!/W$.
\[
  \bR^0_G\subset\bR_G\subset\overline\bR_G.
\]
Consider also the group scheme $\widetilde\bR_G:=\pi_*(T\times\ft)$. For a test $\ft/\!/W$-scheme $S$, $\widetilde\bR_G(S)$ is the set of morphisms of $\kk$-schemes $\phi\colon S\times_{\ft/\!/W}\ft\to T$. We have $\bR_G^0\subset\overline\bR_G\subset\widetilde\bR_G$. Assume that $G$ has semisimple rank 1. We have a norm morphism $\widetilde\bR_G\to\overline\bR_G$ sending $\phi$ as above to $\phi\phi_-$, where $\phi_-$ is the result of acting diagonally on $\phi$ by $-1\in\Z/2\Z=W$.
\begin{lemma}\label{lm:FinNOrm}
  Assume that $G$ has semisimple rank 1. Then the image of the norm morphism $\widetilde\bR_G\to\overline\bR_G$ is equal to $\bR_G^0$ and the resulting morphism $\widetilde\bR_G\to\bR_G^0$ is smooth.
\end{lemma}
\begin{proof}
  The image of the norm morphism is contained in $\bR_G^0$ because the fibers of $\widetilde\bR_G$ are connected. We already noticed in Section~\ref{sect:DonagiGaitsgory} that $\bR_G^0$ is smooth over the base. The group scheme $\widetilde\bR_G$ is also smooth as the Weil restriction of a smooth scheme along a finite morphism (use the infinitesimal criterion of smoothness). By combining miracle flatness~\cite[Tag~00R4]{StacksProject} with~\cite[Tag~01V8]{StacksProject}, we see that to show that the norm morphism is smooth, it is enough to check that the fibers are smooth and are of the same dimension. Now, if $G=\SL_2$ or $\PGL_2$, then the kernel of the norm morphism is the diagonal torus $\gm\subset\pi_*(\gm\times\ft)$. If $G=\GL_2$, then the kernel is isomorphic to $\pi_*\gm$. The smoothness of the norm morphism follows.  Finally, a flat group homomorphism to a group scheme with connected fibers must be surjective.
\end{proof}

\subsection{Reduction of Propositions~\ref{pr:LoopsSingleRootVanishing+} and~\ref{pr:LoopsSingleRootVanishing} to key lemmas}\label{sect:KeyLemmas}
Let $\mathbf b\colon\Spec R\to\Hitch'$ be a morphism and set $\overline C_{\mathbf b}:=\overline C\times_{\A^1}\Spec R$. We define a subsheaf $\bL^{+,0}_{inv}\subset\bL$ as follows: $\bL^{+,0}_{inv}(R)$ consists of the $W$-equivariant morphisms $\overline C_{\mathbf b}\to T$ such that the composition $\Delta\to\overline C_{\mathbf b}\to T\xrightarrow{\alpha}\gm$ avoids $-1$, where $\Delta$ is the ramification divisor of $\overline C_{\mathbf b}\to\overline\bbD_R$.

Similarly, we define a subsheaf $\bL^0_{inv}\subset\bL$ as follows. Let $\mathring C_{\mathbf b}:=\Spec(\Gamma(\overline C\times_{\A^1}\Spec R)[t^{-1}])$ be the ``punctured cameral cover''. Then $\bL^0_{inv}(R)$ consists of the $W$-equivariant morphisms $\mathring C_{\mathbf b}\to T$ such that the composition $\mathring\Delta\to\mathring C_{\mathbf b}\to T\xrightarrow{\alpha}\gm$ avoids $-1$, where $\mathring\Delta$ is the ramification divisor of $\mathring C_{\mathbf b}\to\bbDo_R$.

\begin{lemma}\label{lm:L0}
(i) We have canonical isomorphisms
\[
\begin{split}
    L^+\bZ_G|_{\Hitch'}\simeq\rho^*\bL^{+,0}_{inv},\quad
    L^\flat\bZ_G|_{\Hitch'}\simeq\rho^*\bL^0_{inv},\\
    \bL^{+,0}_{inv}\simeq\sigma^*L^+\bZ_G|_{\Hitch'},\quad
    \bL^0_{inv}\simeq\sigma^*L^\flat\bZ_G|_{\Hitch'}.
\end{split}
\]
(ii) All the presheaves in part~(i) are represented by classical group (ind)-schemes.
\end{lemma}
\begin{proof}
Part~(i) follows from Proposition~\ref{pr:DonagiGaitsgory}, Lemma~\ref{lm:SmallHitchinBase}, and~\eqref{eq:retraction}. Next, $L^+\bZ_G|_{\Hitch'}$ is a classical scheme flat over $\Hitch'$ by Lemma~\ref{lm:LoopsRepresented} so its base change $\bL^{+,0}_{inv}$ is also a classical scheme. Since $\A^1_\kk$ is noetherian, by Proposition~\ref{pr:L_classical}(ii) $\bL^0_{inv}$ is a classical ind-scheme. Since $\rho$ is flat, $L^\flat\bZ_G|_{\Hitch'}$ is also classical.
\end{proof}

Thus, we can work classically for the rest of the section.

\begin{proof}[Reducing Propositions~\ref{pr:LoopsSingleRootVanishing+} to key lemmas]
  Assume first that $G=\GL_2$ or $G=\SL_2$. In this case by~\cite[Lemma~3.4]{DonagiPantev} (or~\cite[Sect.~4.2, Remark]{DonagiGaitsgory}), we have $\bL^{+,0}_{inv}=\bL^+_{inv}$ and we are done by Lemma~\ref{lm:L0}. In the case $G=\GL_2$ or $G=\PGL_2$ we consider the morphism $\Nm^+\colon\bL^+\to\bL^+_{inv}$ sending $\phi\colon C_{\mathbf b}\to T$ to $\phi\phi_-$, where $\phi_-$ is the result of the action of $-1\in\Z/2\Z=W$ on $\phi\in T(\Gamma(\overline C_{\mathbf b}))$. Clearly, the kernel of $\Nm^+$ is the subsheaf of anti-invariants $\bL^+_{a-inv}$. Now our proposition follows from the next lemma, whose proof will be given in the following subsections.
  \begin{lemma}\label{lm:NmSurj+} Assume that $G=\GL_2$ or $G=\PGL_2$. Then

    (i) the image of $\Nm^+\colon\bL^+\to\bL^+_{inv}$ coincides with $\bL^{+,0}_{inv}$;

    (ii) the subsheaf of anti-invariants $\bL^+_{a-inv}$ coincides with the image of the anti-norm
    \[
      \aNm^+ \colon\phi\mapsto\phi\phi_-^{-1}. \qedhere
    \]
\end{lemma}
\end{proof}

\begin{proof}[Reducing Proposition~\ref{pr:LoopsSingleRootVanishing} to key lemmas]
  This is completely similar to Proposition~\ref{pr:LoopsSingleRootVanishing+} except that we consider the norm morphism $\Nm\colon\bL\to\bL_{inv}$ and reduce to the following lemma.
  \begin{lemma}\label{lm:NmSurj} Assume that $G=\GL_2$ or $G=\PGL_2$. Then

  (i) the image of $\Nm\colon\bL\to\bL_{inv}$ coincides with $\bL^0_{inv}$;

  (ii) the subsheaf of anti-invariants $\bL_{a-inv}\subset\bL$ coincides with the image of the anti-norm
  \[
    \aNm\colon\phi\mapsto\phi\phi_-^{-1}. \qedhere
  \]
  \end{lemma}
\end{proof}

\subsection{Case of \texorpdfstring{$\GL_n$}{GLn}}\label{sect:ZGLn}
Assume now that $G=\GL_n$. Recall from Section~\ref{sect:SpectralCovers} the notion of spectral cover. Set $\Hitch(\bbD)=\Hitch_{\GL_n}(\bbD)$.

\begin{proposition}\label{pr:LZGLn}
Let $\mathbf b\colon\Spec R\to\Hitch(\bbD)$ be a morphism. Then

(i)
\[
    L^+\bZ_{\GL_n}(R)=\Gamma(\overline\Sigma_{\mathbf b})^\times.
\]

(ii)
\[
    L^\flat\bZ_{\GL_n}(R)=(\Gamma(\overline\Sigma_{\mathbf b})[t^{-1}])^\times,
\]
where $t$ is the coordinate on $\bbD$.
\end{proposition}
\begin{proof}
  Consider the group presheaf over $\ft/\!/S_n$ defined as follows. To a test morphism $\Spec R\to\ft/\!/S_n$ we assign the group $\Gamma(\Spec R\times_{\ft/\!/S_n}\ft/\!/S_{n-1})^\times$. Similarly to Proposition~\ref{pr:DonagiGaitsgory} we check that this group presheaf is isomorphic to $\bZ_{\GL_n}$.
\end{proof}

Let the notation be as in Proposition~\ref{pr:HitchSmSp}. Choose coordinates $a_1$, \ldots, $a_n$ on $\ft/\!/S_n$ corresponding to the elementary symmetric polynomials. We use these coordinates to identify $T(\ft/\!/W)$ with $\A^n\times\A^n$. We have a section $\tilde\sigma$ of the truncation morphism $\pi_{(2)}\colon\Hitch(\bbD)\to T(\ft/\!/W)$ sending $(p,v)$ to $p+tv$. Let
$\rho'\colon\Hitch^{smsp}(\bbD)\to T''$ be the restriction of $\pi_{(2)}$ and $\sigma'\colon T''\to\Hitch^{smsp}(\bbD)$ be the restriction of $\tilde\sigma$, see Proposition~\ref{pr:HitchSmSp}(i). Let $\overline\Sigma^{sm}_{univ}$ be the restriction of $\overline\Sigma_{univ}$ to $\Hitch^{smsp}(\bbD)$.
\begin{proposition}\label{pr:retract}
  The formal $\Hitch^{smsp}(\bbD)$-schemes
  \[
    \overline\Sigma^{sm}_{univ}\text{ and }(\rho')^*(\sigma')^*\overline\Sigma^{sm}_{univ}
  \]
  are isomorphic over any affine open subset of $\Hitch^{smsp}(\bbD)$.
\end{proposition}
\begin{proof}
  Let $\Spec R$ be an affine open subset of $\Hitch^{smsp}(\bbD)$. Let $f\in R[\lambda]\dbr t$ be the equation of the universal spectral cover. Expand $f$ in powers of $t$ as
  \[
    f=f_0+tf_1+\ldots,
  \]
  where $f_0,f_1\in R[\lambda]$. It suffices to construct a continuous automorphism of $R[\lambda]\dbr t$ that takes the ideal of $f_0+tf_1$ to the ideal of $f$. Formal smoothness of $\overline\Sigma^{sm}_{univ}$ along $t=0$ shows that $f_0$, $f'_0$, and $f_1$ have no common zeros in $\A^1_R$ (here $f'_0=\partial f_0/\partial\lambda$). Thus we can find $u,v,w\in R[\lambda]$ such that $uf_0+vf'_0+wf_1=1$. Suppose that we have already constructed an automorphism that takes $f_0+tf_1$ to $g$ and a unit $e$ such that
  \[
    f\equiv eg\pmod{t^m},\quad e\equiv 1\pmod{t^2},\text{ and }g\equiv f_0+tf_1\pmod{t^2}.
  \]
  We start with $m=2$, $e=1$, and $g=f_0+tf_1$. Let $h\in R[\lambda]$ be such that $f\equiv eg+t^mh\pmod{t^{m+1}}$. Let $g'$ and $e'$ be obtained from $g$ and $e$ by substituting $\lambda\mapsto\lambda+t^mhv$, $t\mapsto t+t^mhw$. Then
  \[
    f\equiv(1+t^mhu)e'g'\pmod{t^{m+1}}.
  \]
  The substitutions, their inverses, and the unit factors converge $t$-adically, so we obtain the required isomorphism.
\end{proof}

\section{Proofs of Key Lemmas}\label{sect:ProofKeyLemmas}
The goal of this (somewhat technical) section is to prove Lemmas~\ref{lm:NmSurj+} and~\ref{lm:NmSurj}. Most of the work is needed for the proof of Lemma~\ref{lm:NmSurj}(i) in the case of $\PGL_2$. We will work in the classical setting.

\subsection{Proof of Lemma~\ref{lm:NmSurj+}(i)}\label{sect:NmSurj+}
  By combining Lemma~\ref{lm:FinNOrm} and Proposition~\ref{pr:HomoSurj}, we see that the image of the norm morphism $L^+\widetilde\bR_G\to L^+\bR_G$ is $L^+\bR^0_G$. By Lemma~\ref{lm:L0} it remains to base change along $\sigma\colon\A^1\to\Hitch'$. \qed

\subsection{The easy direction of Lemma~\ref{lm:NmSurj}(i) in the case of~\texorpdfstring{$\PGL_2$}{PGL2}}\label{sect:NormSurj}
Note that in this case $T=\gm$ and the action of $W$ is the inversion. We start with the easy direction.
\begin{lemma}\label{lm:FactorsThrough}
  The norm morphism factors through $\bL^0_{inv}$.
\end{lemma}
\begin{proof}
  Notation being as in the proof of Proposition~\ref{pr:LoopsSingleRootVanishing}, let $\phi\colon\mathring C_{\mathbf b}\to T$ be a morphism. Since $W=\Z/2\Z$ acts trivially on $\mathring\Delta$, we have
  \[
    (\phi\phi_-)|_{\mathring\Delta}=\phi|_{\mathring\Delta}\phi^{-1}|_{\mathring\Delta}=1. \qedhere
  \]
\end{proof}

\subsection{The \texorpdfstring{$\PGL_2$}{PGL(2)} case of Lemma~\ref{lm:NmSurj}(i): Affine Grassmannians} Consider the following fppf sheaves of commutative groups on $\A^1$: $\Gr:=\bL/\bL^+$ and $\Gr_{inv}^0:=\bL^0_{inv}/\bL^{+,0}_{inv}$.

\begin{lemma}\label{lm:GrFibers}
  We have the following description of the fibers of $\Gr$:

  (i) let $p\in K^\times=\A^\times(K)$, where $K$ is an algebraically closed field, be a geometric point. Then $\Gr_p\simeq\Gr_{\gms{K}}\times\Gr_{\gms{K}}$. For a $K$-algebra $R$, the norm morphism sends $(\beta_-,\beta_+)\in\Gr_p(R)$ to $(\beta_-\beta^{-1}_+,\beta_+\beta^{-1}_-)$, and $(\Gr_{inv}^0)_p$ is the anti-diagonal copy of $\Gr_\gm$ in $\Gr_p=\Gr_\gm\times\Gr_\gm$;

  (ii) the 0-fiber of $\Gr$ is isomorphic to $\Gr_{\gm}$. For a $\kk$-algebra $R$, the norm morphism sends $\beta(y)\in R\dpr y^\times/R\dbr y^\times\subset\Gr_0(R)$ to $\beta(y)\beta(-y)^{-1}$.
\end{lemma}
\begin{proof}
  (i) We can choose a square root of $t+p$ in $K\dbr t$. We see that
  \[
    \overline C_p=\overline C\times_{\A^1}\Spec K=\Spf(K[y]\dbr t/(y^2-t-p))
    \simeq(\Spf K\dbr t)\sqcup(\Spf K\dbr t).
  \]
  The first two statements follow. We see that the image of the norm consists of the anti-diagonal copy of $\Gr_\gm$ inside $\Gr_p=\Gr_\gm\times\Gr_\gm$. By Lemma~\ref{lm:FactorsThrough}, the image of the norm is contained in $(\Gr_{inv}^0)_p$. On the other hand, this anti-diagonal copy is exactly the sub-ind-scheme of $W$-invariants, so it contains $(\Gr_{inv}^0)_p$.

  (ii) We have
  \[
    \overline C_0=\Spf\kk[y]\dbr t/(y^2-t)=\Spf\kk\dbr y.
  \]
  The claim follows.
\end{proof}

\begin{lemma}\label{lm:FormallySmooth}
  The sheaves $\Gr$ and $\Gr_{inv}^0$ are represented by formally smooth ind-schemes. Also, $\Gr$ is  ind-finite over $\A^1$ and $\Gr_{inv}^0$ is of ind-finite type. The norm morphism $\Gr\to\Gr_{inv}^0$ is formally smooth.
\end{lemma}
We will see in Proposition~\ref{pr:NormSurjGr} that $\Gr_{inv}^0$ is ind-finite as well.
\begin{proof}
  We note that $\Gr$ coincides with $\Gr$ from Section~\ref{sect:ContouCarrere} in the case
  \begin{equation}\label{eq:B}
    B=\Gamma(\overline C)=\kk[a,y]\dbr t/(y^2-t-a).
  \end{equation}
  Since $B$ is formally smooth over $\A^1=\Spec\kk[a]$ and flat over $\bbD_{\A^1}$, Lemma~\ref{lm:Generates}(ii) shows that $\Gr$ is formally smooth and ind-finite over $\A^1$.

  Next, $\Gr_{inv}^0$ is isomorphic to $\sigma^*(L^\flat\bZ_{\PGL_2}/L^+\bZ_{\PGL_2})$, where $\sigma$ is from~\eqref{eq:retraction}. Thus, by Proposition~\ref{pr:L_classical}(i), $\Gr_{inv}^0$ is also a formally smooth ind-scheme.

  Now by~\cite[Lemma~6.3]{Drinfeld2006InfiniteBundles}, to show the formal smoothness of the norm morphism it is enough to check that it is a submersion, which can be checked fiberwise over $\A^1$. Thus, we just need to check that the induced homomorphism of Lie algebras of the ind-group-schemes is surjective. Consider a geometric point $p\in\A^\times(K)$. By Lemma~\ref{lm:GrFibers}(i), $\Lie(\Gr_p)\simeq(K\dpr t/K\dbr t)^2$, $\Lie(\Gr_{inv}^0)_p$ is the subspace of elements of the form $(\gamma(t),-\gamma(t))$, and the differential of the norm morphism sends $(\gamma_-(t),\gamma_+(t))$ to $(\gamma_-(t)-\gamma_+(t),\gamma_+(t)-\gamma_-(t))$; this is clearly surjective.

  Consider the 0-fiber. By Lemma~\ref{lm:GrFibers}(ii), $\Lie(\Gr_0)$ is isomorphic to $\kk\dpr y/\kk\dbr y$ and the norm morphism sends $\gamma(y)$ to $\gamma(y)-\gamma(-y)$. This is surjective onto $\Lie((\Gr_0)^{inv})$, so also onto $\Lie(\Gr_{inv}^0)_0$ (and we see that $\Lie((\Gr_0)^{inv})=\Lie(\Gr_{inv}^0)_0$).
\end{proof}

\begin{remark}\label{rem:GrPGL}
  Note that $\Gr_{inv}^0\ne\bL_{inv}/\bL^+_{inv}$ (even pointwise). Indeed, consider the 0-fiber as in  Lemma~\ref{lm:GrFibers}(ii). Then $(\bL_{inv})_0(\kk)$ consists of loops $f(y)\in\kk\dpr y$ such that $f(y)f(-y)=1$. Such loops are arcs of the form $\pm1+\sum_{i>0}a_iy^i$. Thus, $(\bL_{inv}/\bL^+_{inv})_0(\kk)=1$. Next, $(\bL_{inv}^{+,0})_0(\kk)$ consists of arcs of the form $1+\sum_{i>0}a_iy^i$. However, $(\bL_{inv}^0)_0(\kk)=(\bL_{inv})_0(\kk)$ because $\Nm(y)=-1$. Thus $(\Gr_{inv}^0)_0(\kk)=\{-1,1\}$.
\end{remark}

\begin{lemma}\label{lm:SquareIn+}
  Let $\gamma\in\bL_{inv}(R)$ be such that $\Nm(\gamma)\in\bL^+(R)$. Then $\gamma\in\bL^+(R)$.
\end{lemma}
\begin{proof}
  This is equivalent to the claim that the restriction of the norm morphism $\Gr\to\Gr_{inv}^0$ to $\bL_{inv}/\bL^+_{inv}$ has trivial kernel; denote this kernel by $\bK$. Note that $\bL_{inv}/\bL^+_{inv}\approx\sigma^*(L^\flat\bZ_{\SL_2}/L^+\bZ_{\SL_2})$, so $\bL_{inv}/\bL^+_{inv}$ and thus also $\bK$, are of ind-finite type over $\A^1$ by Lemma~\ref{lm:L'BZ}. The projection $\bK\to\A^1$ is an isomorphism at the geometric points. Indeed, over $0\in\A^1$ it follows from Remark~\ref{rem:GrPGL}. Over a geometric point $\Spec K\to\A^\times$ the reduced fiber of $\bL_{inv}/\bL^+_{inv}$ is isomorphic to $\Z$ by Lemma~\ref{lm:GrFibers} and the norm morphism is multiplication by 2. Next, the relative tangent spaces are also trivial. Indeed, it is equivalent to the statement that the norm morphism $\bL_{inv}/\bL^+_{inv}\to\Gr_{inv}^0$ induces injective maps on Lie algebras of the geometric fibers. By the computations in Lemma~\ref{lm:FormallySmooth} these maps are multiplications by 2 and we are done.

  We conclude as follows. Write $\bK=\colim\bK_n$, where the transition morphisms are closed embeddings. Then $\bK_n$ are universally injective and unramified over $\A^1$. By~\cite[Tag~05VH]{StacksProject}, $\bK_n\to\A^1$ is a monomorphism. We may assume that the schemes $\bK_n$ contain the unit section. Then the monomorphisms $\bK_n\to\A^1$ are isomorphisms. Thus, the kernel $\bK$ coincides with the unit section and we are done.
\end{proof}

\subsection{The \texorpdfstring{$\PGL_2$}{PGL(2)} case of Lemma~\ref{lm:NmSurj}(i): Base change}\label{sect:BaseChange} We have been working over the base $\A^1_a=\Spec\kk[a]$. We perform a finite flat base change $\A^1_c\to\A^1_a$, where $a=c^2$ so that the universal cameral cover becomes $\Spf\kk[c,y]\dbr t/(y^2-t-c^2)$. We denote the base-changes of $\bL$, $\bL^+$ etc.\ by $\bM$, $\bM^+$ etc. We slightly abuse the notation by still denoting their Grassmannians by $\Gr$, $\Gr_{inv}^0$, etc.

The $\A^1_c$-group ind-scheme $\bM$ and the $\A^1_c$-group scheme $\bM^+$ are described as follows. Fix a $\kk$-algebra $R$ and a morphism $\mathbf b\colon\Spec R\to\A^1=\Spec\kk[c]$ given by $c\mapsto r\in R$. Then
\[
  \bM(R)=\Bigl(R[y]\dpr t/(y^2-t-r^2)\Bigr)^\times\text{ and }
  \bM^+(R)=\Bigl(R[y]\dbr t/(y^2-t-r^2)\Bigr)^\times.
\]
We have a $\Z/2\Z$-action on both $\bM^+$ and $\bM$ sending $\beta(y)$ to $\beta(-y)^{-1}$ and the subgroup (ind)-schemes
\[
  \bM_{inv}^0\subset\bM_{inv}\subset\bM\qquad
  \bM_{inv}^{+,0}\subset\bM_{inv}^+\subset\bM^+.
\]
The norm morphism $\bM\to\bM_{inv}$ sends $\beta(y)\in\bM(R)$ to $\beta(y)\beta(-y)^{-1}$. We start with some simple lemmas.
\begin{lemma}\label{lm:unique}
  (i)  Consider the $t$-adic filtration on $R[y]\dbr t/(y^2-t-r^2)$. We have
  \begin{equation}\label{eq:gr}
    \gr_t R[y]\dbr t/(y^2-t-r^2)=(R[y]/(y^2-r^2))[t].
  \end{equation}
  (ii) $t$ is a non-zero divisor in $R[y]\dbr t/(y^2-t-r^2)$ so that
  \[
    R[y]\dbr t/(y^2-t-r^2)\subset(R[y]\dbr t/(y^2-t-r^2))[t^{-1}]=R[y]\dpr t/(y^2-t-r^2).
  \]

  (iii) A non-zero element of $R[y]\dpr t/(y^2-t-r^2)$ can be uniquely written as
  \begin{equation}\label{eq:NormalForm}
    \sum_{i\ge-N}(a_i+yb_i)t^i,\qquad N\in\Z,\;a_i,b_i\in R, a_{-N}\ne0\text{ or }b_{-N}\ne0.
  \end{equation}
  (We slightly abuse notation by identifying this element with its image in the quotient.)
\end{lemma}
\begin{proof}
  An element of $R[y]\dbr t/(y^2-t-r^2)$ can be uniquely written as $a(t)+b(t)y$, where $a(t),b(t)\in R\dbr t$. Part~(i) is an easy consequence of this statement. Parts~(ii) and~(iii) follow from part~(i).
\end{proof}

\begin{lemma}\label{lm:IntDomain}
  Assume that $R$ is an integral domain and $r\ne0$. Then every element of $\bM(R)$ can be uniquely written as
  \[
    (r-y)^{n_-}(r+y)^{n_+}\left(\sum_{i\ge0}(a_i+yb_i)t^i\right),
  \]
  where $n_\pm\in\Z$ and $a_0+yb_0$ is invertible in $R[y]/(y^2-r^2)$. Conversely, every such element is in $\bM(R)$.
\end{lemma}
\begin{proof}
  Let $\beta\in\bM(R)$. Write $\beta$ in the normal form~\eqref{eq:NormalForm}. Since $t=-(r-y)(r+y)$, we may assume that $N=0$ so that $a_0+yb_0\ne0$. We may also assume that $a_0\ne\pm rb_0$, else we factor out $r\pm y$ (this process will stop after at most $n$ steps, where $n$ is the highest power of $t$ dividing $\beta(y)\beta(-y)\in R\dbr t$). Let $\gamma\in\bM(R)$ be such that $\beta\gamma=1$ and write
  \[
    \gamma=\sum_{i\ge M}(c_i+yd_i)t^i,\qquad c_i,d_i\in R, c_M\ne0\text{ or }d_M\ne0.
  \]
  Clearly, $M\le0$. If $M=0$, we are done by~\eqref{eq:gr}. If $M<0$, then $(a_0+b_0y)(c_M+d_My)=0$ in $R[y]/(y^2-r^2)$ (again by~\eqref{eq:gr}). This gives $a_0^2-r^2b_0^2=0$ or $c_M^2-r^2d_M^2=0$ because $R$ is an integral domain. We have excluded the first possibility, thus $c_M=\pm rd_M$, so that $(a_0+b_0y)(r\pm y)=0$ in $R[y]/(y^2-r^2)$, where we use that $d_M$ is a non-zero divisor in $R[y]/(y^2-r^2)$. This contradicts our assumption that $a_0\ne\pm rb_0$. The existence part is proved.

  To prove the uniqueness of $n_\pm$, we may assume that $R$ is a field. Then the condition $r\ne0$ shows that $R[y]\dpr t/(y^2-t-r^2)\approx R\dpr{y-s}\times R\dpr{y+s}$, where $s$ is a square root of $t+r^2$ in $R\dbr t$. The uniqueness of $n_\pm$ follows. Now the uniqueness of $a_i$ and $b_i$ follows from Lemma~\ref{lm:unique}(iii). The last claim of the lemma is also clear.
\end{proof}

\subsection{The \texorpdfstring{$\PGL_2$}{PGL(2)} case of Lemma~\ref{lm:NmSurj}(i): Surjectivity of the norm on the affine Grassmannians}\label{sect:NormAffGr}
  By Lemma~\ref{lm:FactorsThrough} for $n\in\Z$ we have a global section
  \[
    (c-y)^n(c+y)^{-n}=\Nm((c-y)^n)\in\bM^0_{inv}(\kk[c])
  \]
  and we denote by $s_n$ its image in $\Gr_{inv}^0(\kk[c])$. Let $\Gr_n$ be the graph of $s_n$. By Lemma~\ref{lm:IntDomain} $\Gr_{inv}^0$ is the union of $\Gr_n$ set-theoretically.

\begin{lemma}\label{lm:EvenOdd}
  The closed sets $\Gr_n$ and $\Gr_m$ are disjoint whenever $n$ and $m$ have different parity.
\end{lemma}
\begin{proof}
  We may assume that $n$ is even and $m$ is odd. It is enough to check that $\Gr_n(K)\cap\Gr_m(K)=\emptyset$ whenever $K$ is an algebraically closed field. Let the point $\Spec K\to\A^1$ be given by $r\in K$. If $r=0$, then $\Gr_n(K)=\{1\}$ and $\Gr_m(K)=\{-1\}$ as $s_n(0)=(-1)^n$ (cf.\ Remark~\ref{rem:GrPGL}). If $r\ne0$, then $\Gr(K)=\Z\times\Z$, $\Gr_{inv}^0(K)$ is the anti-diagonal copy of $\Z$ in $\Z\times\Z$, and $\Gr_n(K)$ is $\{(n,-n)\}$.
\end{proof}

Let $\Gr^\pm$ be the union of $\Gr_n$ where $n$ ranges over even/odd integers. The next lemma is crucial for the proof.
\begin{lemma}\label{lm:Reduced}
  Let $R$ be a noetherian $\kk[c]$-algebra without nilpotents. Then
  \[
    \bM_{inv}^0(R)\subset\Nm(\bM(R))\cdot\bM^+(R).
  \]
\end{lemma}
\begin{proof}
  Let $\beta\in\bM^0_{inv}(R)$. We need to show that there is $\gamma\in\bM(R)$ such that $\beta^{-1}\Nm(\gamma)\in\bM^+(R)$. We may assume that $\Spec R$ is connected. Since the image of $\beta$ in $\Gr_{inv}^0$ is contained in the union of finitely many $\Gr_n$, Lemma~\ref{lm:EvenOdd} shows that the image of $\beta$ in $\Gr_{inv}^0$ is contained either in $\Gr^+$ or in $\Gr^-$. The latter case is reduced to the former by replacing $\beta$ with $\beta(r-y)(r+y)^{-1}$. Thus, we may assume that the image of $\beta$ in $\Gr_{inv}^0$ is in $\Gr^+$.

  Recall that the generic points of $\Spec R$ are minimal prime ideals of $R$. Let $\Xi$ be the set of generic points $\fp$ of $\Spec R$ such that $\fp$ does not map to the branch divisor, that is, $r\notin\fp$. For $\fp\in\Xi$, let $n(\fp)$ be the unique $n\in\Z$ such that
  \[
    \beta(\fp)\in(r-y)^{n(\fp)}(r+y)^{-n(\fp)}\cdot\bM^+(k(\fp)),
  \]
  where we use Lemma~\ref{lm:IntDomain}. By assumption, $2|n(\fp)$. Let $0=\fp_1\cap\ldots\cap\fp_m$ be the primary decomposition of $0\subset R$ ($\fp_i$ are prime ideals). Permuting $\fp_i$, we may assume that $\Xi=\{\fp_1, \ldots, \fp_l\}$. We prove by induction on $l$ that the required $\gamma$ exists with the additional requirements that the normal form~\eqref{eq:NormalForm} of $\gamma$ is
  \begin{equation}\label{eq:condition}
    \gamma=1+\sum_{i=-N}^{-1}(a_i+yb_i)t^i,\;a_i,b_i\in R\text{ and }\gamma\in\bM_{inv}(R).
  \end{equation}
  We note that the set of elements of this form is a subgroup of $\bM(R)$.

  The condition $\beta^{-1}\Nm(\gamma)\in\bM^+(R)$ is enough to check at the generic points because $R$ has no nilpotents. In fact, it is automatic at the generic points not in $\Xi$ because the corresponding fiber of $\Gr^+$ consists of a single point (see Remark~\ref{rem:GrPGL}). Thus, if $l=0$, that is, $\Xi=\emptyset$, we can take $\gamma=1$. If $l=1$, then we may take $\gamma=(y-r)^{n(\fp)/2}(y+r)^{-n(\fp)/2}$. Then condition~\eqref{eq:condition} follows from
  \[
    (y-r)(y+r)^{-1}=t^{-1}(y-r)^2=t^{-1}(2r^2-2ry+t)=1+\frac{2r^2-2ry}t.
  \]
  Again, $\beta(\fp)^{-1}\Nm(\gamma(\fp))\in\bM^+(k(\fp))$ for $\fp\notin\Xi$.

  Now we prove the induction step. If the statement is known for $l-1$, let $\gamma'\in\bM(R')$, where $R':=R/(\fp_2\cap\ldots\cap\fp_m)$, be an element obtained by applying the induction hypothesis to the image of $\beta$ in $\bM_{inv}^0(R')$ (note that $R'$ is reduced). Consider the integral domain $R'':=R/\fp_1$ and let $\gamma''\in\bM(R'')$ be the element obtained by applying the proved $l=1$ case to the image of $\beta$ in $\bM_{inv}^0(R'')$.

  Let $R''':=R/(\fp_1+\fp_2\cap\ldots\cap\fp_m)$. Consider the element
  \[
    \delta:=\gamma'|_{R'''}/\gamma''|_{R'''}.
  \]
  By definition of $\gamma'$ and $\gamma''$, $\Nm(\delta)\in\bM^+(R''')$. Now by Lemma~\ref{lm:SquareIn+}, $\delta\in\bM^+(R''')$. Since elements~\eqref{eq:condition} form a subgroup, we see that $\delta=1$. Thus the existence of the required $\gamma$ follows from a version of the Chinese Remainder Theorem.
  Condition~\eqref{eq:condition} is satisfied for $\gamma$ because it is satisfied on $\Spec R'$ and on $\Spec R''$.
\end{proof}

\begin{lemma}\label{lm:Surj+}
Let $R$ be a ring and $\beta\in\bM^+(R)\cap\bM^0_{inv}(R)$. Then there is a Zariski cover $\Spec R'\to\Spec R$ such that $\beta|_{R'}$ is a norm of an element of $\bM(R')$.
\end{lemma}
\begin{proof}
Set $B=R\dbr t[y]/(y^2-t-r^2)$. The zero locus $V(y)$ of $y$ in $\Spec B$ is contained in the ramification locus of the cameral cover. By invariance of $\beta$ we have $\beta^2|_{V(y)}=1$,
so $\beta=\pm1$ on $V(y)$. By the definition of $\bM^0_{inv}(R)$, $\beta$ must avoid $-1$ on $V(y)\cap\Spec B[1/t]$. This means that $\beta=1$ on $V(y)\cap\Spec B[1/t]$, that is,
\begin{equation}\label{eq:yInvertible}
  1-\beta\in yB[1/t].
\end{equation}

Next, let $U_\pm$ be the locus in $\Spec R$ where $1\pm\beta$ is a unit of $B$. Writing $\beta$ as in~\eqref{eq:NormalForm} with $N=0$, we see that this condition is equivalent to $(1\pm a_0)^2-r^2b_0^2$ being invertible in $R$. Since $a_0^2-r^2b_0^2=1$ by invariance, we have
$(1\pm a_0)^2-r^2b_0^2=2(1\pm a_0)$, and we see that $U_\pm$ is an affine open cover of $\Spec R$. Thus, we may assume that either $1+\beta\in B^\times$ or $1-\beta\in B^\times$. In the first case $\beta=\Nm(1+\beta)$, while in the second case $\beta=\Nm(y(1-\beta))$, where $y$ is invertible by~\eqref{eq:yInvertible}.
\end{proof}

\begin{proposition}\label{pr:NormSurjGr}
  The norm morphism $\Gr\to\Gr_{inv}^0$ is fppf surjective. Also, $\Gr_{inv}^0$ is ind-finite over $\A^1$.
\end{proposition}
\begin{proof}
  By Lemma~\ref{lm:FormallySmooth} $\Gr$ is ind-finite over $\A^1$, so the ind-finiteness of $\Gr_{inv}^0$ follows from the norm surjectivity: indeed, the images under the norm morphism of the closed subschemes of $\Gr$ are finite over $\A^1$ and exhaust $\Gr_{inv}^0$. By Lemma~\ref{lm:FactorsThrough}, the norm morphism factors through $\Gr_{inv}^0$. It remains to show that for a ring $R$ and an element $\beta\in\Gr_{inv}^0(R)$, after replacing $R$ with an fppf cover, $\beta$ lifts to $\Gr(R)$. By Lemma~\ref{lm:FormallySmooth}, we may assume that $R$ is noetherian. We may assume that $\beta$ lifts to $\bM^0_{inv}(R)$. Assume first that $R$ has no nilpotents.  In this case Lemma~\ref{lm:Reduced} reduces to the case when $\beta\in\bM^+(R)$ and we conclude by Lemma~\ref{lm:Surj+}.
  More precisely, we see that there is a Zariski cover $\Spec R'\to\Spec R$ such that $\beta|_{R'}$ is a norm.

  Returning to the general case, we may now find a Zariski cover $\Spec R'\to\Spec R^{red}$, where $R^{red}=R/R^{nil}$, such that $\beta|_{R'}$ is a norm. We can lift the Zariski cover  $\Spec R'\to\Spec R^{red}$ to a Zariski cover $\Spec R''\to\Spec R$. Now it follows from Lemma~\ref{lm:FormallySmooth} and the definition of formal smoothness that $\beta|_{R''}$ is a norm.
\end{proof}

\subsection{End of the proof of Lemma~\ref{lm:NmSurj}(i) in the case \texorpdfstring{$\PGL_2$}{PGL(2)}}
Let $\beta\in\bM^0_{inv}(R)$. We need to show that it becomes a norm after replacing $R$ with an fppf cover. By Proposition~\ref{pr:NormSurjGr} we may assume that the image of $\beta$ in $\Gr_{inv}^0(R)$ is a norm of an element of $\Gr(R)$. This reduces the proof to the case when $\beta\in\bM^0_{inv}(R)\cap\bM^+(R)$, and we are done by Lemma~\ref{lm:Surj+}.
\qed

\subsection{Proofs of Lemmas~\ref{lm:NmSurj+}(ii) and~\ref{lm:NmSurj}(ii): case of~\texorpdfstring{$\PGL_2$}{PGL2}}\label{sect:AntiNormSurj} By Lemma~\ref{lm:unique}(iii) we have $\bM_{a-inv}(R)=R\dpr t^\times$. We need to show that every $\beta\in R\dpr t^\times$ can be written as $\gamma(y)\gamma(-y)$, where
\[
  \gamma(y)\in\Bigl(R[y]\dpr t/(y^2-t-r^2)\Bigr)^\times.
\]
The well-known description of invertible elements of $R\dpr t$ reduces the question to four cases:

(i) $\beta=1+\sum_{i=-N}^{-1}r_it^i$, where $r_i\in R$ are nilpotent. It is enough to take $\gamma=\sqrt\beta$.

(ii) $\beta=-t$. Then $\gamma=r-y$.

(iii) $\beta=r_0\in R$. Replacing $R$ with an \'etale cover, we may write $r_0=(r')^2$, and we take $\gamma=r'$.

(iv) $\beta=1+\sum_{i\ge1}r_it^i$. As in case (i), we take $\gamma=\sqrt\beta$.

This proves Lemma~\ref{lm:NmSurj}(ii) in the case of $\PGL_2$. Lemma~\ref{lm:NmSurj+}(ii) is now also clear. \qed

\subsection{Proofs of Lemmas~\ref{lm:NmSurj+} and~\ref{lm:NmSurj}: case of~\texorpdfstring{$\GL_2$}{GL2}}\label{sect:surjGL2}
In this case $T=\gm\times\gm$,
\[
    \bM(R)=\Bigl(R[y]\dpr t/(y^2-t-r^2)\Bigr)^\times\times\Bigl(R[y]\dpr t/(y^2-t-r^2)\Bigr)^\times,
\]
and the norm morphism sends $(\gamma_-(y),\gamma_+(y))$ to $(\gamma_-(y)\gamma_+(-y),\gamma_-(-y)\gamma_+(y))$. An invariant element is of the form $(\beta(y),\beta(-y))$; it is equal to the norm of $(1,\beta(-y))$. This proves Lemma~\ref{lm:NmSurj}(i). The proofs of Lemma~\ref{lm:NmSurj}(ii) and of Lemma~\ref{lm:NmSurj+} are similar. \qed

\section{Cartier duality for Hitchin systems }\label{sect:CartierHitchin}
We assume that $G$ and $\check G$ are split and compatibly pinned Langlands dual reductive groups (see Section~\ref{sect:pinning}) over a field $\kk$ of characteristic zero. We fix a non-degenerate Ad-invariant symmetric bilinear form on~$\fg$. This form gives rise to an isomorphism $\ft\simeq\ft^\vee=\Lie(\check T)$ compatible with the actions of the Weyl group. This isomorphism identifies discriminants, so it induces an isomorphism between the Hitchin bases $\Hitch_G(\bbD)$ and $\Hitch_{\check G}(\bbD)$ restricting to an isomorphism between $\Hitch^{sm}_G(\bbD)$ and $\Hitch^{sm}_{\check G}(\bbD)$ by Proposition~\ref{pr:Hitchsm}(i) (cf.~the proof of~\cite[Thm.~A]{DonagiPantev}). Using this isomorphism, we identify the Hitchin bases and usually drop $G$ and $\check G$ from their notation.

Recall the group (ind)-schemes $L^+\bZ_G$ and $L^\flat\bZ_G$ (cf.\ Proposition~\ref{pr:reg}). We also have group (ind)-schemes $L^+\bZ_{\check G}$ and $L^\flat\bZ_{\check G}$. We have an action of $\widetilde\Aut=L^+\gm\rtimes\Aut^0(\bbD)$ on $\Hitch^{sm}(\bbD)$.  The above group schemes are equivariant with respect to this action.

\begin{theorem}\label{th:Cartier}
  (i) The ind-schemes $L^\flat\bZ_G/L^+\bZ_G$ and $L^\flat\bZ_{\check G}/L^+\bZ_{\check G}$ are classical. They are coflat fppf locally over $\Hitch^{sm}(\bbD)$.

  (ii)  There is a canonical $\widetilde\Aut$-equivariant perfect pairing
  \[
    L^\flat\bZ_G|_{\Hitch^{sm}(\bbD)}\times_{\Hitch^{sm}(\bbD)}L^\flat\bZ_{\check G}|_{\Hitch^{sm}(\bbD)} \to\gms{{\Hitch^{sm}(\bbD)}}.
  \]
  such that $L^+\bZ_G|_{\Hitch^{sm}(\bbD)}$ and $L^+\bZ_{\check G}|_{\Hitch^{sm}(\bbD)}$ are each other's orthogonal complements.

  (iii) The induced pairings
  \[
    (L^\flat\bZ_G|_{\Hitch^{sm}(\bbD)}/L^+\bZ_G|_{\Hitch^{sm}(\bbD)})\times_{\Hitch^{sm}(\bbD)}L^+\bZ_{\check G}|_{\Hitch^{sm}(\bbD)} \to\gms{{\Hitch^{sm}(\bbD)}}
  \]
  and
  \[
    L^+\bZ_G|_{\Hitch^{sm}(\bbD)}\times_{\Hitch^{sm}(\bbD)}
    (L^\flat\bZ_{\check G}|_{\Hitch^{sm}(\bbD)}/L^+\bZ_{\check G}|_{\Hitch^{sm}(\bbD)})\to\gms{{\Hitch^{sm}(\bbD)}}.
  \]
  are also perfect.
\end{theorem}
The proof will occupy the rest of the section. The first part of the theorem implies that $L^\flat\bZ_G|_{\Hitch^{sm}(\bbD)}$ and $L^\flat\bZ_{\check G}|_{\Hitch^{sm}(\bbD)}$ are classical as well.

\subsection{Cartier duality on the regular semisimple locus}\label{sect:Pairing_rs}
Here we prove the theorem over the locus of unramified cameral covers. Apply Corollary~\ref{cor:Contou} in the case when $R=\kk$ and $B=\kk\dbr t$. We get a perfect pairing between $LT$ and $L\check T$, which is, essentially, an instance of the usual Contou-Carr\`ere pairing. The subgroups $L^+T$ and $L^+\check T$ are each other's orthogonal complements.

Recall that $\Hitch^{rs}(\bbD)=L^+(\fg^{rs}/\!/G)$. Applying Proposition~\ref{pr:LeviCentralizer} with $L=T$ (so that $\Phi'=\emptyset$), we see that $\bZ_G|_{\ft^{rs}}=T|_{\ft^{rs}}$, so that $L^\flat\bZ_G|_{L^+\ft^{rs}}=LT\times_\kk{L^+\ft^{rs}}$. Similarly,
$L^\flat\bZ_{\check G}|_{L^+\ft^{rs}}=L^\flat\check T\times_\kk{L^+\ft^{rs}}$, where we note that the $W$-invariant form on $\ft$ identifies $\ft^{rs}$ with $\check\ft^{rs}$. Pulling back the above pairing along $L^+\ft^{rs}\to\Spec\kk$, we get a perfect pairing between $L^\flat\bZ_G|_{L^+\ft^{rs}}$ and $L^\flat\bZ_{\check G}|_{L^+\ft^{rs}}$. The above pairing is $W$-equivariant by functoriality and $\Aut(T)$-invariance in Corollary~\ref{cor:Contou} (where $W$ acts on $T$, $\check T$, and $\ft^{rs}$). Thus, it descends along the \'etale $W$-cover $L^+\ft^{rs}\to L^+(\ft^{rs}/\!/W)=\Hitch^{rs}(\bbD)$. We obtain a perfect pairing between $L^\flat\bZ_G|_{\Hitch^{rs}(\bbD)}$ and $L^\flat\bZ_{\check G}|_{\Hitch^{rs}(\bbD)}$. Since the isomorphism of Proposition~\ref{pr:LeviCentralizer} is scaling-equivariant, the pairing obtained is $\widetilde\Aut$-equivariant. It is also clear that $L^+\bZ_G|_{\Hitch^{rs}(\bbD)}$ and $L^+\bZ_{\check G}|_{\Hitch^{rs}(\bbD)}$ are each other's orthogonal complements and $(L^\flat\bZ_G/L^+\bZ_G)|_{\Hitch^{rs}(\bbD)}$ and $(L^\flat\bZ_{\check G}/L^+\bZ_{\check G})|_{\Hitch^{rs}(\bbD)}$ are classical and locally coflat. Finally, the induced pairings between subgroups and quotients are perfect.

\subsection{Cartier duality for \texorpdfstring{$\GL_2$}{GL(2)}, \texorpdfstring{$\SL_2$}{SL(2)}, and \texorpdfstring{$\PGL_2$}{PGL(2)}}\label{sect:PairingSLPGL} Let $\Hitch'$ be as in Section~\ref{sect:RankOne}. The isomorphism $\Hitch^{sm}_G(\bbD)\simeq\Hitch^{sm}_{\check G}(\bbD)$ coming from the Ad-invariant non-degenerate symmetric bilinear form on $\Lie(G)$ identifies $\Hitch'$ with the corresponding locus in $\Hitch^{sm}_{\check G}(\bbD)$. In this subsection we prove the theorem over $\Hitch'$ for indecomposable groups of semisimple rank one. Recall the sheaves $\bL$, $\bL_{inv}$, and $\bL_{coinv}$ from Section~\ref{sect:RankOne}. Let $\check\bL$, $\check\bL_{inv}$, and $\check\bL_{coinv}$ be similar sheaves for $\check G$. Let $\rho\colon\Hitch'\to\A^1_\kk$ be as in Section~\ref{sect:Hitch'}.

By symmetry, we may assume that either $G\approx\check G\approx\GL_2$, or $G\approx\SL_2$, $\check G\approx\PGL_2$. By Propositions~\ref{pr:LoopsSingleRootVanishing+} and~\ref{pr:LoopsSingleRootVanishing} we have
\[
\begin{split}
  L^+\bZ_G|_{\Hitch'}\simeq\rho^*\bL^+_{inv},\quad L^\flat\bZ_G|_{\Hitch'}\simeq\rho^*\bL_{inv},\\
  L^+\bZ_{\check G}|_{\Hitch'}\simeq\rho^*\check\bL^+_{coinv} \quad
  L^\flat\bZ_{\check G}|_{\Hitch'}\simeq\rho^*\check\bL_{coinv}.
\end{split}
\]
Thus, we need to construct a perfect pairing between $\bL_{inv}$ and $\check\bL_{coinv}$ such that $\bL^+_{inv}$ and $\check\bL^+_{coinv}$ are each other's orthogonal complements (we identify $\check\bL^+_{coinv}$ with a subsheaf of $\check\bL_{coinv}$, see Remark~\ref{rem:inj}(ii)). We start with the perfect pairing $\bL\times_{\A^1_\kk}\check\bL\to\gms{\A^1_\kk}$ of Corollary~\ref{cor:Contou} applied with $R=\kk[a]$ and $B=\kk[a,y]\dbr t/(y^2-t-a)$ (cf.~\eqref{eq:overlineC} and~\eqref{eq:B}). Clearly, it descends to a pairing between $\bL_{inv}$ and $\check\bL_{coinv}=\check\bL/\aNm(\check\bL)$ (where $\aNm$ is as in Section~\ref{sect:JetsLoopsCentr}). It is also clear that $\bL_{inv}^+$ is orthogonal to $\check\bL^+_{coinv}$. Thus by Lemma~\ref{lm:Ext} it is enough to show that the induced pairings between
\begin{equation}\label{eq:PairingSLGL}
  \bL^+_{inv}\text{ and }\check\bL_{coinv}/\check\bL^+_{coinv}=\check\bL/(\check\bL^+\cdot\aNm(\check\bL)),
\end{equation}
and
\begin{equation}\label{eq:PairingSLGL2}
  \bL_{inv}/\bL^+_{inv}\text{ and }\check\bL^+_{coinv}=\check\bL^+/\aNm^+(\check\bL^+)
\end{equation}
are perfect (this will also prove part~(iii) of the theorem).

\subsubsection{Pairing~\eqref{eq:PairingSLGL} is perfect} The pairing $\bL\times_{\A^1_\kk}\check\bL\to\gms{\A^1_\kk}$ is equivariant with respect to the action of $W\simeq\Z/2\Z$ taking $y$ to $-y$. It follows that the orthogonal complement of $\check\bL^+\cdot\aNm(\check\bL)$ is $\bL_{inv}^+$, which gives an isomorphism
\[
  \bL_{inv}^+\xrightarrow{\sim}\uHom_{\A^1_\kk\grp}(\check\bL/(\check\bL^+\cdot\aNm(\check\bL)),\gms{\A^1_\kk}).
\]
We conclude by Proposition~\ref{pr:D2suffices} with the help of the following lemma, which also proves the coflatness of $(L^\flat\bZ_{\check G}/L^+\bZ_{\check G})|_{\Hitch'}$ over $\Hitch'$.
\begin{lemma}
  The affine Grassmannian $\check\bL_{coinv}/\check\bL^+_{coinv}$ is $\A^1_\kk$-coflat.
\end{lemma}
\begin{proof}
  If $G=\GL_2$, it is easy to see that $\Gr$ is the sheafification of
  \[
    R\mapsto\Bigl(R[y]\dpr t/(y^2-t-r)\Bigr)^\times\Bigl/
    \Bigl(R[y]\dbr t/(y^2-t-r)\Bigr)^\times
  \]
  (here $R$ is a $\kk[a]$-algebra whose algebra structure is given by $a\mapsto r\in R$,  cf.~Section~\ref{sect:surjGL2}). Thus our statement is an instance of Lemma~\ref{lm:Generates}(iv) with
  \[
    \overline C=\Spf\kk[a,y]\dbr t/(y^2-t-a).
  \]
  In the case $\check G=\PGL_2$ the affine Grassmannian $\check\bL_{coinv}/\check\bL^+_{coinv}$ coincides with $\Gr_{inv}^0$ defined in Section~\ref{sect:NormAffGr} (see Lemmas~\ref{lm:NmSurj+} and~\ref{lm:NmSurj}). It has no isolated points in view of its pointwise description given in the beginning of Section~\ref{sect:NormAffGr}.  Next, $\Gr_{inv}^0$ is formally smooth by Lemma~\ref{lm:FormallySmooth} and ind-finite by Proposition~\ref{pr:NormSurjGr}. Thus we are done by Proposition~\ref{pr:FsmoothCoflat}.
\end{proof}

\subsubsection{Pairing~\eqref{eq:PairingSLGL2} is perfect} Consider the restriction of the perfect pairing $\bL\times_{\A^1_\kk}\check\bL\to\gms{\A^1_\kk}$ to $\bL_{inv}\times\check\bL^+$. Since $\bL_{inv}$ is orthogonal to $\aNm^+(\check\bL^+)$, we get a homomorphism $\bL_{inv}\to\uHom_{\A^1_\kk\grp}(\check\bL_{coinv}^+,\gms{\A^1_\kk})$.

This homomorphism is surjective: indeed, a homomorphism $\check\bL_{coinv}^+\to\gms{\A^1_\kk}$ gives a homomorphism $\beta\colon\check\bL^+\to\gms{\A^1_\kk}$. By duality, this corresponds to a section of $\bL/\bL^+$. Locally, we can lift this section to $\phi\in\bL$. Since $\beta$ vanishes on the image of the antinorm, we get $\gamma:=\phi_-\phi^{-1}\in\bL^+$, where $\phi_-$ is the result of applying the involution to $\phi$. By Lemma~\ref{lm:NmSurj+}(ii), we can write $\gamma=\delta_-\delta^{-1}$, where $\delta\in\bL^+$. (Note that Lemma~\ref{lm:NmSurj+}(ii) is formulated for $\PGL_2$ but it holds for $\SL_2$ as well as the torus and the action of $\Z/2\Z$ are the same.) Replacing $\phi$ with $\phi\delta^{-1}$, we may assume that $\phi\in\bL_{inv}$, and the surjectivity follows. Since the kernel of this morphism is $\bL_{inv}\cap\bL^+=\bL_{inv}^+$, we get an isomorphism
\[
  \bL_{inv}/\bL_{inv}^+\xrightarrow{\sim}\uHom_{\A^1_\kk\grp}(\check\bL_{coinv}^+,\gms{\A^1_\kk}).
\]
We conclude by Proposition~\ref{pr:D2suffices} once we show that $\check\bL_{coinv}^+$ is represented by the spectrum of a ring that is a flat Mittag-Leffler module. Write $\A^1_\kk=\Spec\kk[a]$. By Lemma~\ref{lm:L+Projective} we can write $\check\bL^+\simeq\Spec B'$, where $B'$ is projective as a $\kk[a]$-module (in the case of $\GL_2$ one notes that the tensor product of projective modules is projective). By~Proposition~\ref{pr:LoopsSingleRootVanishing+} and~\eqref{eq:retraction}, $\check\bL_{coinv}^+\simeq\sigma^*L^+\bZ_{\check G}|_{\Hitch'}$, so $\check\bL_{coinv}^+$ is affine by Lemma~\ref{lm:LoopsRepresented}. Write $\check\bL_{coinv}^+\simeq\Spec B''$. Since $\check\bL_{coinv}^+$ is the quotient of $\check\bL^+$, $B''$ is isomorphic to a $\kk[a]$-subalgebra of $B'$. Since $\kk[a]$ is hereditary, $B''$ is also projective, so it is Mittag-Leffler by~\cite{RaynaudGruson1971}. Finally, the coflatness of  $L^\flat\bZ_G/L^+\bZ_G$ over $\Hitch'$ follows from the next lemma. (Note that the case $G=\GL_2$ is already covered by symmetry.)

\begin{lemma}
  For $G=\SL_2$, the affine Grassmannian $\bL_{inv}/\bL^+_{inv}$ is $\A^1_\kk$-coflat.
\end{lemma}
\begin{proof}
  As in the proof of Lemma~\ref{lm:SquareIn+} we note that $\bL_{inv}/\bL^+_{inv}\approx\sigma^*(L^\flat\bZ_{\SL_2}/L^+\bZ_{\SL_2})$. Thus $\bL_{inv}/\bL^+_{inv}$ is formally smooth by Lemma~\ref{lm:L'BZ}. It is easy to derive from Lemma~\ref{lm:GrFibers} that $\bL_{inv}/\bL^+_{inv}$ has no isolated points. Next, the previous argument shows that $\bL_{inv}/\bL^+_{inv}$ is a closed sub-ind-scheme of $\Gr=\bL/\bL^+$, so it is ind-finite by Lemma~\ref{lm:FormallySmooth}. Thus we are done by Proposition~\ref{pr:FsmoothCoflat}.
\end{proof}

\begin{lemma}\label{lm:rsCompatible}
  The restriction of the above pairing between $\bL_{inv}$ and $\check\bL_{coinv}$ to $\Hitch'\cap\Hitch^{rs}(\bbD)$ coincides with the pairing constructed in Section~\ref{sect:Pairing_rs}.
\end{lemma}
\begin{proof}
  Consider the morphism $\mathbf b\colon\A^\times\to\A^1$ sending $c$ to $a=c^2$ (cf.~Section~\ref{sect:BaseChange}). Let $\Hitch''$ and $\tilde\rho$ be defined by the cartesian diagram
  \[
  \begin{CD}
    \Hitch'' @>\tilde\rho>> \A^\times\\
     @VVV @V\mathbf bVV \\
    \Hitch' @>\rho>> \A^1.
  \end{CD}
  \]
  Then $\Hitch''$ is an \'etale cover of $\Hitch'\cap\Hitch^{rs}(\bbD)$, so it is enough to check that the pairings coincide after pullback to $\Hitch''$. Since $c^2+t$ has a square root in $\kk[c,c^{-1}]\dbr t$, the pullback of the small universal cameral cover $\overline C$ (see~\eqref{eq:overlineC}) along $\mathbf b$ is isomorphic to $\overline\bbD_{\A^\times}\sqcup\overline\bbD_{\A^\times}$. We get isomorphisms $\mathbf b^*\bL\xrightarrow{\sim}L^\flat\bT\times_{\A^\times}L^\flat\bT$ and $\mathbf b^*\check\bL\xrightarrow{\sim}L^\flat\check\bT\times_{\A^\times}L^\flat\check\bT$, where $\bT$ is the split torus over $\A^\times$, whose rank is 1 if $G=\SL_2$ and 2 if $G=\GL_2$.

  We consider the case $G=\SL_2$, the case of $G=\GL_2$ being similar. As in the proof of Lemma~\ref{lm:GrFibers}(i), one shows that $\mathbf b^*\bL_{inv}$ is the anti-diagonal copy of $L\bT$ inside $L\bT\times_{\A^\times}L\bT$, while $\mathbf b^*\check\bL_{coinv}$ is the quotient of $L^\flat\check\bT\times_{\A^\times}L^\flat\check\bT$ by the diagonal copy of $L^\flat\check\bT$. The resulting isomorphisms $\mathbf b^*\bL_{inv}\simeq L\bT$ and $\mathbf b^*\check\bL_{coinv}\simeq L^\flat\check\bT$ take the $\mathbf b$-pullback of the perfect pairing between $\bL_{inv}$ and $\check\bL_{coinv}$ to the standard pairing between $L^\flat\bT$ and $L^\flat\check\bT$. Pulling back this compatibility along $\tilde\rho$, we get the required statement.
\end{proof}

\subsection{Cartier duality for groups of semisimple rank 1}\label{sect:CartierRankOne} We now assume that $G$ and $\check G$ are of semisimple rank 1. As in Lemma~\ref{lm:Rank1} consider a decomposition $G\xrightarrow{\sim}G_0\times S$ and the induced decomposition $\check G\xrightarrow{\sim}\check G_0\times\check S$. Let $\bZ_{G_0}$ and $\bZ_{\check G_0}$ be the universal centralizers of $G_0$ and $\check G_0$ respectively.

By Section~\ref{sect:Pairing_rs} we have a perfect pairing $LS\times_\kk L\check S\to\gm$. By Section~\ref{sect:PairingSLPGL}, we have a perfect pairing
\[
    L^\flat\bZ_{G_0}|_{\Hitch'_0}\times_{\Hitch'_0}L^\flat\bZ_{\check G_0}|_{\Hitch'_0} \to\gms{{\Hitch'_0}},
\]
where $\Hitch'_0$ is as in Lemma~\ref{lm:Rank1sm}. Taking the product of pairings, we obtain a perfect pairing
\[
    (L^\flat\bZ_{G_0}\times_\kk LS)|_{\Hitch'_0}\times_{\Hitch'_0} (L^\flat\bZ_{\check G_0}\times_\kk L^\flat\check S)|_{\Hitch'_0} \to\gms{{\Hitch'_0}}.
\]
By Lemmas~\ref{lm:Rank1Z} and~\ref{lm:Rank1sm}, pulling back along $L^+q|_{\Hitch'_0}$, we construct the required pairing for $G$ and $\check G$ over $\Hitch'$. We also see that $(L^\flat\bZ_G/L^+\bZ_G)|_{\Hitch'}$ and $(L^\flat\bZ_{\check G}/L^+\bZ_{\check G})|_{\Hitch'}$ are classical and locally coflat.

\begin{lemma}\label{lm:rsCompatible2}
  (i) The pairing constructed above is independent of the choice of decomposition~\eqref{eq:decomposition}.

  (ii) The restriction of this pairing to $\Hitch'\cap\Hitch^{rs}(\bbD)$ coincides with the pairing constructed in Section~\ref{sect:Pairing_rs}.
\end{lemma}
\begin{proof}
  Part~(ii) follows from Lemma~\ref{lm:rsCompatible}. Note that the pairing is determined by its restriction to a dense open subset of the base (use the flatness of $L^+\bZ_G$ and $L^+\bZ_{\check G}$ and the local coflatness of $L^\flat\bZ_G/L^+\bZ_G$ and of $L^\flat\bZ_{\check G}/L^+\bZ_{\check G}$). Thus part~(ii) implies part~(i).
\end{proof}
It is also clear that the induced pairings between subgroups and quotients are perfect.

\subsection{Proof of Theorem~\ref{th:Cartier}}\label{sect:ProofCartier}
Recall that $G$ is pinned. For a root $\alpha$ of $G$, let $L_\alpha\subset G$ be the Levi factor of a parabolic subgroup of $G$ such that $L_\alpha$ contains $T$ and such that the root set of $L_\alpha$ is $\{\pm\alpha\}$. Let $\ft_\alpha$ be the affine open subscheme of $\ft$ consisting of regular semisimple elements and elements lying on a unique root hyperplane corresponding to $\alpha$. In the notation of Proposition~\ref{pr:LeviCentralizer}, we have $\ft_\alpha=\ft_{\{-\alpha,\alpha\}}$. Thus we have an \'etale morphism
\begin{equation}\label{eq:etale}
  \ft_\alpha/\!/W_{L_\alpha}\to\ft/\!/W,
\end{equation}
where $W_{L_\alpha}\simeq\Z/2\Z$ is the Weyl group of $L_\alpha$. The cited proposition gives
\begin{equation}\label{eq:CentralizersEqual}
  \bZ_G|_{\ft_\alpha/\!/W_{L_\alpha}}=\bZ_{L_\alpha}|_{\ft_\alpha/\!/W_{L_\alpha}}.
\end{equation}
Next, $\Hitch_\alpha:=L^+(\ft_\alpha/\!/W_{L_\alpha})$ is an open subscheme of $\Hitch_{L_\alpha}(\bbD)$ (the Hitchin base for $L_\alpha$) and~\eqref{eq:etale} induces an \'etale morphism $\Hitch_\alpha\to\Hitch(\bbD)$. Now it follows from~\eqref{eq:CentralizersEqual} and Lemma~\ref{lm:L_base_change} that
\[
  L^\flat\bZ_G|_{\Hitch_\alpha}=L^\flat\bZ_{L_\alpha}|_{\Hitch_\alpha},\quad
  L^+\bZ_G|_{\Hitch_\alpha}=L^+\bZ_{L_\alpha}|_{\Hitch_\alpha}.
\]
Let $\check\alpha$ be the dual root and $L_{\check\alpha}\subset\check G$ be the corresponding rank 1 Levi factor of a parabolic subgroup of $\check G$ such that $L_{\check\alpha}\supset\check T$. The previously fixed Ad-invariant non-degenerate symmetric bilinear form on $\ft$ identifies $\ft$ with $\ft^\vee$ so that the root hyperplane of $\alpha$ is identified with the root hyperplane of $\check\alpha$. This induces an identification of $\Hitch_\alpha$ with $\Hitch_{\check\alpha}$ and similar considerations involving~\eqref{eq:CentralizersEqual} and Lemma~\ref{lm:L_base_change} give
\[
  L^\flat\bZ_{\check G}|_{\Hitch_\alpha}=L^\flat\bZ_{L_{\check\alpha}}|_{\Hitch_\alpha},\quad
  L^+\bZ_{\check G}|_{\Hitch_\alpha}=L^+\bZ_{L_{\check\alpha}}|_{\Hitch_\alpha}.
\]
Let $\Hitch'\subset\Hitch_{L_\alpha}(\bbD)$ be as in Section~\ref{sect:Hitch'} and set $\Hitch'_\alpha:=\Hitch'\cap\Hitch_\alpha$. By Proposition~\ref{pr:Hitchsm}(i), we obtain an \'etale cover
\[
  \bigsqcup_\alpha\Hitch'_\alpha\sqcup\Hitch^{rs}(\bbD)\to\Hitch^{sm}(\bbD),
\]
where $\alpha$ ranges over the set of positive roots of $G$. At this point we see that $L^\flat\bZ_G/L^+\bZ_G$ and $L^\flat\bZ_{\check G}/L^+\bZ_{\check G}$ are classical and locally coflat. Now the above isomorphisms and the results of Section~\ref{sect:CartierRankOne} give a perfect pairing between
\begin{equation}\label{eq:Pairing_alpha}
  L^\flat\bZ_G|_{\Hitch'_\alpha}\text{ and }L^\flat\bZ_{\check G}|_{\Hitch'_\alpha}.
\end{equation}
Also, in Section~\ref{sect:Pairing_rs} we constructed a perfect pairing over $\Hitch^{rs}(\bbD)$. It remains to show that these pairings glue together. It follows from Lemma~\ref{lm:rsCompatible2} that the pairing on $\Hitch'_\alpha$ agrees with the one on $\Hitch^{rs}(\bbD)$. Hence, to construct the pairing, it suffices to show that for roots $\alpha$ and $\beta$ the pullbacks of the pairing~\eqref{eq:Pairing_alpha} and a similar pairing for $\beta$ to
\[
  \Hitch'_\alpha\times_{\Hitch(\bbD)}\Hitch'_\beta
\]
coincide. As in the proof of Lemma~\ref{lm:rsCompatible2}, this follows from the fact that the pairings agree over $\Hitch^{rs}(\bbD)$.

Finally, we have already checked the $\widetilde\Aut$-equivariance of the pairing over $\Hitch^{rs}(\bbD)$. The $\widetilde\Aut$-equivariance over the whole base $\Hitch^{sm}(\bbD)$ follows ``by continuity'' because the pairing is determined by its restriction to $\Hitch^{rs}(\bbD)$ (cf.~the proof of Lemma~\ref{lm:rsCompatible2}).
\qed

\begin{remark}
  It seems plausible that this pairing extends to a pairing between $L^\flat\bZ_G$ and $L^\flat\bZ_{\check G}$ via a Hartogs type argument. However, the resulting pairing is not perfect in general.
\end{remark}

\subsection{The \texorpdfstring{$\GL_n$}{GLn} case}\label{sect:CartierGLn}
\begin{theorem}\label{th:CartierGLn}
  (i) The ind-scheme $L^\flat\bZ_{\GL_n}/L^+\bZ_{\GL_n}$ is classical and coflat locally in the fppf topology over $\Hitch^{smsp}(\bbD)$.

  (ii) There is a canonical antisymmetric $\widetilde\Aut$-equivariant perfect pairing
  \[
    L^\flat\bZ_{\GL_n}|_{\Hitch^{smsp}(\bbD)} \times_{\Hitch^{smsp}(\bbD)}L^\flat\bZ_{\GL_n}|_{\Hitch^{smsp}(\bbD)} \to\gms{\Hitch^{smsp}(\bbD)}
  \]
  such that $L^+\bZ_{\GL_n}|_{\Hitch^{smsp}(\bbD)}$ is its own orthogonal complement.
\end{theorem}
\begin{proof}
  Notation being as in Proposition~\ref{pr:retract}, let $T''=\bigcup_i\Spec R_i$ be an affine open cover. We obtain an affine open cover $\Hitch^{smsp}(\bbD)=\bigcup_i\Hitch_i$, where $\Hitch_i:=(\rho')^{-1}(\Spec R_i)$. Next, write
  \[
    (\sigma')^*\overline\Sigma^{sm}_{univ}|_{\Spec R_i}=\Spf B_i.
  \]
  Then $B_i$ is a finite faithfully flat $R_i\dbr t$-algebra of degree $n$ that is formally smooth over $R_i$.
  Set $\rho_i:=\rho'|_{\Hitch_i}$ and $\sigma_i:=\sigma'|_{\Spec R_i}$. Let $\bL_i^+$ and $\bL_i$ be the presheaves sending an $R_i$-algebra $R'$ to $(B_i\otimes_{R_i\dbr t}R'\dbr t)^\times$ and $(B_i\otimes_{R_i\dbr t}R'\dpr t)^\times$ respectively. Then by Proposition~\ref{pr:retract} we have
  \[
  \begin{split}
    \sigma_i^*(L^\flat\bZ_{\GL_n}|_{\Hitch_i})=\bL_i, \;
    \sigma_i^*(L^+\bZ_{\GL_n}|_{\Hitch_i})=\bL_i^+,\\
    \rho_i^*(\bL_i)=L^\flat\bZ_{\GL_n}|_{\Hitch_i},\text{ and }
    \rho_i^*(\bL^+_i)=L^+\bZ_{\GL_n}|_{\Hitch_i}.
  \end{split}
  \]
  Applying Lemma~\ref{lm:LoopsRepresented}(ii) and Proposition~\ref{pr:L_classical} to the first three identities, we see that $\bL^+_i$, $\bL_i$, and $\bL_i/\bL_i^+$ are classical. Thus we can use Lemma~\ref{lm:Generates}(iv) to conclude that $\bL_i/\bL_i^+$ is coflat. We see that $L^\flat\bZ_{\GL_n}/L^+\bZ_{\GL_n}$ is classical and locally coflat over $\Hitch_i$.

  Applying Theorem~\ref{th:CartierCovers}, we construct a perfect pairing between $\bL_i$ and itself. Pulling back this pairing along $\rho_i$ we obtain the required pairing over $\Hitch_i$. To show that the pairings glue together, one checks that they agree over $\Hitch^{rs}(\bbD)$. It is now also clear that $L^\flat\bZ_{\GL_n}/L^+\bZ_{\GL_n}$ is classical and locally coflat. The $\widetilde\Aut$-equivariance follows from the equivariance over the regular semisimple locus as in Lemma~\ref{lm:rsCompatible2}.
\end{proof}

\section{Equivalences of categories}\label{sect:EquivCat}
In this section we prove all our main results concerning equivalences of categories. We will use the language of ind-geometric stacks developed in~\cite{CautisWilliamsIndGeometric,CautisWilliamsTamely}, see Sections~\ref{sect:IndGeomStacks} and~\ref{sect:CohIndCoh}.

Except in Sections~\ref{sect:GenFM} and~\ref{sect:GenConvAct}, where we give some generalities, we make the following assumptions: $G$ and $\check G$ are split and compatibly pinned Langlands dual reductive groups (see Section~\ref{sect:pinning}). We work over a field $\kk$ of characteristic zero. We fix a non-degenerate Ad-invariant symmetric bilinear form on~$\fg$.

\subsection{Generalities on integral transforms}\label{sect:GenFM}
In this subsection, we fix a noetherian ordinary base ring $\kk$ and a classical geometric stack $H$ over $\kk$. Let $\bA^\vee$ be an ind-geometric classical commutative ind-affine group $H$-stack. We assume that $\bA^\vee$ is $H$-ind-finitely presentable and fppf locally $H$-coflat. The latter means that there is an fppf cover $\Spec R\to H$ such that $\Spec R\times_H\bA^\vee$ is an $R$-coflat commutative $R$-group ind-scheme (see Definition~\ref{def:coflat}).

\begin{lemma}\label{lm:checkAfinite}
  (i) The ind-geometric stack $\bA^\vee$ is ind-finite over $H$.

  (ii) Assume that the geometric stack $H$ is weakly smooth. Then the morphism $\delta\colon\bA^\vee\times_H\bA^\vee\to\bA^\vee\times_\kk\bA^\vee$ has coherent pullback.
\end{lemma}
\begin{proof}
  Consider a presentation $\bA^\vee=\colim Y_\alpha$ with $H$-finitely presentable $Y_\alpha$. Since $\bA^\vee$ is locally fppf coflat over $H$, we have an fppf cover $\Spec R\to H$ such that $\Spec R\times_H\bA^\vee$ is $R$-coflat. The morphism $\Spec R\times_HY_\alpha\to\Spec R$ is finite. Thus the morphisms $Y_\alpha\to H$ are finite and tamely presentable (see~\cite[Prop.~4.7]{CautisWilliamsTamely}). We see that the projection $\bA^\vee\to H$ is ind-finite and ind-tamely presentable. Now if $H$ is weakly smooth, then $\delta$ has coherent pullback by definition.
\end{proof}
Let $\bA$ be a classical commutative affine $H$-group stack (in particular, it is a geometric stack by~\cite[Prop~3.2]{CautisWilliamsIndGeometric} as affine morphisms are geometric). Assume that we are given a perfect pairing between $\bA$ and $\bA^\vee$ as in Definition~\ref{def:PerfPair} (except that we allow the base $H$ to be any classical geometric $\kk$-stack). First of all, we claim that $\bA$ is flat over $H$. Indeed, we may assume that $H$ is a classical affine scheme and $\bA^\vee$ is coflat over $H$,  in which case the statement follows from~\cite[Thm.~A]{ArinkinMundinger2025Cartier}.

In~\cite[Sect.~5.3 and~5.4]{CautisWilliamsIndGeometric} the authors defined the category of ind-coherent sheaves on any ind-geometric stack and the t-structures on these categories. In particular, we have categories
\[
  \IndCoh^+(\bA^\vee),\quad\IndCoh^+(\bA^\vee\times_H B\bA),
  \quad\IndCoh^+(B\bA)=\QCoh^+(B\bA),
\]
where the last equality follows because $B\bA$ is a geometric stack (see the discussion after~\cite[Def.~5.10]{CautisWilliamsIndGeometric}). Next, as in~\cite[Sect.~5.4]{ArinkinMundinger2025Cartier} we consider the projections $\tilde\pi\colon\bA^\vee\times_H B\bA\to B\bA$ and $\tilde p\colon\bA^\vee\times_H B\bA\to \bA^\vee$.
\begin{lemma}\label{lm:PushT-exact}
  Let $\pi\colon\cX\to\cY$ be an ind-affine morphism of ind-geometric stacks. Then the functor $\pi_*\colon\IndCoh^+(\cX)\to\IndCoh^+(\cY)$ is t-exact and conservative.
\end{lemma}
\begin{proof}
  Since $\pi_*$ is defined by left Kan extension from the geometric case (cf.~\cite[Prop.~3.7 and~Prop.~5.21]{CautisWilliamsIndGeometric}), we may assume that $\pi$ is an affine morphism of geometric stacks. This is reduced to the case of affine schemes by base change, see~\cite[Prop.~3.8]{CautisWilliamsIndGeometric}.
\end{proof}
In particular, we obtain t-exact functors
\[
  \tilde\pi_*\colon\IndCoh^+(\bA^\vee\times_H B\bA)\to\IndCoh^+(B\bA)\text{ and }
  \tilde p^*\colon\IndCoh^+(\bA^\vee)\to\IndCoh^+(\bA^\vee\times_H B\bA),
\]
where the functor $\tilde p^*$ is t-exact because $\tilde p$ is flat (cf.~\cite[Def.~5.16]{CautisWilliamsIndGeometric}).

The perfect pairing between $\bA$ and $\bA^\vee$ gives rise to a morphism $\bA^\vee\times_H B\bA\to B\gms{H}$; let $\cL$ be the corresponding line bundle on $\bA^\vee\times_H B\bA$. The following theorem is essentially a generalization of~\cite[Thm.~5.4.6]{ArinkinMundinger2025Cartier} to the case when the base is a geometric stack (not necessarily noetherian).
\begin{theorem}\label{th:FM}
  Let $H$ be a classical geometric stack over an ordinary noetherian base ring $\kk$. Assume that $\bA^\vee$ is an ind-geometric classical commutative ind-affine $H$-group stack such that $\bA^\vee\to H$ is $H$-ind-finitely presentable and fppf locally $H$-coflat. Let $\bA$ be a classical affine commutative $H$-group stack that is dual to $\bA^\vee$ in the sense of Definition~\ref{def:PerfPair}.

  (i) The stack $\bA$ is geometric and $H$-flat and the integral transform $\FM:=\tilde\pi_*(\cL\otimes\tilde p^*(-))$ is a t-exact equivalence of categories fitting into a commutative diagram
  \[
  \begin{CD}
    \IndCoh^+(\bA^\vee) @>\FM>> \QCoh^+(B\bA)\\
    @V\pi_* VV @V q^* VV\\
    \QCoh^+(H) @= \QCoh^+(H),
  \end{CD}
  \]
  where $\pi\colon\bA^\vee\to H$ is the projection and $q\colon H\to B\bA$ is the zero section. Moreover, the vertical arrows are comonadic.

  (ii) Assume that $\bA^\vee$ is coherent. Then the equivalence of categories $\FM$ restricts to an equivalence $\Coh(\bA^\vee)\xrightarrow{\sim}\Coh(B\bA)$.
\end{theorem}
\begin{remark}
  We are able to generalize~\cite[Thm.~5.4.6]{ArinkinMundinger2025Cartier} and write the integral transform more compactly because we use the language of ind-geometric stacks developed in~\cite{CautisWilliamsIndGeometric,CautisWilliamsTamely}. To relate our formula for $\FM$ with~\cite[Def.~5.4.2]{ArinkinMundinger2025Cartier}, assume that $H$ is a classical affine scheme and $\bA^\vee$ is $H$-coflat. Write $\bA^\vee=\colim_\alpha Y_\alpha$, where $Y_\alpha$ are finite over $H$. Let $\pi_\alpha\colon Y_\alpha\to H$ be the projection and let $\tilde\pi_\alpha\colon Y_\alpha\times_H B\bA\to B\bA$ be its base change. Also, let $p_\alpha\colon Y_\alpha\times_H B\bA\to Y_\alpha$ be a base change of $p$. For $\cF\in\IndCoh^+(\bA^\vee)$, we can write $\cF=\colim\iota_{\alpha,*}\cF_\alpha$, where $\cF_\alpha\in\IndCoh^+(Y_\alpha)=\QCoh^+(Y_\alpha)$ and $\iota_\alpha\colon Y_\alpha\to\bA^\vee$ is the embedding. Let $\cL_\alpha$ be the restriction of $\cL$ to $Y_\alpha\times_H B\bA$. Then
  \[
    \FM(\cF)=\tilde\pi_*(\cL\otimes\tilde p^*(\colim\iota_{\alpha,*}\cF_\alpha))= \colim_\alpha\tilde\pi_{\alpha,*}(\cL_\alpha\otimes\tilde p_\alpha^*\cF_\alpha).
  \]
\end{remark}
\begin{proof}[Proof of Theorem~\ref{th:FM}]
  (i) The proof is essentially the same as that of~\cite[Thm.~5.4.6]{ArinkinMundinger2025Cartier} except that we replace references to~\cite{GaitsgoryRozenblyumStudy1,GaitsgoryRozenblyumStudy2} by references to~\cite{CautisWilliamsIndGeometric,CautisWilliamsTamely}. We have already explained that $\bA$ is geometric and $H$-flat. The following lemma is the generalization of the first part of~\cite[Thm.~5.4.5]{ArinkinMundinger2025Cartier} to the case when the bases are geometric stacks (not necessarily noetherian).
  \begin{lemma}
    The functor $\pi_*$ is comonadic.
  \end{lemma}
  \begin{proof}
     It is proved in~\cite[Sect.~5.4]{ArinkinMundinger2025Cartier} that a functor between stable $\infty$-categories that are right complete with respect to some t-structures is comonadic, provided that it is right adjoint, conservative, exact, and left t-exact. This is applicable to $\pi_*$ by~\cite[Prop.~5.21, Prop~5.32]{CautisWilliamsIndGeometric} and Lemma~\ref{lm:PushT-exact}.
  \end{proof}
  We return to the proof of Theorem~\ref{th:FM}(i). We show that the diagram commutes. Let $\tilde q\colon\bA^\vee\to\bA^\vee\times_H B\bA$ be the base change of $q$. Since $\pi$ is ind-proper, it has a right adjoint functor $\pi^!\colon\IndCoh^+(H)\to\IndCoh^+(\bA^\vee)$ (see~\cite[Sect.~5.4]{CautisWilliamsIndGeometric}). Next,
  \[
    q^*\FM=q^*\tilde\pi_*(\cL\otimes\tilde p^*(-))=
    \pi_*\tilde q^*(\cL\otimes\tilde p^*(-))=
    \pi_*(\tilde q^*\cL\otimes\tilde q^*\tilde p^*(-))=\pi_*,
  \]
  where the base change is justified by~\cite[Prop.~5.34]{CautisWilliamsIndGeometric}.

  Next, the pullback along the affine projection $\bA\to H$ is comonadic, so the functor $q^*$ is comonadic by flat descent. Consider the composition
  \[
    \pi_*\pi^!=q^*\FM\pi^!\to q^*q_*q^*\FM\pi^!=q^*q_*\pi_*\pi^!\to q^*q_*,
  \]
  where the first morphism is induced by the unit $1\to q_*q^*$ and the second by the counit $\pi_*\pi^!\to1$. By the proof of~\cite[Lemma~3.25]{HenryMeadows2021Monads}, this is a morphism of comonads, and $\FM$ is an equivalence if and only if this morphism is an equivalence.

  We may assume that $H=\Spec R$ is a classical affine scheme and $\bA^\vee$ is $H$-coflat. Let $\bA^\vee$ be the ind-spectrum of a topological $\cO_H$-algebra $\cA^\vee$ and let $\bA=\Spec_H\cA$. For an $R$-module $M$, we have $\pi_*\pi^!M=\Hom_R(\cA^\vee,M)$ by~\cite[Prop.~7.53]{CautisWilliamsIndGeometric} (note that $\bA^\vee$ is reasonable as it is ind-finitely presentable over $H$). On the other hand, $q^*q_*M=\cA\otimes_RM$. A short calculation shows that the above morphism of comonads is identified with the linear equivalence $\Hom_R(\cA^\vee,M)\xrightarrow{\sim}\cA\otimes_RM$ of ~\cite[Thm.~2.3.1]{ArinkinMundinger2025Cartier} (see also~\cite[Sect.~3.1]{ArinkinMundinger2025Cartier} and the proofs of~\cite[Thm.~5.3.3 and~5.4.6]{ArinkinMundinger2025Cartier}).

  (ii) Note that $\Coh^{\ge0}(\bA^\vee)$ is closed under taking direct summands. Since $\bA^\vee$ is assumed to be coherent,~\cite[Prop.~5.30]{CautisWilliamsIndGeometric} shows that $\IndCoh^{\ge0}(\bA^\vee)$ is the ind-completion of $\Coh^{\ge0}(\bA^\vee)$. Now~\cite[Ch.~1, Lemma~7.2.4]{GaitsgoryRozenblyumStudy1} shows that $\Coh^{\ge0}(\bA^\vee)$ coincides with the full subcategory of compact objects in $\IndCoh^{\ge0}(\bA^\vee)$. On the other hand, $\Coh^{\ge0}(B\bA)$ coincides with the full subcategory of compact objects of $\QCoh^{\ge0}(B\bA)$ by the discussion before~\cite[Prop.~5.30]{CautisWilliamsIndGeometric} and~\cite[Remark~7.2.4.9]{LurieHA}. (Note that $\QCoh^{\ge0}(B\bA)$ is compactly generated because it is equivalent to $\IndCoh^{\ge0}(\bA^\vee)$.) We see that $\FM$ identifies $\Coh^{\ge0}(\bA^\vee)$ with $\Coh^{\ge0}(B\bA)$. The claim follows.
\end{proof}

Note that $m_*$, where $m\colon\bA^\vee\times_H\bA^\vee\to\bA^\vee$ is the multiplication morphism, preserves coherence, since $m$ is ind-proper and ind-finitely presentable (see~\cite[Sect.~5.1--5.2]{CautisWilliamsCoulomb}). Together with Lemma~\ref{lm:checkAfinite}(ii) this shows that, when $H$ is weakly smooth, the following convolution on $\Coh(\bA^\vee)$
\[
  \cF_1\star\cF_2:=m_*\delta^*(\cF_1\boxtimes\cF_2)
\]
preserves coherence. One shows that this convolution product equips $\Coh(\bA^\vee)$ with a monoidal structure similarly to the proof of~\cite[Prop.~5.5]{CautisWilliamsCoulomb}.

\subsection{Generalities on convolutions and actions}\label{sect:GenConvAct}
In this subsection $H$ is as in Section~\ref{sect:GenFM}, and all products are over $H$ unless indicated otherwise. We write the group laws of sheaves of commutative groups multiplicatively. For torsors $\cE$ and $\cE'$ under a sheaf of commutative groups, $\cE\otimes\cE'$ denotes their contracted product.

\subsubsection{Setup}
Assume that we are given a perfect pairing (see Definition~\ref{def:PerfPair})
\[
  \langle\ ,\ \rangle\colon\bM\times\bM^\vee\to\gms{H}
\]
of fppf sheaves of commutative groups over $H$, and subsheaves of groups $\bA\subset\bM$ and $\bC\subset\bM^\vee$ that are each other's orthogonal complements. Set $\bC^\vee:=\bM/\bA$ and $\bA^\vee:=\bM^\vee/\bC$ (sheaf quotients). Since $\bA$ and $\bC$ are orthogonal, we have induced pairings
\begin{equation}\label{eq:InducedPairings}
  \bA\times\bA^\vee\to\gms{H}\colon(a,x)\mapsto\langle a,\tilde x\rangle,\qquad
  \bC\times\bC^\vee\to\gms{H}\colon(c,\chi)\mapsto\langle\tilde\chi,c\rangle^{-1},
\end{equation}
where $\tilde x$ and $\tilde\chi$ are local lifts of $x$ and $\chi$ to $\bM^\vee$ and to $\bM$ respectively. We denote these pairings by $\llangle a,x\rrangle$ and $\llangle c,\chi\rrangle$. The inverse in the second formula is a normalization: it makes Lemma~\ref{lm:Biext} below hold without signs (see Remark~\ref{rem:SignConv}).

We assume the following. First, the pairings~\eqref{eq:InducedPairings} are perfect. Second, the pairs $(\bA,\bA^\vee)$ and $(\bC,\bC^\vee)$ satisfy the assumptions of Theorem~\ref{th:FM}. Assume also that $H$, $B\bA$, and $B\bC$ are weakly smooth, while $B\bA$, $B\bC$, $B\bA\times_\kk B\bA$, $B\bC\times_\kk B\bC$, $\bA^\vee$, $\bC^\vee$, and $B\bA\times B\bC$ are coherent. The stacks $\bA^\vee\times B\bC$, $\bC^\vee\times B\bA$, $\bA^\vee\times\bA^\vee\times B\bC$, and $\bC^\vee\times\bC^\vee\times B\bA$ are coherent by~\cite[Lemma~4.26]{CautisWilliamsIndGeometric}, being ind-finite over coherent stacks (see Lemma~\ref{lm:checkAfinite}(i)).

\begin{remark}
  The morphism $D_2\colon\bA\to\uHom_{H\grp}(\bA^\vee,\gms{H})$ induced by the first pairing in~\eqref{eq:InducedPairings} is automatically an isomorphism. Indeed, a homomorphism $\bA^\vee=\bM^\vee/\bC\to\gms{H}$ is the same as a homomorphism $\bM^\vee\to\gms{H}$ that is trivial on $\bC$. By perfectness of $\langle\ ,\ \rangle$, such homomorphisms are given by the sections of $\bC^\perp=\bA$. The same argument applies to $\bC$ and $\bC^\vee$. Thus the induced pairings are perfect whenever Proposition~\ref{pr:D2suffices} is applicable. However, in our applications $H$ will be the non-noetherian scheme $\Hitch^{sm}(\bbD)$, so we need the extra hypothesis.
\end{remark}

\subsubsection{Torsors and Poincar\'e bundles}
The projections $\bM^\vee\to\bA^\vee$ and $\bM\to\bC^\vee$ are a $\bC$-torsor and an $\bA$-torsor respectively. Since $\bM^\vee$ and $\bM$ are commutative, these torsors are homomorphisms of commutative group stacks
\[
  \cT\colon\bA^\vee\to B\bC,\qquad\cT^\vee\colon\bC^\vee\to B\bA.
\]
Explicitly, for a spectral $\kk$-algebra $R$ and $x\in\bA^\vee(R)$, $\cT_x$ is the $\bC$-torsor of local lifts of $x$ to $\bM^\vee$, and $\cT^\vee_\chi$ is the $\bA$-torsor of local lifts of $\chi$ to $\bM$. The group laws of $\bM^\vee$ and $\bM$ give isomorphisms $\cT_{xy}\simeq\cT_x\otimes\cT_y$ and $\cT^\vee_{\chi\psi}\simeq\cT^\vee_\chi\otimes\cT^\vee_\psi$.

Let $\cL_\bA$ be the line bundle on $\bA^\vee\times B\bA$ corresponding to the first pairing in~\eqref{eq:InducedPairings}, as in Section~\ref{sect:GenFM}. Its fiber $\cL_\bA(x,\cP)$ at a point $(x,\cP)$ is the pushout of the $\bA$-torsor $\cP$ along the character $\llangle\cdot,x\rrangle$ of $\bA$. Similarly, $\cL_\bC$ is the line bundle on $\bC^\vee\times B\bC$ whose fiber $\cL_\bC(\chi,\cE)$ is the pushout of the $\bC$-torsor $\cE$ along the character $\llangle\cdot,\chi\rrangle$ of $\bC$.

\subsubsection{Groupoids}\label{sect:Groupoids}
Let $\bbG$ be the groupoid whose stack of objects is $B\bC$ and whose stack of arrows is $\bA^\vee\times B\bC$. We regard a point $(x,\cE)$ as an arrow from $\cE$ to $\cT_x\otimes\cE$. Thus the source and the target maps $\bA^\vee\times B\bC\to B\bC$ are
\[
  s(x,\cE)=\cE,\qquad t(x,\cE)=\cT_x\otimes\cE.
\]
The target map is the composition of the shear $\sigma\colon(x,\cE)\mapsto(x,\cT_x\otimes\cE)$, which is an automorphism of $\bA^\vee\times B\bC$, with the projection to $B\bC$. The stack of composable pairs is $\bA^\vee\times\bA^\vee\times B\bC$: the point $(x_1,x_2,\cE)$ stands for the arrow $(x_2,\cE)$ followed by the arrow $(x_1,\cT_{x_2}\otimes\cE)$. The three projections to the stack of arrows are
\[
  p_{12}(x_1,x_2,\cE)=(x_1,\cT_{x_2}\otimes\cE),\quad
  p_{23}(x_1,x_2,\cE)=(x_2,\cE),\quad
  p_{13}(x_1,x_2,\cE)=(x_1x_2,\cE).
\]
The unit is $\cE\mapsto(1,\cE)$, and the inversion is $\iota(x,\cE)=(x^{-1},\cT_x\otimes\cE)$, that is, $\iota$ is the shear followed by the inversion on $\bA^\vee$.

The groupoid $\bbG^\vee$ is defined in the same way using $\cT^\vee$. Its stack of objects is $B\bA$, its stack of arrows is $\bC^\vee\times B\bA$, and $(\chi,\cP)$ is an arrow from $\cP$ to $\cT^\vee_\chi\otimes\cP$. We use the same notation $s$, $t$, $p_{ij}$, $\iota$ for $\bbG^\vee$.

\subsubsection{Convolutions and actions}\label{sect:GroupoidConvAct}
For $\cF_1,\cF_2\in\Coh(\bA^\vee\times B\bC)$ we set
\[
  \cF_1\star\cF_2:=p_{13,*}(p_{12}^*\cF_1\otimes p_{23}^*\cF_2).
\]
We will see shortly that the convolution preserves coherence. We define the convolution on $\Coh(\bC^\vee\times B\bA)$ in the same way.

\emph{Actions on objects.} For $\cG\in\Coh(\bC^\vee\times B\bA)$ and $\cN\in\Coh(B\bA)$ we set
\[
  \cN\triangleleft\cG:=s_*(t^*\cN\otimes\cG).
\]
Similarly, for $\cF\in\Coh(\bA^\vee\times B\bC)$ and $\cN'\in\Coh(B\bC)$ we set $\cN'\triangleleft\cF:=s_*(t^*\cN'\otimes\cF)$. These are right actions. The corresponding left actions are discussed in Remark~\ref{rem:LeftRight}.

\emph{Actions on arrows out of the base point.} The base point of $\bbG$ is the trivial $\bC$-torsor over $H$, that is, the unit section $e\colon H\to B\bC$. The stack $s^{-1}(e)$ of arrows out of $e$ is identified with $\bA^\vee$ via $x\mapsto(x,e)$. Post-composition gives a left action: for $\cF\in\Coh(\bA^\vee\times B\bC)$ and $\cW\in\Coh(\bA^\vee)$ we set
\[
  \cF\star\cW:=m_*\big((\Id\times\cT)^*\cF\otimes p_2^*\cW\big).
\]
Here $m\colon\bA^\vee\times\bA^\vee\to\bA^\vee$ is the multiplication, and $\Id\times\cT\colon\bA^\vee\times\bA^\vee\to\bA^\vee\times B\bC$ is the morphism $(x_1,x_2)\mapsto(x_1,\cT_{x_2})$. This corresponds to the composition $(x_1,\cT_{x_2})\circ(x_2,e)=(x_1x_2,e)$. Similarly, $\Coh(\bC^\vee\times B\bA)$ acts on $\Coh(\bC^\vee)$ by $\cG\star\cV:=m_*\big((\Id\times\cT^\vee)^*\cG\otimes p_2^*\cV\big)$.

\begin{remark}\label{rem:LeftRight}
  We also have the left action $\cG\triangleright\cN:=t_*(\cG\otimes s^*\cN)$ of $\Coh(\bC^\vee\times B\bA)$ on $\Coh(B\bA)$. Since $\iota$ interchanges $s$ and $t$, we have $\cN\triangleleft\cG\simeq\iota^*\cG\triangleright\cN$. Moreover, the groupoid inversion $\iota^*$ is an anti-monoidal involution with respect to the convolution.
\end{remark}

\subsubsection{Fourier--Mukai transforms and the main result}
Applying Theorem~\ref{th:FM} over the bases $B\bC$ and $B\bA$, we obtain t-exact equivalences
\[
  \FM_{\bA\bC}\colon\Coh(\bA^\vee\times B\bC)\xrightarrow{\sim}\Coh(B\bA\times B\bC),\qquad
  \FM_{\bC\bA}\colon\Coh(\bC^\vee\times B\bA)\xrightarrow{\sim}\Coh(B\bA\times B\bC)
\]
with kernels $\cL_\bA$ and $\cL_\bC$. We also have the t-exact equivalences
\[
  \mathrm{FM}_\bA\colon\Coh(\bA^\vee)\xrightarrow{\sim}\Coh(B\bA),\qquad
  \mathrm{FM}_\bC\colon\Coh(\bC^\vee)\xrightarrow{\sim}\Coh(B\bC).
\]
Set
\[
  \Xi:=\FM_{\bC\bA}^{-1}\circ\FM_{\bA\bC}\colon\Coh(\bA^\vee\times B\bC)\xrightarrow{\sim}\Coh(\bC^\vee\times B\bA).
\]
The functor $\Xi$ is a t-exact equivalence because $\FM_{\bA\bC}$ and $\FM_{\bC\bA}$ are. Recall that $\iota$ stands for the inversion automorphism of $\bC^\vee\times B\bA$.
\begin{theorem}\label{th:GenConv}
  (i) The convolution products and the actions above preserve coherence. They equip $\Coh(\bA^\vee\times B\bC)$ and $\Coh(\bC^\vee\times B\bA)$ with monoidal structures, $\Coh(\bA^\vee)$ and $\Coh(\bC^\vee)$ with structures of left modules, and $\Coh(B\bA)$ and $\Coh(B\bC)$ with structures of right modules.

  (ii) The equivalence $\Xi$ is anti-monoidal. That is, there are natural isomorphisms $\Xi(\cF_1\star\cF_2)\simeq\Xi(\cF_2)\star\Xi(\cF_1)$ compatible with the associativity and unit constraints. Equivalently, $\iota^*\circ\Xi$ is monoidal.

  (iii) For $\cF\in\Coh(\bA^\vee\times B\bC)$ and $\cW\in\Coh(\bA^\vee)$ there are natural isomorphisms
  \[
    \mathrm{FM}_\bA(\cF\star\cW)\simeq\mathrm{FM}_\bA(\cW)\triangleleft\Xi(\cF),
  \]
  compatible with the module structures.

  (iv) Similarly, for $\cG\in\Coh(\bC^\vee\times B\bA)$ and $\cV\in\Coh(\bC^\vee)$ there are natural isomorphisms
  \[
    \mathrm{FM}_\bC(\cG\star\cV)\simeq\mathrm{FM}_\bC(\cV)\triangleleft\Xi^{-1}(\cG),
  \]
  compatible with the module structures.
\end{theorem}
\begin{remark}
  The convolution product does not in general admit a braiding. This is probably related to the fact that the Cautis--Williams convolution in~\cite{CautisWilliamsCoulomb} is not symmetric.
\end{remark}
\begin{proof}[Proof of Theorem~\ref{th:GenConv}]
  (i) The morphism
  \[
    (p_{12},p_{23})\colon\bA^\vee\times\bA^\vee\times B\bC\to(\bA^\vee\times B\bC)\times(\bA^\vee\times B\bC)
  \]
  is the base change of the diagonal $B\bC\to B\bC\times B\bC$ along $(s\circ p_1)\times(t\circ p_2)$. Indeed, a composable pair is a pair of arrows such that the source of the second arrow is the target of the first one. The diagonal of $B\bC$ is affine and flat, because its fibers are $\bC$-torsors. Hence pullback along $(p_{12},p_{23})$ preserves coherence.

  Since $H$ is weakly smooth, the exterior product over $H$ of coherent sheaves is coherent (cf.~Lemma~\ref{lm:checkAfinite}(ii)). Thus $p_{12}^*\cF_1\otimes p_{23}^*\cF_2\simeq(p_{12},p_{23})^*(\cF_1\boxtimes\cF_2)$ is coherent. The morphism $p_{13}$ is ind-finite and ind-finitely presentable, being the composition of an automorphism of $\bA^\vee\times\bA^\vee\times B\bC$ with a projection (see Lemma~\ref{lm:checkAfinite}(i)). So $p_{13,*}$ preserves coherence.

  The actions are treated in the same way:
  \begin{itemize}
    \item We have $t^*\cN\otimes\cG\simeq\Gamma^*(\cN\boxtimes\cG)$, where $\Gamma=(t,\Id)\colon\bC^\vee\times B\bA\to B\bA\times(\bC^\vee\times B\bA)$ is the base change of the diagonal of $B\bA$ along $\Id\times t$.
    \item Similarly, $(\Id\times\cT)^*\cF\otimes p_2^*\cW\simeq\Gamma'^*(\cF\boxtimes\cW)$. Here $\Gamma'\colon(x_1,x_2)\mapsto((x_1,\cT_{x_2}),x_2)$ is the base change of the diagonal of $B\bC$ along $(\bA^\vee\times B\bC)\times\bA^\vee\to B\bC\times B\bC$, $((x_1,\cE),x_2)\mapsto(\cE,\cT_{x_2})$.
    \item The pushforwards along $s$ and $m$ preserve coherence, because these morphisms are ind-finite and ind-finitely presentable.
  \end{itemize}
  The associativity and unit constraints are constructed as in~\cite[Prop.~5.5]{CautisWilliamsCoulomb} (cf.~Proposition~\ref{pr:Conv}). The same applies to the module structures.

  (ii) Note first that the line bundles $\cL_\bA$ and $\cL_\bC$ are multiplicative in both variables:
  \[
    \cL_\bA(xy,\cP)\simeq\cL_\bA(x,\cP)\otimes\cL_\bA(y,\cP),\qquad
    \cL_\bA(x,\cP\otimes\cP')\simeq\cL_\bA(x,\cP)\otimes\cL_\bA(x,\cP'),
  \]
  and similarly for $\cL_\bC$. The two multiplicativity isomorphisms commute, that is, $\cL_\bA$ and $\cL_\bC$ are biextensions. We need a lemma.
  \begin{lemma}\label{lm:Biext}
    There is a canonical isomorphism of line bundles on $\bA^\vee\times\bC^\vee$
    \[
      (\Id_{\bA^\vee}\times\cT^\vee)^*\cL_\bA\simeq
      (\Id_{\bC^\vee}\times\cT)^*\cL_\bC,\text{ or, equivalently, }
      \cL_\bA(x,\cT^\vee_\chi)\simeq\cL_\bC(\chi,\cT_x).
    \]
    It is compatible with the multiplicativity isomorphisms in $x$ and in $\chi$, that is, it is an isomorphism of biextensions.
  \end{lemma}
  \begin{proof}
    The total spaces of the universal torsors $\cT$ and $\cT^\vee$ are $\bM^\vee\to\bA^\vee$ and $\bM\to\bC^\vee$. Thus the pairing is a function $f:=\langle\cdot,\cdot\rangle\colon\bM\times\bM^\vee\to\gm$ on the total space of $\cT^\vee\boxtimes\cT$ over $\bC^\vee\times\bA^\vee$. By bilinearity and since $\langle\bA,\bC\rangle=1$, we have
    \[
      f(\tilde\chi a,\tilde xc)=\langle a,\tilde x\rangle\,\langle\tilde\chi,c\rangle\,f(\tilde\chi,\tilde x)
    \]
    for $a\in\bA$ and $c\in\bC$, where $x$ and $\chi$ are the images of $\tilde x\in\bM^\vee$, the total space of $\cT$, and $\tilde\chi\in\bM$, the total space of $\cT^\vee$.

    Since $\cL_\bA(x,\cT^\vee_\chi)$ is the pushout of $\cT^\vee_\chi$ under the character $a\mapsto\langle a,\tilde x\rangle$, where $\tilde x$ is a lift of~$x$, its points are classes $[\tilde\chi,z]$, where
    $\tilde\chi\in\cT^\vee_\chi$ and $z$ is a scalar, under the equivalence relation $[\tilde\chi a,z]=[\tilde\chi,\langle a,\tilde x\rangle z]$.

    Similarly, by the normalization in~\eqref{eq:InducedPairings}, $\cL_\bC(\chi,\cT_x)^{-1}$ is the pushout of $\cT_x$ along the character $c\mapsto\langle\tilde\chi,c\rangle$, so its points are classes $[\tilde x,w]$ with $[\tilde xc,w]=[\tilde x,\langle\tilde\chi,c\rangle w]$. By the displayed identity, the map $\big([\tilde\chi,z],[\tilde x,w]\big)\mapsto f(\tilde\chi,\tilde x)\,z\,w$ is well defined. It is $\gm$-linear in each variable, so it is a trivialization of $\cL_\bA(x,\cT^\vee_\chi)\otimes\cL_\bC(\chi,\cT_x)^{-1}$ over $\bA^\vee\times\bC^\vee$.

    The multiplicativity isomorphisms of $\cT$ and $\cT^\vee$ are induced by the group laws of $\bM^\vee$ and $\bM$. Hence the compatibility with the multiplicativity isomorphisms in $x$ and $\chi$ is the bilinearity of~$f$.
  \end{proof}

  We return to the proof of part~(ii) of Theorem~\ref{th:GenConv}. We will use the following notation and conventions. We write sheaves as functions of points. For example,
  \[
    \FM_{\bA\bC}(\cF)(\cP,\cE)=\int_x\cL_\bA(x,\cP)\otimes\cF(x,\cE),\qquad
    \FM_{\bC\bA}(\cG)(\cP,\cE)=\int_\chi\cL_\bC(\chi,\cE)\otimes\cG(\chi,\cP),
  \]
  where $\int_x$ stands for the pushforward along the projection forgetting the coordinate $x\in\bA^\vee$, and similarly for $\int_\chi$. These projections are ind-finite and ind-flat. Each isomorphism in the computations below is one of the following:
  \begin{itemize}
    \item base change for such pushforwards;
    \item the projection formula for coherent sheaves and ind-affine morphisms;
    \item composition of pushforwards;
    \item the multiplicativity of $\cL_\bA$ or $\cL_\bC$;
    \item Lemma~\ref{lm:Biext}.
  \end{itemize}
  Base changes are justified as follows: since coherent sheaves are supported on closed geometric substacks, we can replace the base with a geometric substack and use~\cite[Prop.~3.8]{CautisWilliamsIndGeometric}. We indicate which isomorphism is used at each step.

  \emph{Step 1: $\FM_{\bA\bC}$ of a convolution.} For $\cF_1,\cF_2\in\Coh(\bA^\vee\times B\bC)$ we have
  \begin{align*}
    \FM_{\bA\bC}(\cF_1\star\cF_2)(\cP,\cE)
    &\simeq\int_{x_1,x_2}\cL_\bA(x_1x_2,\cP)\otimes\cF_1(x_1,\cT_{x_2}\otimes\cE)\otimes\cF_2(x_2,\cE)\\
    &\simeq\int_{x_2}\cL_\bA(x_2,\cP)\otimes\cF_2(x_2,\cE) \otimes\int_{x_1}\cL_\bA(x_1,\cP)\otimes\cF_1(x_1,\cT_{x_2}\otimes\cE)\\
    &\simeq\int_{x_2}\cL_\bA(x_2,\cP)\otimes\cF_2(x_2,\cE)\otimes\FM_{\bA\bC}(\cF_1)(\cP,\cT_{x_2}\otimes\cE).
  \end{align*}
  The isomorphisms are justified as follows.
  \begin{itemize}
    \item The first is base change along the flat projection $\bA^\vee\times B\bA\times B\bC\to\bA^\vee\times B\bC$, together with the projection formula.
    \item The second uses the multiplicativity of $\cL_\bA$ in the first variable and composition of pushforwards.
    \item The third is base change along $(x_2,\cP,\cE)\mapsto(\cP,\cT_{x_2}\otimes\cE)$.
  \end{itemize}

  \emph{Step 2: $\FM_{\bC\bA}$ of a convolution.} The same argument applied to $\bbG^\vee$ gives, for $\cG_2,\cG_1\in\Coh(\bC^\vee\times B\bA)$,
  \begin{equation}\label{eq:ConvPsi}
    \FM_{\bC\bA}(\cG_2\star\cG_1)(\cP,\cE)\simeq \int_\chi\cL_\bC(\chi,\cE)\otimes\cG_1(\chi,\cP)\otimes\FM_{\bC\bA}(\cG_2)(\cT^\vee_\chi\otimes\cP,\cE).
  \end{equation}
  Here we use the multiplicativity of $\cL_\bC$ in the first variable.

  \emph{Step 3: comparison.} Let $\cF_1$ and $\cF_2$ be as in Step~1, and put $\cG_i:=\Xi(\cF_i)$ and $\cK_i:=\FM_{\bA\bC}(\cF_i)=\FM_{\bC\bA}(\cG_i)$. Then
  \begin{align*}
    \cK_1(\cP,\cT_{x_2}\otimes\cE)=\FM_{\bC\bA}(\cG_1)(\cP,\cT_{x_2}\otimes\cE)
    &\simeq\int_\chi\cL_\bC(\chi,\cT_{x_2}\otimes\cE)\otimes\cG_1(\chi,\cP)\\
    &\simeq\int_\chi\cL_\bC(\chi,\cE)\otimes\cL_\bC(\chi,\cT_{x_2})\otimes\cG_1(\chi,\cP)\\
    &\simeq\int_\chi\cL_\bC(\chi,\cE)\otimes\cL_\bA(x_2,\cT^\vee_\chi)\otimes\cG_1(\chi,\cP).
  \end{align*}
  These isomorphisms are base change, the multiplicativity of $\cL_\bC$ in the second variable, and Lemma~\ref{lm:Biext}. Substitute this into the result of Step~1. Using the multiplicativity of $\cL_\bA$ in the second variable and composition of pushforwards, we get
  \begin{align*}
    \FM_{\bA\bC}(\cF_1\star\cF_2)(\cP,\cE)&\simeq
    \int_{x_2,\chi}\cL_\bA(x_2,\cP)\otimes\cF_2(x_2,\cE)\otimes
    \cL_\bC(\chi,\cE)\otimes\cL_\bA(x_2,\cT^\vee_\chi)\otimes\cG_1(\chi,\cP)\\
    &\simeq\int_\chi\cL_\bC(\chi,\cE)\otimes\cG_1(\chi,\cP)\otimes \int_{x_2}\cL_\bA(x_2,\cT^\vee_\chi\otimes\cP)\otimes\cF_2(x_2,\cE)\\
    &\simeq\int_\chi\cL_\bC(\chi,\cE)\otimes\cG_1(\chi,\cP)\otimes\cK_2(\cT^\vee_\chi\otimes\cP,\cE).
  \end{align*}
  The last isomorphism is base change along $(\chi,\cP,\cE)\mapsto(\cT^\vee_\chi\otimes\cP,\cE)$. The right hand side coincides with the right hand side of~\eqref{eq:ConvPsi}. Hence $\FM_{\bA\bC}(\cF_1\star\cF_2)\simeq\FM_{\bC\bA}(\cG_2\star\cG_1)$, that is,
  \[
    \Xi(\cF_1\star\cF_2)\simeq\Xi(\cF_2)\star\Xi(\cF_1).
  \]

  \emph{Step 4: units and associativity.} The units are the structure sheaves of the unit sections $(1,\cE)$ and $(1,\cP)$. Both are sent to $\cO_{B\bA\times B\bC}$ by $\FM_{\bA\bC}$ and $\FM_{\bC\bA}$, respectively, because $\cL_\bA(1,\cP)$ and $\cL_\bC(1,\cE)$ are canonically trivial. On both sides, the associativity constraints come from the isomorphisms $\cT_{xy}\simeq\cT_x\otimes\cT_y$ and $\cT^\vee_{\chi\psi}\simeq\cT^\vee_\chi\otimes\cT^\vee_\psi$. The isomorphisms of Step~3 are composed of the multiplicativity isomorphisms of $\cL_\bA$ and $\cL_\bC$ and the isomorphism of Lemma~\ref{lm:Biext}. Therefore the compatibility with the associativity constraints reduces to the biextension axioms for $\cL_\bA$ and $\cL_\bC$ and to the fact that the isomorphism of Lemma~\ref{lm:Biext} is an isomorphism of biextensions. We omit this routine verification.

  Finally, $\iota^*\circ\Xi$ is monoidal, because $\iota^*$ is anti-monoidal (Remark~\ref{rem:LeftRight}). This completes the proof of part~(ii).

  (iii) Let $\cF\in\Coh(\bA^\vee\times B\bC)$ and $\cW\in\Coh(\bA^\vee)$, and put $\cG:=\Xi(\cF)$ and $\cK:=\FM_{\bA\bC}(\cF)=\FM_{\bC\bA}(\cG)$. As in Step~1 above, we have
  \begin{align*}
    \mathrm{FM}_\bA(\cF\star\cW)(\cP)
    &\simeq\int_{x_1,x_2}\cL_\bA(x_1x_2,\cP)\otimes\cF(x_1,\cT_{x_2})\otimes\cW(x_2)\\
    &\simeq\int_{x_2}\cL_\bA(x_2,\cP)\otimes\cW(x_2)\otimes\cK(\cP,\cT_{x_2}).
  \end{align*}
  Here we used base change and the projection formula, the multiplicativity of $\cL_\bA$ in the first variable, and base change along $(x_2,\cP)\mapsto(\cP,\cT_{x_2})$. As in Step~3, by base change and Lemma~\ref{lm:Biext},
  \[
    \cK(\cP,\cT_{x_2})\simeq\int_\chi\cL_\bC(\chi,\cT_{x_2})\otimes\cG(\chi,\cP)\simeq\int_\chi\cL_\bA(x_2,\cT^\vee_\chi)\otimes\cG(\chi,\cP).
  \]
  Substituting and using the multiplicativity of $\cL_\bA$ in the second variable, we get
  \[
    \mathrm{FM}_\bA(\cF\star\cW)(\cP)\simeq\int_\chi\cG(\chi,\cP)\otimes\int_{x_2}\cL_\bA(x_2,\cT^\vee_\chi\otimes\cP)\otimes\cW(x_2)
    \simeq\int_\chi\cG(\chi,\cP)\otimes\mathrm{FM}_\bA(\cW)(\cT^\vee_\chi\otimes\cP).
  \]
  The right hand side is $s_*\big(t^*\mathrm{FM}_\bA(\cW)\otimes\cG\big)(\cP)=\big(\mathrm{FM}_\bA(\cW)\triangleleft\cG\big)(\cP)$.
  The compatibility with the module structures is verified as in Step~4 above.

  (iv) is completely similar to (iii).
\end{proof}

\begin{remark}\label{rem:SignConv}
  Suppose we use the pairing $(c,\chi)\mapsto\langle\tilde\chi,c\rangle$ for the pair $(\bC,\bC^\vee)$ instead of~\eqref{eq:InducedPairings}. Then $\cL_\bC$ is replaced by $\cL_\bC^{-1}$, and the proof of Lemma~\ref{lm:Biext} gives $\cL_\bA(x,\cT^\vee_\chi)\simeq\cL_\bC(\chi,\cT_x)^{-1}$. The resulting Fourier--Mukai transform $\FM_{\bC\bA}'$ satisfies $\FM_{\bC\bA}'=\FM_{\bC\bA}\circ(\mathrm{inv}\times\Id)^*$, where $\mathrm{inv}$ is the inversion on $\bC^\vee$. Accordingly, the anti-monoidal equivalence of part~(ii) becomes $(\mathrm{inv}\times\Id)^*\circ\FM_{\bC\bA}'^{-1}\circ\FM_{\bA\bC}$. Note that $(\mathrm{inv}\times\Id)^*$ is not monoidal with respect to the convolution on $\bC^\vee\times B\bA$. Rather, $\mathrm{inv}\times\Id$ is an isomorphism between $\bbG^\vee$ and the groupoid defined by $(\cT^\vee)^{-1}$.
\end{remark}

\subsection{Main results: equivalences of categories}\label{sect:ProofOfMainResults}
In this section we obtain the main results by combining Proposition~\ref{pr:sm}, Theorem~\ref{th:Cartier}, and Theorem~\ref{th:GenConv}. First, similarly to Section~\ref{sect:ConvActions}, we define the monoidal structure on $\Coh(\St_G^{sm})$ and the actions of $\Coh(\St_G^{sm})$ on $\Coh(\Higgs_G^{sm}(\bbD))$ and $\Coh(\Whit^{sm}_G)$. In more detail, recall the stack $\St^{(2)}_G$ used in Section~\ref{sect:ConvActions} to define the convolution on $\Coh(\St_G)$. Let $\St^{(2),sm}$ be defined by the cartesian diagram
\[
\xymatrixcolsep{3pc}
\xymatrix{
  \St^{(2),sm} \ar[r] \ar[d] & \St^{(2)}_G \ar[d] \\
  \Hitch^{sm}(\bbD) \ar[r]^-{\Delta} &
  {\Hitch(\bbD)\times_{\Hitch(\bbDo)}\Hitch(\bbD)\times_{\Hitch(\bbDo)}\Hitch(\bbD)},
}
\]
where $\Delta$ is the composition of the diagonal morphism with the embedding of $\Hitch^{sm}(\bbD)$ into $\Hitch(\bbD)$ (cf.\ the definition of $\St^{sm}_G$ in Section~\ref{sect:Cameral}). Similarly to~\eqref{eq:convolution}, we define the convolution by $\cF_1\star\cF_2:=p_{13,*}(p_{12}^*\cF_1\otimes p_{23}^*\cF_2)$ with $\cF_i\in\Coh(\St^{sm}_G)$ and with $p_{ij}$ being the three projections from $\St^{(2),sm}$ to $\St^{sm}_G$. The proof of the following analogue of Proposition~\ref{pr:Conv} will be given below.
\begin{proposition}\label{pr:Conv_sm}
  The convolution on $\St^{sm}_G$ preserves coherence and makes the category $\Coh(\St^{sm}_G)$ monoidal. Moreover, the convolution is right t-exact and $\widetilde\Aut$-equivariant.
\end{proposition}

Let $\cX^{sm}$ be defined by the cartesian diagram
\[
\xymatrix{
    \cX^{sm} \ar[r]_{p_{23}}\ar[d] & \St^{sm}_G \ar[d]\\
    \Hitch(\bbDo)\times_{\Higgs_G(\bbDo)}\Higgs_G(\bbD)\times_{\Higgs_G(\bbDo)}\Higgs_G(\bbD)
    \ar[r]^-{p_{23}} &\St_G.
}
\]
We denote the two projections from $\cX^{sm}$ to $\Whit^{sm}_G$ by $p_{12}$ and $p_{13}$. The following proposition, which will be proved below, is similar to  Propositions~\ref{pr:ActHitch} and~\ref{pr:ActWhit}.
\begin{proposition}\label{pr:ActHitchWhitSm}
  (i) The formula $\cF\star\cF':=p_{1,*}(\cF\otimes p_2^*\cF')$, where $p_1,p_2\colon\St^{sm}_G\to\Higgs^{sm}_G(\bbD)$ are the projections, defines an action of $\Coh(\St^{sm}_G)$ on $\Coh(\Higgs^{sm}_G(\bbD))$. This action is right t-exact and $\widetilde\Aut$-equivariant.

  (ii) The formula $\cF\star\cF':=p_{12,*}(p_{23}^*\cF\otimes p_{13}^*\cF')$, where $p_{ij}$ are the projections from $\cX^{sm}$ to $\St^{sm}_G$ and $\Whit^{sm}_G$, defines an action of the monoidal category $\Coh(\St^{sm}_G)$ on $\Coh(\Whit^{sm}_G)$. This action is right t-exact and $\widetilde\Aut$-equivariant if there is a central cocharacter $\nu^\vee$ of $G$ such that $\nu^\vee(-1)=2\rho^\vee(-1)$. It is $\widehat\Aut$-equivariant in general.
\end{proposition}

The following theorem is the main result of the paper.
\begin{theorem}\label{th:Main2}
  (i) There is a monoidal $\widehat\Aut$-equivariant equivalence of categories
  \[
    \Coh(\St^{sm}_G)\xrightarrow{\sim}\Coh(\St^{sm}_{\check G}).
  \]
  This equivalence is t-exact with respect to the usual t-structure.

  (ii) There is a t-exact $\widehat\Aut$-equivariant equivalence of categories
  \[
    \Coh(\Whit^{sm}_G)\xrightarrow{\sim}\Coh(\Higgs^{sm}_{\check G}(\bbD)).
  \]
  This equivalence is compatible with the actions of $\Coh(\St^{sm}_G)$ and of $\Coh(\St^{sm}_{\check G})$ and the equivalence of part~(i).

  (iii) The equivalences of plain categories in parts~(i) and~(ii) can be made $\widetilde\Aut$-equivariant by changing the equivariance datum.
\end{theorem}
\begin{remark}\label{rem:twist}
  As in Section~\ref{sect:Equivariance}, using part~(iii), for every $\Aut^0(\bbD)$-equivariant line bundle $\ell$, we get an $\widetilde\Aut$-equivariant equivalence $\Coh(\St^{sm}_{\check G,\ell})\simeq\Coh(\St^{sm}_{G,\ell})$ and an $\widetilde\Aut$-equivariant equivalence $\Coh(\Whit^{sm}_{G,\ell})\simeq\Coh(\Higgs^{sm}_{\check G,\ell}(\bbD))$. We emphasize that the first equivalence is non-monoidal and the second is not compatible with the actions.
\end{remark}

We will prove the theorem after verifying some properties of the involved stacks and identifying them with the stacks of Sections~\ref{sect:GenFM} and~\ref{sect:GenConvAct}. We will write $\times$ for the product over $\Hitch^{sm}(\bbD)$. To make our formulas shorter, we also set $L^{+,sm}\bZ_G:=L^+\bZ_G|_{\Hitch^{sm}(\bbD)}$ and $L^{\flat,sm}\bZ_G:=L^\flat\bZ_G|_{\Hitch^{sm}(\bbD)}$ (and similarly for $\check G$). Recall from Proposition~\ref{pr:sm}(i) the isomorphisms
\begin{equation}\label{eq:HiggsZIsom}
  \Higgs^{sm}_G(\bbD)\simeq BL^{+,sm}\bZ_G\text{ and }
  \Whit^{sm}_{\check G}\simeq L^{\flat,sm}\bZ_{\check G}/L^{+,sm}\bZ_{\check G}.
\end{equation}
We also get the isomorphisms
\begin{equation}\label{eq:StIso}
  \St^{sm}_G\simeq L^{+,sm}\bZ_G\backslash L^{\flat,sm}\bZ_G/L^{+,sm}\bZ_G
  \simeq(L^{\flat,sm}\bZ_G/L^{+,sm}\bZ_G)\times BL^{+,sm}\bZ_G.
\end{equation}
Here the first isomorphism also comes from Proposition~\ref{pr:sm}(i), while the second isomorphism is constructed as follows: the double quotient is the quotient of $L^{\flat,sm}\bZ_G$ by the action of $L^{+,sm}\bZ_G\times L^{+,sm}\bZ_G$ given in coordinates by $(a,b)\cdot l=alb^{-1}$. The RHS is the quotient of $L^{\flat,sm}\bZ_G$ by the action of $L^{+,sm}\bZ_G\times L^{+,sm}\bZ_G$ given in coordinates by $(a,b)\cdot l=al$. The isomorphism between the two quotients is given by the automorphism of $L^{+,sm}\bZ_G\times L^{+,sm}\bZ_G$ sending $(a,b)$ to $(ab^{-1},b)$.

\begin{lemma}\label{lm:PropWhitSm}
  (i) The scheme $\Hitch^{sm}(\bbD)$ is classical and weakly smooth.

  (ii) $\Higgs^{sm}_G(\bbD)$ is a coherent weakly smooth classical geometric stack.

  (iii) $\Whit^{sm}_G$ is a coherent classical ind-geometric ind-scheme that is ind-finite, ind-finitely presentable and fppf locally coflat over $\Hitch^{sm}(\bbD)$.

  (iv) The stack $\St^{sm}_G$ is classical, coherent, and ind-geometric.
\end{lemma}
\begin{proof}
  (i) By Proposition~\ref{pr:Hitchsm}(ii), $\Hitch^{sm}(\bbD)$ admits a quasicompact open embedding into $\Hitch(\bbD)$, which is clearly weakly smooth. We see that $\Hitch^{sm}(\bbD)$ is classical; it is weakly smooth by Lemma~\ref{lm:Coherent}.

  (ii) Again, by Proposition~\ref{pr:Hitchsm}(ii), $\Higgs^{sm}_G(\bbD)$ admits a quasicompact open embedding into $\Higgs_G(\bbD)$. By Proposition~\ref{pr:HiggsD}(ii) $\Higgs_G(\bbD)$ is a coherent weakly smooth geometric stack. Thus $\Higgs^{sm}_G(\bbD)$ is geometric by~\cite[Prop.~3.2]{CautisWilliamsIndGeometric}. Coherence and weak smoothness of $\Higgs^{sm}_G(\bbD)$ follow from Lemma~\ref{lm:Coherent}. $\Higgs^{sm}_G(\bbD)$ is classical by Lemma~\ref{lm:LoopsRepresented}(ii).

  (iii) Similarly, $\Whit^{sm}_G$ admits a quasicompact open embedding into $\Whit_G$, which is an ind-geometric coherent ind-scheme by Proposition~\ref{pr:Whit}(ii). Now by~\cite[Prop.~4.21]{CautisWilliamsIndGeometric} $\Whit^{sm}_G$ is an ind-geometric stack. Coherence follows from Lemma~\ref{lm:Coherent}. By Lemma~\ref{lm:checkAfinite}(i), it is ind-finite over the base (use~\cite[Lemma~4.26]{CautisWilliamsIndGeometric}).  By~\eqref{eq:HiggsZIsom} and Theorem~\ref{th:Cartier}(i), $\Whit^{sm}_G$ is classical and fppf locally coflat over $\Hitch^{sm}(\bbD)$. It is an ind-scheme ind-finitely presentable over $\Hitch^{sm}(\bbD)$ by Lemma~\ref{lm:L'BZ}.

  Now part~(iv) follows from~\eqref{eq:StIso}.
\end{proof}

We will apply Theorem~\ref{th:GenConv} with $H=\Hitch^{sm}(\bbD)$ and
\[
  \bM^\vee=L^{\flat,sm}\bZ_G\supset\bC=L^{+,sm}\bZ_G,\qquad
  \bM=L^{\flat,sm}\bZ_{\check G}\supset\bA=L^{+,sm}\bZ_{\check G},
\]
so that $\bA^\vee\simeq\Whit^{sm}_G$ and $\bC^\vee\simeq\Whit^{sm}_{\check G}$. The assumptions of the theorem are satisfied by Theorem~\ref{th:Cartier} and Lemma~\ref{lm:PropWhitSm} (note that to construct the pairing between $\bM$ and $\bM^\vee$, we apply Theorem~\ref{th:Cartier} with $G$ and $\check G$ switched). Recall the groupoids $\bbG$ and $\bbG^\vee$ from Section~\ref{sect:Groupoids}.
\begin{lemma}
  We have the following natural identifications:

  (i) The stacks of arrows of the groupoids $\bbG$ and $\bbG^\vee$ are identified with $\St^{sm}_G$ and $\St^{sm}_{\check G}$ respectively. The stacks of objects are identified with $\Higgs^{sm}_G(\bbD)$ and $\Higgs^{sm}_{\check G}(\bbD)$.

  (ii) The convolutions of Section~\ref{sect:GroupoidConvAct} are identified with convolutions on $\Coh(\St^{sm}_G)$ and $\Coh(\St^{sm}_{\check G})$.

  (iii) The actions on arrows out of the base point are identified with the actions on the Whittaker ind-schemes, the left actions $\triangleright$ of Remark~\ref{rem:LeftRight} are identified with actions on the stacks of Higgs bundles.
\end{lemma}
\begin{proof}
  (i) The statement about the stacks of objects follows from Proposition~\ref{pr:sm}(i). The statement about the stacks of arrows follows from~\eqref{eq:StIso} and a similar isomorphism for $\check G$.

  (ii) and (iii). Similarly to the proof of Proposition~\ref{pr:reg}(iii), we identify the stack $\St^{(2),sm}$ with the contracted product
  \begin{equation}\label{eq:contracted}
    (L^{+,sm}\bZ_G\backslash L^{\flat,sm}\bZ_G)\times^{L^{+,sm}\bZ_G}(L^{\flat,sm}\bZ_G/L^{+,sm}\bZ_G).
  \end{equation}
  This contracted product is the quotient of $L^{\flat,sm}\bZ_G\times L^{\flat,sm}\bZ_G$ by the action of $(L^{+,sm}\bZ_G)^3$ given by $(a,b,c)\cdot(l,l')=(alb^{-1},bl'c^{-1})$. The three projections to $\St_G^{sm}=L^{+,sm}\bZ_G\backslash L^{\flat,sm}\bZ_G/L^{+,sm}\bZ_G$ are induced by the two projections of $L^{\flat,sm}\bZ_G\times L^{\flat,sm}\bZ_G$ to the factors and by the multiplication morphism.

  We have an isomorphism between~\eqref{eq:contracted} and the stack of composable pairs of $\bbG$
  \begin{equation}\label{eq:St2smSimplified}
    (L^{\flat,sm}\bZ_G/L^{+,sm}\bZ_G)\times(L^{\flat,sm}\bZ_G/L^{+,sm}\bZ_G)\times BL^{+,sm}\bZ_G.
  \end{equation}
  Indeed,~\eqref{eq:St2smSimplified} is the quotient of $L^{\flat,sm}\bZ_G\times L^{\flat,sm}\bZ_G$ by the action of $(L^{+,sm}\bZ_G)^3$ given by $(a,b,c)\cdot(l,l')=(al,bl')$. This action is intertwined with the action described in the previous paragraph by the automorphism of $(L^{+,sm}\bZ_G)^3$ sending $(a,b,c)$ to $(ab^{-1},bc^{-1},c)$. Next, under the constructed isomorphisms the three projections from~\eqref{eq:contracted} to $L^{+,sm}\bZ_G\backslash L^{\flat,sm}\bZ_G/L^{+,sm}\bZ_G$ are sent to the structure morphisms of $\bbG$; (ii) and (iii) follow.
\end{proof}

\begin{proof}[Proofs of Proposition~\ref{pr:Conv_sm}, Proposition~\ref{pr:ActHitchWhitSm}, and Theorem~\ref{th:Main2}]
  By the previous lemma, the convolution on $\Coh(\St^{sm}_G)$ coincides with the convolution on $\Coh(\bA^\vee\times B\bC)$ defined in Section~\ref{sect:GroupoidConvAct}. Thus Proposition~\ref{pr:Conv_sm} follows from Theorem~\ref{th:GenConv}(i) except for the equivariance part. The action of $\Coh(\St^{sm}_G)$ on $\Coh(\Higgs^{sm}_G(\bbD))$ coincides with the left action defined in Remark~\ref{rem:LeftRight}, and the action of $\Coh(\St^{sm}_G)$ on $\Coh(\Whit^{sm}_G)$ is the action on arrows out of the base point defined in Section~\ref{sect:GroupoidConvAct}. Thus Proposition~\ref{pr:ActHitchWhitSm} follows from Theorem~\ref{th:GenConv}(i) as well except for the equivariance part.

  From Theorem~\ref{th:GenConv}(ii) we obtain a monoidal equivalence $\iota^*\circ\Xi\colon\Coh(\St^{sm}_G)\to\Coh(\St^{sm}_{\check G})$, which is compatible with the actions by Theorem~\ref{th:GenConv}(iii). It remains to prove the equivariance statements. The $\widehat\Aut$-equivariance follows by construction. Part~(iii) follows from Proposition~\ref{pr:sm}(ii).
\end{proof}

\subsection{Compatibility of convolution and actions over the locus of smooth cameral covers}\label{sect:ConvSmooth} We keep writing $\times$ for the product over $\Hitch^{sm}(\bbD)$ and using the notations $L^{+,sm}\bZ_G:=L^+\bZ_G|_{\Hitch^{sm}(\bbD)}$ and $L^{\flat,sm}\bZ_G:=L^\flat\bZ_G|_{\Hitch^{sm}(\bbD)}$ (and similarly for $\check G$). Consider the embeddings
\[
  \iota_{\St}\colon\St_G^{sm}\to\St_G,\quad
  \iota_{\Higgs}\colon\Higgs^{sm}_G(\bbD)\to\Higgs_G(\bbD)
  \text{, and }\iota_{\Whit}\colon\Whit_G^{sm}\to\Whit_G.
\]

The open embeddings $\iota_{\Higgs}$ and $\iota_{\Whit}$ are flat. Thus we obtain t-exact pullback functors
\[
  \iota_{\Higgs}^*\colon\Coh(\Higgs_G(\bbD))\to\Coh(\Higgs_G^{sm}(\bbD)) \text{ and }
  \iota_{\Whit}^*\colon\Coh(\Whit_G)\to\Coh(\Whit_G^{sm}).
\]
On the other hand, $\iota_{\St}$ is a base change of the locally closed embedding $\Hitch(\bbD)\to\Hitch^{(2)}$, so it does not have a coherent pullback. We only obtain a functor
\[
  \tau^{\ge0}\iota^*_{\St}\colon\Coh^\heart(\St_G)\to\Coh^\heart(\St_G^{sm}),
\]
where $\Coh^\heart$ stands for the heart of the usual t-structure. We slightly abuse notation by denoting all the convolutions and actions by $\star$. The pullback functors are compatible with the monoidal structures on $\Coh(\St_G)$ and $\Coh(\St_G^{sm})$ and with actions on the categories  $\Coh(\Higgs_G(\bbD))$, $\Coh(\Higgs_G^{sm}(\bbD))$, $\Coh(\Whit_G)$, and $\Coh(\Whit_G^{sm})$ in the following sense.
\begin{proposition}\label{pr:ConvOnSm}
  (i) Let $\cF_1,\cF_2\in\Coh^{\heart}(\St_G)$. Then
  \[
    \tau^{\ge0}\iota_{\St}^*(\cF_1\star\cF_2)\simeq \tau^{\ge0}\bigl((\tau^{\ge0}\iota_{\St}^*\cF_1)\star(\tau^{\ge0}\iota_{\St}^*\cF_2)\bigr).
  \]
  (ii) Let $\cF\in\Coh^{\heart}(\St_G)$ and $\cF'\in\Coh^{\heart}(\Higgs_G(\bbD))$. Then
  \[
    \tau^{\ge0}\iota_{\Higgs}^*(\cF\star\cF')\simeq
    \tau^{\ge0}\bigl((\tau^{\ge0}\iota_{\St}^*\cF)\star(\iota_{\Higgs}^*\cF')\bigr).
  \]
  (iii) Let $\cF\in\Coh^{\heart}(\St_G)$ and $\cF'\in\Coh^{\heart}(\Whit_G)$. Then
  \[
    \tau^{\ge0}\iota_{\Whit}^*(\cF\star\cF')\simeq
    \tau^{\ge0}\bigl((\tau^{\ge0}\iota_{\St}^*\cF)\star(\iota_{\Whit}^*\cF')\bigr).
  \]
  The isomorphisms of parts~(i) and~(ii) are $\widetilde\Aut$-equivariant. The isomorphism of part (iii) is $\widetilde\Aut$-equivariant when there is a central cocharacter $\nu^\vee$ with $\nu^\vee(-1)=(2\rho^\vee)(-1)$ and $\widehat\Aut$-equivariant in general.
\end{proposition}
\begin{proof}
  We will prove part~(i); the proofs of parts~(ii) and~(iii) are similar. Define the stack
  \[
    \St':=\Higgs^{sm}_G(\bbD)\times_{\Higgs_G(\bbDo)}\Higgs^{sm}_G(\bbD).
  \]
  The embedding $\iota\colon\St^{sm}_G\to\St'$ is an isomorphism over the classical locus, while the morphism $\St'\to\St_G$ is a quasicompact open embedding. Similarly, set
  \[
    \St^{(2),\prime}:=\Higgs^{sm}_G(\bbD)\times_{\Higgs_G(\bbDo)}
    \Higgs^{sm}_G(\bbD)\times_{\Higgs_G(\bbDo)}\Higgs^{sm}_G(\bbD).
  \]
  We can define a convolution on $\Coh(\St')$ using the three projections $\St^{(2),\prime}\to\St'$. It is easy to see that the convolutions on $\Coh(\St_G)$ and on $\Coh(\St')$ are intertwined by the pullback $\Coh(\St_G)\to\Coh(\St')$. The required base change statement follows from~\cite[Prop.~3.8]{CautisWilliamsIndGeometric} after reducing to a statement about geometric stacks.

  Consider the (non-cartesian) diagram
  \[
  \begin{CD}
    \St^{(2),sm} @> p_{13}>> \St^{sm}_G\\
    @V \tilde\iota VV @V \iota VV\\
    \St^{(2),\prime} @> p'_{13}>> \St'.
  \end{CD}
  \]
  It is enough to construct an isomorphism $\tau^{\ge0}\iota^*(\cF_1\star\cF_2)
  \simeq\tau^{\ge0}\bigl((\tau^{\ge0}\iota^*\cF_1)\star(\tau^{\ge0}\iota^*\cF_2)\bigl)$ for $\cF_1,\cF_2\in\Coh^\heart(\St')$. As in the proof of Proposition~\ref{pr:Conv}, we define a morphism $\delta'\colon\St^{(2),\prime}\to\St'\times_\kk\St'$ so that $\cF_1\star\cF_2=p'_{13,*}\cG$, where $\cG:=\delta^{\prime,*}(\cF_1\boxtimes\cF_2)$.

  Since $\tilde\iota$ is affine and $H^0(\tilde\iota)$ is an isomorphism, for any $\cG'\in\Coh^{\le0}(\St^{(2),\prime})$, we have $\tau^{\ge0}\cG'\simeq\tau^{\ge0}\tilde\iota_*\tilde\iota^*\cG'$. Applying this to $\cG$ and using the t-exactness of $p_{13,*}$, we obtain
  \[
    \tau^{\ge0}\iota^*(\cF_1\star\cF_2)
    =\tau^{\ge0}\iota^*p'_{13,*}\cG
    =\tau^{\ge0}\iota^*\tau^{\ge0}p'_{13,*}\tilde\iota_*\tilde\iota^*\cG
    =\tau^{\ge0}\iota^*\tau^{\ge0}\iota_*p_{13,*}\tilde\iota^*\cG.
  \]
  Since $\iota$ is affine and $H^0(\iota)$ is an isomorphism, for any $\cG'\in\Coh^{\le0}(\St_G^{sm})$, we have $\tau^{\ge0}\cG'\simeq\tau^{\ge0}\iota^*\iota_*\cG'$. Applying this to $\tau^{\ge0}p_{13,*}\tilde\iota^*\cG$ and using the t-exactness of $\iota_*$, we obtain
  \begin{multline*}
    \tau^{\ge0}\iota^*\tau^{\ge0}\iota_*p_{13,*}\tilde\iota^*\cG
    =\tau^{\ge0}\iota^*\iota_*\tau^{\ge0}p_{13,*}\tilde\iota^*\cG
    =\tau^{\ge0}p_{13,*}\tilde\iota^*\cG
    =\tau^{\ge0}p_{13,*}\tilde\iota^*\delta^{\prime,*}(\cF_1\boxtimes\cF_2)\\
    =\tau^{\ge0}p_{13,*}\delta^{sm,*}(\iota^*\times\iota^*)(\cF_1\boxtimes\cF_2)
    =\tau^{\ge0}\bigl((\tau^{\ge0}\iota^*\cF_1)\star(\tau^{\ge0}\iota^*\cF_2)\bigr).
  \end{multline*}
  Here $\delta^{sm}$ is defined by the cartesian diagram
  \[
    \begin{CD}
      \St^{(2),sm} @>\delta^{sm}>>\St^{sm}_G\times_\kk\St^{sm}_G\\
      @V p_2 VV @VV p_2\times p_1 V \\
      \Higgs^{sm}_G(\bbD) @> \Delta^{sm} >> \Higgs^{sm}_G(\bbD)\times_\kk\Higgs^{sm}_G(\bbD).
    \end{CD}
  \]
  The equivariance part follows because all the morphisms in the proof are $\widetilde\Aut$-equivariant.
\end{proof}

\subsection{Case of \texorpdfstring{$\GL_n$}{GLn}}\label{sect:GLn}
Set
\[
\begin{split}
  \St_{\GL_n}^{smsp}&:=\St_{\GL_n}\times_{\Hitch^{(2)}}\Hitch^{smsp}(\bbD),\\
  \Whit_{\GL_n}^{smsp}&:=\Whit_{\GL_n}\times_{\Hitch(\bbD)}\Hitch^{smsp}(\bbD).
\end{split}
\]
In view of Proposition~\ref{pr:reg} applied to $\GL_n$ and Proposition~\ref{pr:SmoothRegular}, Theorem~\ref{th:CartierGLn} provides a line bundle $\cL$ on
\[
  \Higgs^{smsp}_{\GL_n}(\bbD)\times_{\Hitch^{smsp}(\bbD)}\Whit^{smsp}_{\GL_n}.
\]
\begin{theorem}\label{th:GLn}
(i) The integral transform with kernel $\cL$ gives an $\widetilde\Aut$-equivariant t-exact equivalence of categories
\[
  \Coh(\Whit^{smsp}_{\GL_n})\xrightarrow{\sim}\Coh(\Higgs^{smsp}_{\GL_n}(\bbD)).
\]

(ii) There exists an $\widetilde\Aut$-equivariant t-exact monoidal auto-equivalence of
$\Coh(\St^{smsp}_{\GL_n})$ compatible with the equivalence (i) and the actions on $\Coh(\Whit^{smsp}_{\GL_n})$ and on $\Coh(\Higgs^{smsp}_{\GL_n}(\bbD))$.
\end{theorem}
\begin{proof}
  Completely similar to the proof of Theorem~\ref{th:Main2} except that to obtain $\widetilde\Aut$-equivariance one must use the central cocharacter $\nu^\vee(s)=s^{n-1}\Id_n$ for which we have
  \[
    \nu^\vee(-1)=(-1)^{n-1}\Id_n=2\rho^\vee(-1). \qedhere
  \]
\end{proof}

\section{Extending the results to finite characteristic}\label{sect:FiniteChar}
In this section we explain what we expect to hold in finite characteristic. The section is somewhat speculative as we lack proper references.

\subsection{Very good characteristics}\label{sect:char} Let $p$ be the characteristic of $\kk$. Recall that $p$ is \emph{very good\/} for a reductive $\kk$-group $G$ if
\begin{itemize}
  \item $p$ does not divide $l+1$ whenever $G$ has a simple factor $A_l$.
  \item $p\ne2$ whenever $G$ has a simple factor other than $A_{2l}$.
  \item $p\ne3$ whenever $G$ has a simple factor $G_2$, $F_4$, $E_6$, $E_7$, or $E_8$.
  \item $p\ne5$ whenever $G$ has a simple factor $E_8$.
\end{itemize}
In particular, $p=0$ is always very good for $G$. Note that $p$ is very good for $G$ if and only if it is very good for $\check G$.

We expect that all our conjectures hold whenever the characteristic $p$ of $\kk$ is very good for all Levi subgroups of $G$. This excludes $p=2$ always, all primes less than or equal to $l+1$ for a factor of $A_l$, all primes less than or equal to $l$ for $B_l$, $C_l$, and $D_l$, $p=3$ for all exceptional factors, $p=5$ for $E_6$, $E_7$, and $E_8$, and $p=7$ for $E_7$ and $E_8$.

On the other hand, we expect that all our theorems hold whenever the characteristic $p$ of $\kk$ is very good for $G$ and is not equal to 2. Below we discuss the expected scope of our results.

\subsection{Modifications needed in finite characteristic}\

$\bullet$ We expect the results and proofs of Sections~\ref{sect:IndGeomStacks}--\ref{sect:LoopsArcs} to hold over any noetherian base. However, we would have to work in the simplicial/animated setting. One reason is that we want the arc groups to be classical. We would need~\cite{CautisWilliamsIndGeometric,CautisWilliamsTamely} redone in that setting. We note that Cautis and Williams expect their result to hold but point out that they use Tannaka duality and do not know how to adapt it (see~\cite[Sect.~2]{CautisWilliamsIndGeometric}). Also, we would need to extend~\cite[Thm.~9.1.6]{GaitsgoryRozenblyumDGIndschemes} to the simplicial/animated setting.

$\bullet$ The characteristic assumptions are important in Section~\ref{sect:GenReductive}. When $p$ is very good for $G$, there is an Ad-invariant non-degenerate symmetric bilinear form on $\fg$ (see~\cite[Lemma~4.2.3 and Rem.~2.2.1(2)]{Riche2017Kostant}). As in the characteristic zero case, this form restricts to a $W$-invariant non-degenerate symmetric bilinear form on $\ft$ and thus gives a $W$-invariant non-degenerate symmetric bilinear form on $\Lie(\check T)$. It is not hard to see that this form can be extended to an Ad-invariant non-degenerate symmetric bilinear form on $\Lie(\check G)$.

With the notation of Section~\ref{sect:Kostant}, consider the action of $\gm$ on $\fg$ given by $2\rho^\vee$. Then $e$ is a weight vector of weight 2. Let $\mathfrak s$ be a $\gm$-stable complement of $[e,\fn_-]$ in $\Lie(B_-)$. Then Lemma~\ref{lm:Kostant} holds for the Kostant slice $\cS:=e+\fs$ (see~\cite[Thm.~3.2.2]{Riche2017Kostant}). The novelty in the case of finite characteristic is that $\cS$ is only canonically defined when $p>2h-2$, where $h$ is the maximum of Coxeter numbers of simple factors of $G$: we can then take $\fs:=\Ker[f,-]$. Otherwise, we have to choose Kostant slices for $G$ and $\check G$. The results of Section~\ref{sect:Levi} likely hold when $p$ is very good for $G$ though one needs to check that the $W$-stabilizer of an element of $\ft_{\Phi'}$ is contained in $W_L$.

$\bullet$ The results of Sections~\ref{sect:HiggsStWhit} and~\ref{sect:HiggsCentralizers} likely hold whenever $p$ is very good for $G$ except in Section~\ref{sect:SpectralCovers}. Again, one needs to choose a Kostant section and adapt~\cite{CautisWilliamsIndGeometric,CautisWilliamsTamely,CautisWilliamsCoulomb} to the simplicial/animated setting, as well as the reference to~\cite[Sect.~9.4.5]{GaitsgoryRozenblyumStudy1}. Some simple additional arguments are needed in the proof of Proposition~\ref{pr:Hitchsm}. In Section~\ref{sect:SpectralCovers} one needs to assume that $p=0$ or $p>n$.

$\bullet$ The results and proofs of Section~\ref{sect:VersionContouCarrere} hold over any noetherian base, including finite or mixed characteristic.

$\bullet$ The results and proofs of Section~\ref{sect:RankOne} hold whenever $p\ne2$ except in Subsection~\ref{sect:DonagiGaitsgory}. Indeed, in these subsections the group $G$ has semisimple rank one, so such $p$ are very good for $G$. Note that we only use results of Subsection~\ref{sect:DonagiGaitsgory} when $G=\GL_2$, $\SL_2$, or $\PGL_2$; these results are expected to hold whenever $p\ne2$.

$\bullet$ The results and proofs of Sections~\ref{sect:CartierHitchin} and~\ref{sect:EquivCat} are expected to hold whenever $p$ is very good for $G$ and is not equal to 2, modulo the results in the previous sections and extending the foundations to simplicial/animated settings, except that in Section~\ref{sect:GLn} one needs to assume that $p=0$ or $p>n$.

\section{Index of notation}\label{sect:NotationIndex}
For the reader's convenience we list the main spaces and group (ind-)schemes used in the paper. Here $G$ is a split pinned reductive group over $\kk$ with Lie algebra $\fg$, maximal torus $T$, $\ft=\Lie(T)$, and Weyl group $W$; $R$ is a test ring. The decorations have the following meaning:
\begin{itemize}
  \item $reg$: the Higgs field is regular at the closed point of $\bbD$; $rs$: regular semisimple;
  \item $sm$ and $smsp$: restriction to the loci $\Hitch^{sm}(\bbD)$ and $\Hitch^{smsp}(\bbD)$ of formally smooth cameral and spectral covers, respectively;
  \item $(2)$: in $\Hitch^{(2)}$, the fiber product of two copies of $\Hitch(\bbD)$ over $\Hitch(\bbDo)$, taken in spectral (that is, derived) algebraic geometry; in $\St^{(2)}_G$ and $\St^{(2),sm}$, composable pairs;
  \item $\Delta$: base change along the diagonal embedding $\Delta_{\Hitch}$ of the classical locus;
  \item $+$ and $\flat$: arcs and restricted loops;
  \item $inv$, $coinv$, and $a\text{-}inv$: $W$-invariants, $W$-coinvariants, and $W$-anti-invariants.
\end{itemize}

{\small
\begin{longtable}{@{}>{\raggedright\arraybackslash}p{4.4cm}>{\raggedright\arraybackslash}p{9.2cm}>{\raggedright\arraybackslash}p{2.5cm}@{}}
\toprule
Notation & Meaning & Reference\\
\midrule
\endfirsthead
\toprule
Notation & Meaning & Reference\\
\midrule
\endhead
\midrule
\multicolumn{3}{r@{}}{\emph{continued on the next page}}\\
\endfoot
\bottomrule
\endlastfoot
\multicolumn{3}{@{}l}{\emph{Discs, loops, and groups of symmetries}}\\\addlinespace[4pt]
$\bbD_R$, $\bbDo_R$, $\bbD^{(n)}_R$ & $\Spec R\dbr t$, $\Spec R\dpr t$, and $\Spec R[t]/t^n$ & \S\ref{sect:LoopsArcs}\\
$\overline\bbD_R$ & the formal scheme $\Spf R\dbr t$ & \S\ref{sect:Cameral}\\
$L^{(n)}\cX$, $L^+\cX$, $L\cX$ & jets, arcs, and loops: $R\mapsto\cX(R[t]/t^n)$, $\cX(R\dbr t)$, $\cX(R\dpr t)$ & \S\ref{sect:LoopsArcs}\\
$L^\flat\bH$ & restricted loops $L\bH\times_{LS}L^+S$ of a group scheme $\bH$ over $S$ & \S\ref{sect:L'}\\
$\Aut^0(\bbD)$ & automorphisms of $\bbD$ preserving the origin & \S\ref{sect:Equivariance}\\
$\widetilde\Aut$ & $L^+\gm\rtimes\Aut^0(\bbD)$, where $L^+\gm$ scales Higgs fields & \S\ref{sect:Equivariance}\\
$\widehat\Aut$ & the double cover of $\widetilde\Aut$ induced by $\lambda\mapsto\lambda^2$ on $L^+\gm$ & \S\ref{sect:MainConj}\\
\addlinespace[9pt]
\multicolumn{3}{@{}l}{\emph{Lie-theoretic data}}\\\addlinespace[4pt]
$\fg/\!/G\simeq\ft/\!/W$ & the Chevalley base & \S\ref{sect:Kostant}\\
$\fg^{rs}\subset\fg^{reg}$ & the regular semisimple and the regular loci & \S\ref{sect:Kostant}\\
$\cS$, $\kappa_G$ & the Kostant slice $e+\Ker[f,-]$ and the Kostant section $\kappa_G\colon\fg/\!/G\xrightarrow{\sim}\cS\subset\fg^{reg}$ & Lemma~\ref{lm:Kostant}\\
$2\rho^\vee$, $z$ & the sum of the positive coroots, and the central element $z:=(2\rho^\vee)(-1)$, whose square is~$1$ & \S\ref{sect:Kostant}, Lemma~\ref{lm:regQCoh}\\
$\nu^\vee$, $\mu^\vee$ & a central cocharacter with $\nu^\vee(-1)=(2\rho^\vee)(-1)$, when one exists (for example, for $\GL_n$ and for adjoint groups), and the cocharacter with $2\mu^\vee=2\rho^\vee-\nu^\vee$ & Prop.~\ref{pr:UniversalCentralizer}(iii), Lemma~\ref{lm:ProjEquiv}\\
$\bZ_G$ & the universal regular centralizer, a smooth affine group scheme over $\fg/\!/G$ with $\fg^{reg}/G\simeq B\bZ_G$ & Prop.~\ref{pr:UniversalCentralizer}\\
$\widehat\bZ_G$ & $\bZ_G\times^{\mu_2}\gm$, an extension of $\gm$ by $\bZ_G$ & Rem.~\ref{rem:Equivariant}\\
$\divisor\supset\divisor_2$ & the images in $\ft/\!/W$ of the union of the root hyperplanes and of their pairwise intersections & \S\ref{sect:Cameral}\\
\addlinespace[9pt]
\multicolumn{3}{@{}l}{\emph{Hitchin bases}}\\\addlinespace[4pt]
$\Hitch(\bbD)$, $\Hitch(\bbDo)$ & $L^+(\fg/\!/G)$ and $L(\fg/\!/G)$; the invariant form identifies them for $G$ and $\check G$ & \S\S\ref{sect:HitchinKostant}, \ref{sect:MainConj}\\
$h_{G,\bbD}$, $h_{G,\bbDo}$, $\kappa_{G,\bbD}$, $\kappa_{G,\bbDo}$ & the Hitchin morphisms and the Hitchin sections induced by $\kappa_G$ & \S\ref{sect:HitchinKostant}\\
$\Hitch^{(2)}$ & the spectral scheme $\Hitch(\bbD)\times_{\Hitch(\bbDo)}\Hitch(\bbD)$ & \eqref{eq:sp}\\
$\Delta_{\Hitch}$ & the diagonal embedding $\Hitch(\bbD)\to\Hitch^{(2)}$ of the classical locus & \S\ref{sect:HiggsRegular}\\
$\Hitch^{rs}(\bbD)$ & $L^+(\fg^{rs}/\!/G)$, the arcs that avoid $\divisor$ & \S\ref{sect:Hitch'}\\
$\Hitch^{sm}(\bbD)$ & the open locus where the cameral cover is formally smooth & \S\ref{sect:MainRes}, Prop.~\ref{pr:Hitchsm}\\
$\Hitch^{smsp}(\bbD)$ & for $G=\GL_n$, the open locus where the spectral cover is formally smooth; it contains $\Hitch^{sm}(\bbD)$ & Prop.~\ref{pr:HitchSmSp}\\
$\Hitch'$, $\rho$, $\sigma$ & for $G$ of semisimple rank one, an open subscheme with $\Hitch^{sm}(\bbD)=\Hitch'\cup\Hitch^{rs}(\bbD)$; the morphism $\rho\colon\Hitch'\to\A^1$ and its section $\sigma$ & \S\ref{sect:Hitch'}, \eqref{eq:retraction}\\
\addlinespace[9pt]
\multicolumn{3}{@{}l}{\emph{Covers}}\\\addlinespace[4pt]
$\overline C_{\mathbf b}$, $C_{\mathbf b}$, $\overline C_{univ}$ & the cameral cover $\overline\bbD_R\times_{\ft/\!/W}\ft$ of $\mathbf b\colon\Spec R\to\Hitch(\bbD)$, its schematic version $\Spec\Gamma(\overline C_{\mathbf b})$, and the universal cameral cover & \S\ref{sect:Cameral}\\
$\overline\Sigma_{\mathbf b}$, $\overline\Sigma_{univ}$ & for $G=\GL_n$, the spectral cover $\overline\bbD_R\times_{\ft/\!/S_n}\ft/\!/S_{n-1}$ and the universal spectral cover & \S\ref{sect:SpectralCovers}\\
$\overline C$ (in \S\ref{sect:RankOne}) & the small universal cameral cover $\Spf\kk[a,y]\dbr t/(y^2-t-a)$ over $\A^1=\Spec\kk[a]$ & \eqref{eq:overlineC}\\
\addlinespace[9pt]
\multicolumn{3}{@{}l}{\emph{Higgs bundles, Steinberg stacks, and Whittaker ind-schemes}}\\\addlinespace[4pt]
$\Higgs_G(\bbD)$ & $G$-Higgs bundles $(\cE,\Phi)$ on $\bbD$; $\Higgs_G(\bbD)\simeq L^+(\fg/G)\simeq L^+\fg/L^+G$ & \S\ref{sect:Higgs}\\
$\Higgs_G(\bbDo)$ & $G$-Higgs bundles on $\bbDo$; $\Higgs_G(\bbDo)\simeq L(\fg/G)$ & \S\ref{sect:Higgs}\\
$\St_G$ & the affine spherical Steinberg stack $\Higgs_G(\bbD)\times_{\Higgs_G(\bbDo)}\Higgs_G(\bbD)$ & \S\ref{sect:St}\\
$\St^{(2)}_G$ & the triple product $\Higgs_G(\bbD)\times_{\Higgs_G(\bbDo)}\Higgs_G(\bbD)\times_{\Higgs_G(\bbDo)}\Higgs_G(\bbD)$, used to define the convolution & \S\ref{sect:ConvActions}\\
$\Gr_G$, $\cT_G$, $\SchSt_G$ & $LG/L^+G$; the vector bundle $LG\times^{L^+G}L^+\fg$ over it; the space of triples, with $\St_G\simeq\SchSt_G/L^+G$ & \S\ref{sect:St}\\
$\Whit_G$ & the affine spherical Whittaker ind-scheme, the fiber product of $\Hitch(\bbDo)$ and $\Higgs_G(\bbD)$ over $\Higgs_G(\bbDo)$, formed using $\kappa_{G,\bbDo}$ & \S\ref{sect:Whittaker}\\
$\Higgs_{G,\ell}(\bbD)$, $\St_{G,\ell}$, $\Whit_{G,\ell}$, $\cX^\ell$ & the versions with Higgs fields valued in an $\Aut^0(\bbD)$-equivariant line bundle $\ell$; a stack $\cX$ with the $\ell$-twisted action of $\widetilde\Aut$ & \S\ref{sect:Equivariance}\\
\addlinespace[9pt]
\multicolumn{3}{@{}l}{\emph{Loci in the Higgs, Steinberg, and Whittaker spaces}}\\\addlinespace[4pt]
$\Higgs^{reg}_G(\bbD)$ & $\Phi$ is regular at the closed point; $\Higgs^{reg}_G(\bbD)\simeq BL^+\bZ_G$ & Prop.~\ref{pr:reg}\\
$\Whit^{reg}_G$ & the same fiber product with $\Higgs^{reg}_G(\bbD)$ in place of $\Higgs_G(\bbD)$; $\Whit^{reg}_G\simeq L^\flat\bZ_G/L^+\bZ_G$ & Prop.~\ref{pr:reg}\\
$\St^{reg,reg}_G$, $\St^{reg,reg,\Delta}_G$ & both $\Phi_1$ and $\Phi_2$ are regular at the closed point; the base change along $\Delta_{\Hitch}$, with $\St^{reg,reg,\Delta}_G\simeq L^+\bZ_G\backslash L^\flat\bZ_G/L^+\bZ_G$ & Prop.~\ref{pr:reg}\\
$\cC^\pm$ & the blocks of $\QCoh(\Higgs^{reg}_G(\bbD))$ on which $z$ acts by $\pm1$ & Lemma~\ref{lm:regQCoh}\\
$\Higgs^{sm}_G(\bbD)$, $\Whit^{sm}_G$, $\St^{sm}_G$ & the base changes to $\Hitch^{sm}(\bbD)$ (for $\St_G$, along $\Hitch^{sm}(\bbD)\to\Hitch^{(2)}$); they are isomorphic to $BL^{+,sm}\bZ_G$, $L^{\flat,sm}\bZ_G/L^{+,sm}\bZ_G$, and $L^{+,sm}\bZ_G\backslash L^{\flat,sm}\bZ_G/L^{+,sm}\bZ_G$ & \S\ref{sect:MainRes}, Prop.~\ref{pr:sm}\\
$\St^{(2),sm}$ & the base change of the classical locus of $\St^{(2)}_G$ to $\Hitch^{sm}(\bbD)$ & \S\ref{sect:ProofOfMainResults}\\
$\Higgs^{smsp}_{\GL_n}(\bbD)$, $\Whit^{smsp}_{\GL_n}$, $\St^{smsp}_{\GL_n}$ & the same over $\Hitch^{smsp}(\bbD)$ & \S\S\ref{sect:SpectralCovers}, \ref{sect:GLn}\\
\addlinespace[9pt]
\multicolumn{3}{@{}l}{\emph{Arcs and loops of regular centralizers}}\\\addlinespace[4pt]
$L^+\bZ_G$, $L\bZ_G$ & the arcs of $\bZ_G$, a group scheme over $\Hitch(\bbD)$, and the loops, a group ind-scheme over $\Hitch(\bbDo)$ & \S\ref{sect:HiggsRegular}\\
$L^\flat\bZ_G$ & the base change of $L\bZ_G$ to $\Hitch(\bbD)$ & \S\ref{sect:HiggsRegular}, Lemma~\ref{lm:L'BZ}\\
$L^{+,sm}\bZ_G$, $L^{\flat,sm}\bZ_G$ & the restrictions of $L^+\bZ_G$ and $L^\flat\bZ_G$ to $\Hitch^{sm}(\bbD)$ & \S\ref{sect:ProofOfMainResults}\\
$\widetilde\bR_G\supset\overline\bR_G\supset\bR_G\supset\bR^0_G$ & $\pi_*(T\times\ft)$ for $\pi\colon\ft\to\ft/\!/W$; its $W$-invariants; the subgroup on which each root avoids $-1$ along its hyperplane, $\bR_G\simeq\bZ_G$; its neutral component & \S\ref{sect:DonagiGaitsgory}\\
\addlinespace[9pt]
\multicolumn{3}{@{}l}{\emph{Notation local to Sections~\ref{sect:VersionContouCarrere}--\ref{sect:ProofKeyLemmas}}}\\\addlinespace[4pt]
$\bA$, $\bA^\vee$ & Cartier dual fppf sheaves of commutative groups & Def.~\ref{def:PerfPair}\\
$\overline C=\Spf B$, $\bL^+$, $\bL$ (in \S\ref{sect:ContouCarrere}) & a finite, flat, and surjective cover $\Spec B$ of $\bbD_R$ that is formally smooth over $R$; the sheaves $R'\mapsto(B\otimes_{R\dbr t}R'\dbr t)^\times$ and $(B\otimes_{R\dbr t}R'\dpr t)^\times$ & Thm.~\ref{th:CartierCovers}\\
$\Gr$, $\Gr^{\ge0}$, $\Gr^n$ (in \S\ref{sect:ContouCarrere}) & $\bL/\bL^+$; its closed sub-ind-scheme $\bL^{\ge0}/\bL^+$; the part of $\Gr^{\ge0}$ of degree $n$, with $\AJ\colon\overline C\xrightarrow{\sim}\Gr^1$ & Lemmas~\ref{lm:GrRepresented}, \ref{lm:AJ}\\
$\bL^+$, $\bL$ (in \S\ref{sect:RankOne}) & $R\mapsto T(\Gamma(\overline C\times_{\A^1}\Spec R))$ and $T(\Gamma(\overline C\times_{\A^1}\Spec R)[t^{-1}])$, with $W$ acting diagonally & Props.~\ref{pr:LoopsSingleRootVanishing+}, \ref{pr:LoopsSingleRootVanishing}\\
$\bL^{+,0}_{inv}$, $\bL^0_{inv}$ & the invariant maps whose composition with the root avoids $-1$ on the ramification divisor; they are isomorphic to $\sigma^*(L^+\bZ_G|_{\Hitch'})$ and $\sigma^*(L^\flat\bZ_G|_{\Hitch'})$ & \S\ref{sect:KeyLemmas}, Lemma~\ref{lm:L0}\\
$\Nm$, $\aNm$ & the norm $\phi\mapsto\phi\phi_-$ and the anti-norm $\phi\mapsto\phi\phi_-^{-1}$ & \S\ref{sect:KeyLemmas}\\
$\Gr$, $\Gr^0_{inv}$ (in \S\ref{sect:NormSurj}) & for $G=\PGL_2$, the quotients $\bL/\bL^+$ and $\bL^0_{inv}/\bL^{+,0}_{inv}$ & \S\ref{sect:NormSurj}\\
$\bM$, $\bM^+$, $\bM_{inv}$, $\bM^0_{inv}$, \dots\ (in \S\ref{sect:BaseChange}) & for $G=\PGL_2$, the base changes of $\bL$, $\bL^+$, $\bL_{inv}$, $\bL^0_{inv}$, \dots\ along $\A^1_c\to\A^1_a$, $a=c^2$; unrelated to the $\bM$ of Section~\ref{sect:EquivCat} & \S\ref{sect:BaseChange}\\
$\Gr^\pm$ (in \S\ref{sect:NormAffGr}) & after the base change, the unions of the graphs $\Gr_n$ of the sections $s_n$ of $\Gr^0_{inv}$ for $n$ even, respectively odd. & Lemma~\ref{lm:EvenOdd}\\
$\check\bL$, $\check\bL_{coinv}$, \dots & the same objects for $\check G$ & \S\ref{sect:PairingSLPGL}\\
\addlinespace[9pt]
\multicolumn{3}{@{}l}{\emph{Cartier duality and groupoids (Section~\ref{sect:EquivCat}); the identifications are those of the proof of Theorem~\ref{th:Main2}}}\\\addlinespace[4pt]
$\bA\subset\bM$, $\bC\subset\bM^\vee$ & perfectly paired sheaves over $H$ with mutually orthogonal subgroups; in the proof of Theorem~\ref{th:Main2}, $H=\Hitch^{sm}(\bbD)$, $\bM=L^{\flat,sm}\bZ_{\check G}$, $\bA=L^{+,sm}\bZ_{\check G}$, $\bM^\vee=L^{\flat,sm}\bZ_G$, and $\bC=L^{+,sm}\bZ_G$ (unrelated to the $\bM$ of \S\ref{sect:BaseChange}) & \S\ref{sect:GenConvAct}\\
$\bA^\vee$, $\bC^\vee$ & $\bM^\vee/\bC$ and $\bM/\bA$, the Cartier duals of $\bA$ and $\bC$; $\bA^\vee\simeq\Whit^{sm}_G$ and $\bC^\vee\simeq\Whit^{sm}_{\check G}$ & \S\ref{sect:GenConvAct}\\
$B\bC$, $B\bA$ & $B\bC\simeq\Higgs^{sm}_G(\bbD)$ and $B\bA\simeq\Higgs^{sm}_{\check G}(\bbD)$ & Prop.~\ref{pr:sm}\\
$\cT$, $\cT^\vee$ & the torsors of lifts, viewed as homomorphisms $\bA^\vee\to B\bC$ and $\bC^\vee\to B\bA$ & \S\ref{sect:GenConvAct}\\
$\cL_\bA$, $\cL_\bC$ & the Poincar\'e line bundles on $\bA^\vee\times B\bA$ and $\bC^\vee\times B\bC$ & \S\ref{sect:GenConvAct}\\
$\bbG$, $\bbG^\vee$, $\iota$ & the groupoids with objects $B\bC$ and $B\bA$ and arrows $\bA^\vee\times B\bC\simeq\St^{sm}_G$ and $\bC^\vee\times B\bA\simeq\St^{sm}_{\check G}$; their inversions & \S\ref{sect:Groupoids}\\
$\star$, $\triangleleft$, $\triangleright$ & convolution and actions on arrows out of the base point; right actions on objects; left actions on objects & \S\ref{sect:GroupoidConvAct}, Rem.~\ref{rem:LeftRight}\\
$\FM_{\bA\bC}$, $\FM_{\bC\bA}$, $\Xi$ & the transforms $\Coh(\bA^\vee\times B\bC)\to\Coh(B\bA\times B\bC)\leftarrow\Coh(\bC^\vee\times B\bA)$ with kernels $\cL_\bA$ and $\cL_\bC$, and $\Xi:=\FM_{\bC\bA}^{-1}\circ\FM_{\bA\bC}$; $\iota^*\circ\Xi$ is the monoidal equivalence of Theorem~\ref{th:Main2} & \S\ref{sect:GenConvAct}, Thm.~\ref{th:GenConv}\\
$\mathrm{FM}_\bA$, $\mathrm{FM}_\bC$ & the equivalences $\Coh(\bA^\vee)\xrightarrow{\sim}\Coh(B\bA)$ and $\Coh(\bC^\vee)\xrightarrow{\sim}\Coh(B\bC)$; $\mathrm{FM}_\bA$ is the equivalence $\Coh(\Whit^{sm}_G)\xrightarrow{\sim}\Coh(\Higgs^{sm}_{\check G}(\bbD))$ & Thm.~\ref{th:FM}\\
\end{longtable}}

\bibliographystyle{../alphanum}
\bibliography{../RF}

\newcommand{\etalchar}[1]{$^{#1}$}
\begin{thebibliography}{ABC{\etalchar{+}}}

\bibitem[ABC{\etalchar{+}}]{GLC2}
D.~Arinkin, D.~Beraldo, J.~Campbell, L.~Chen, J.~Faergeman, D.~Gaitsgory,
  K.~Lin, S.~Raskin, and N.~Rozenblyum.
\newblock Proof of the geometric {L}anglands conjecture {II}: {K}ac--{M}oody
  localization and the {FLE}.
\newblock {\em arXiv e-prints: 2405.03648}.

\bibitem[AG]{ArinkinGaitsgory}
Dima Arinkin and Dennis Gaitsgory.
\newblock Singular support of coherent sheaves and the geometric {L}anglands
  conjecture.
\newblock {\em Selecta Math. (N.S.)}, 21(1):1--199, 2015.

\bibitem[AM]{ArinkinMundinger2025Cartier}
Dima Arinkin and Joshua Mundinger.
\newblock Cartier duality and {M}ittag-{L}effler modules.
\newblock {\em ArXiv e-prints: 2512.13856}.

\bibitem[BBE]{BeilinsonBlochEsnault2001epsilon}
Alexander Beilinson, Spencer Bloch, and H{\'e}l{\`e}ne Esnault.
\newblock $\epsilon$-factors for {G}auss--{M}anin determinants.
\newblock {\em ArXiv e-prints: math/0111277}.

\bibitem[B{\v{C}}]{BouthierCesnaviciusOnHitchin}
Alexis Bouthier and K{\k{e}}stutis {\v{C}}esnavi{\v{c}}ius.
\newblock Torsors on loop groups and the {H}itchin fibration.
\newblock {\em Ann. Sci. {\'E}c. Norm. Sup{\'e}r.(4)}, 55(3):791--864, 2022.

\bibitem[BD]{BeilinsonDrinfeldHitchin}
Alexander Beilinson and Vladimir Drinfeld.
\newblock Quantization of {H}itchin's integrable system and {H}ecke
  eigensheaves.
\newblock {\em
  \url{https://math.uchicago.edu/~drinfeld/langlands/QuantizationHitchin.pdf}},
  1991.

\bibitem[BF]{BezrukavnikovFinkelberg2026Satake}
Roman Bezrukavnikov and Michael Finkelberg.
\newblock Equivariant {S}atake category and {K}ostant--{W}hittaker reduction.
\newblock {\em Mosc. Math. J.}, 8(1):39--72, 2008.

\bibitem[BFM]{BezrukavnikovFinkelbergMirkovic}
Roman Bezrukavnikov, Michael Finkelberg, and Ivan Mirkovi\v{c}.
\newblock Equivariant ({$K$}-)homology of affine {G}rassmannian and {T}oda
  lattice.
\newblock {\em ArXiv e-prints: math/0306413v4}, 2024.

\bibitem[BFN]{BravermanFinkelbergNakajima}
Alexander Braverman, Michael Finkelberg, and Hiraku Nakajima.
\newblock Towards a mathematical definition of {C}oulomb branches of
  $3$-dimensional {$\mathcal N=4$} gauge theories, {II}.
\newblock {\em ArXiv e-prints: 1601.03586}.

\bibitem[BHL]{BhattHalpernLeistner2015Tannaka}
Bhargav Bhatt and Daniel Halpern-Leistner.
\newblock Tannaka duality revisited.
\newblock {\em Advances in Mathematics}, 316:576--612, 2017.

\bibitem[CH]{CampbellHayash2017CFT}
Justin Campbell and Andreas Hayash.
\newblock Geometric class field theory and {C}artier duality.
\newblock {\em arXiv e-prints: 1710.02892}.

\bibitem[CT]{ColliotQuadratique}
Jean-Louis Colliot-Th{\'e}l{\`e}ne.
\newblock Formes quadratiques sur les anneaux semi-locaux r{\'e}guliers.
\newblock {\em Bull. Soc. Math. France M{\'e}m}, 59:13--31, 1979.

\bibitem[CW1]{CautisWilliamsIndGeometric}
Sabin Cautis and Harold Williams.
\newblock Ind-geometric stacks.
\newblock {\em ArXiv e-prints: 2306.03043}.

\bibitem[CW2]{CautisWilliamsTamely}
Sabin Cautis and Harold Williams.
\newblock Tamely presented morphisms and coherent pullback.
\newblock {\em Mathematische Zeitschrift}, 311(4):88, 2025.

\bibitem[CW3]{CautisWilliamsCoulomb}
Sabin Cautis and Harold Williams.
\newblock Canonical bases for {C}oulomb branches of 4d $\mathcal{N}=2$ gauge
  theories.
\newblock {\em Inventiones mathematicae}, pages 1--73, 2026.

\bibitem[DG3]{DonagiGaitsgory}
Ron Donagi and Dennis Gaitsgory.
\newblock The gerbe of {H}iggs bundles.
\newblock {\em Transformation groups}, 7:109--153, 2002.

\bibitem[DP]{DonagiPantev}
Ron Donagi and Toni Pantev.
\newblock Langlands duality for {H}itchin systems.
\newblock {\em Invent. Math.}, 189(3):653--735, 2012.

\bibitem[Dri]{Drinfeld2006InfiniteBundles}
Vladimir Drinfeld.
\newblock Infinite-dimensional vector bundles in algebraic geometry: an
  introduction.
\newblock In {\em The Unity of Mathematics: In Honor of the Ninetieth Birthday
  of IM Gelfand}, pages 263--304. Springer, 2006.

\bibitem[Fed]{FedorovSatake}
Roman Fedorov.
\newblock Satake equivalence for {H}odge modules on affine {G}rassmannians.
\newblock {\em ArXiv e-prints: 2112.06747}.

\bibitem[GR1]{GaitsgoryRozenblyumDGIndschemes}
Dennis Gaitsgory and Nick Rozenblyum.
\newblock {DG} indschemes.
\newblock In Pavel Etingof, Mikhail Khovanov, and Alistair Savage, editors,
  {\em Perspectives in Representation Theory}, volume 610 of {\em Contemporary
  Mathematics}, pages 139--251. American Mathematical Society, Providence, RI,
  2014.
\newblock Proceedings of a conference in honor of Igor Frenkel's 60th birthday,
  Yale University, May 12--17, 2012.

\bibitem[GR2]{GaitsgoryRozenblyumStudy2}
Dennis Gaitsgory and Nick Rozenblyum.
\newblock {\em A study in derived algebraic geometry: Volume II:
  {D}eformations, {L}ie theory and formal geometry}.
\newblock American Mathematical Society, 2017.

\bibitem[GR3]{GaitsgoryRozenblyumStudy1}
Dennis Gaitsgory and Nick Rozenblyum.
\newblock {\em A study in derived algebraic geometry: {V}olume I:
  {C}orrespondences and duality}, volume 221.
\newblock American Mathematical Society, 2019.

\bibitem[HH]{HochsterHunekeSymbolicPowers}
Melvin Hochster and Craig Huneke.
\newblock Comparison of symbolic and ordinary powers of ideals.
\newblock {\em Inventiones mathematicae}, 147(2):349--369, 2002.

\bibitem[HM]{HenryMeadows2021Monads}
Simon Henry and Nicholas~J. Meadows.
\newblock Higher theories and monads.
\newblock {\em ArXiv e-prints: 2106.02706}.

\bibitem[HR]{HilburnRaskin2023Tate}
Justin Hilburn and Sam Raskin.
\newblock Tate's thesis in the de {R}ham setting.
\newblock {\em Journal of the American Mathematical Society}, 36(3):917--1001,
  2023.

\bibitem[Lia]{Liang2026SatakeA}
Shiyixin Liang.
\newblock A coherent version of geometric {S}atake equivalence for type {A}.
\newblock {\em ArXiv e-prints: 2601.07390}.

\bibitem[Lur1]{LurieHA}
Jacob Lurie.
\newblock Higher algebra.
\newblock {\em \url{https://www.math.ias.edu/~lurie/papers/HA.pdf}}.

\bibitem[Lur2]{LurieSAG}
Jacob Lurie.
\newblock Spectral algebraic geometry.
\newblock {\em \url{https://www.math.ias.edu/~lurie/papers/SAG-rootfile.pdf}}.

\bibitem[Lur3]{LurieHTT}
Jacob Lurie.
\newblock {\em Higher topos theory}.
\newblock Princeton University Press, 2009.

\bibitem[Mil]{MilneAlgebraicGroups}
James~S. Milne.
\newblock Algebraic groups. {T}he theory of group schemes of finite type over a
  field.
\newblock {\em http://www.jmilne.org/math/{C}ourse{N}otes/{AGS}.pdf}.

\bibitem[RG]{RaynaudGruson1971}
Michel Raynaud and Laurent Gruson.
\newblock Crit{\`e}res de platitude et de projectivit{\'e}: Techniques de
  ``platification'' d'un module.
\newblock {\em Inventiones mathematicae}, 13(1):1--89, 1971.

\bibitem[Ric]{Riche2017Kostant}
Simon Riche.
\newblock Kostant section, universal centralizer, and a modular derived
  {S}atake equivalence.
\newblock {\em Mathematische Zeitschrift}, 286(1):223--261, 2017.

\bibitem[Sai1]{SaitoPolarizable}
Morihiko Saito.
\newblock Modules de {H}odge polarisables.
\newblock {\em Publ. Res. Inst. Math. Sci.}, 24(6):849--995 (1989), 1988.

\bibitem[Sai2]{SaitoMixed}
Morihiko Saito.
\newblock Mixed {H}odge modules.
\newblock {\em Publ. Res. Inst. Math. Sci.}, 26(2):221--333, 1990.

\bibitem[SGA3$_1$]{SGA3-1}
Michel Demazure and Alexander Grothendieck.
\newblock {\em Sch\'emas en groupes. {I}: {P}ropri\'et\'es g\'en\'erales des
  sch\'emas en groupes}.
\newblock S\'eminaire de G\'eom\'etrie Alg\'ebrique du Bois Marie 1962/64 (SGA
  3). Dirig\'e par M. Demazure et A. Grothendieck. Lecture Notes in
  Mathematics, Vol. 151. Springer-Verlag, Berlin, 1970.

\bibitem[SGA3$_3$]{SGA3-3}
Michel Demazure and Alexander Grothendieck.
\newblock {\em Sch\'emas en groupes. {III}: {S}tructure des sch\'emas en
  groupes r\'eductifs}.
\newblock S\'eminaire de G\'eom\'etrie Alg\'ebrique du Bois Marie 1962/64 (SGA
  3). Dirig\'e par M. Demazure et A. Grothendieck. Lecture Notes in
  Mathematics, Vol. 153. Springer-Verlag, Berlin, 1970.

\bibitem[Sor]{SorgerLecturesBundles}
Christoph Sorger.
\newblock Lectures on moduli of principal {$G$}-bundles over algebraic curves.
\newblock In {\em School on {A}lgebraic {G}eometry ({T}rieste, 1999)}, volume~1
  of {\em ICTP Lect. Notes}, pages 1--57. Abdus Salam Int. Cent. Theoret.
  Phys., Trieste, 2000.

\bibitem[SP]{StacksProject}
Aise Johan De~Jong et~al.
\newblock The stacks project.

\end{thebibliography}
\end{document}